\documentclass[11pt]{amsart}

\usepackage[letterpaper,margin=1in,nohead,includefoot]{geometry}
\usepackage{amssymb,amsmath,mathtools}
\usepackage[numbers,sort&compress]{natbib}
\usepackage{mathrsfs}
\usepackage{textcomp}
\usepackage{enumitem}
\usepackage{color,xcolor}
\usepackage{setspace}
\usepackage[marginal]{footmisc}
\usepackage[hidelinks]{hyperref}
\hypersetup{pdftitle={Uniqueness and nondegeneracy of ground states on high-dimensional Heisenberg groups}}

\allowdisplaybreaks[2]
\makeatletter
\def\@textbottom{\vskip\z@ plus 10pt}
\@ifundefined{subjclassname@2020}{%
  \@namedef{subjclassname@2020}{\textup{2020} Mathematics Subject Classification}%
}{}
\makeatother

\newtheorem{theorem}{Theorem}[section]
\newtheorem{definition}{Definition}[section]
\newtheorem{lemma}{Lemma}[section]
\newtheorem{remark}{Remark}[section]
\newtheorem{proposition}{Proposition}[section]
\newtheorem{corollary}{Corollary}[section]

\numberwithin{equation}{section}

\newcommand{\R}{\mathbb R}
\newcommand{\CC}{\mathbb C}
\newcommand{\HH}{\mathbb H}
\newcommand{\cH}{\mathcal H}
\newcommand{\av}[2]{\langle #2\rangle_{#1}}
\newcommand{\dd}{\,\mathrm d}
\newcommand{\Ent}{\operatorname{Ent}}
\newcommand{\Ker}{\operatorname{ker}}
\newcommand{\dist}{\operatorname{dist}}
\DeclarePairedDelimiter{\norm}{\lVert}{\rVert}

\begin{document}

\title[Ground states on the Heisenberg group]{Uniqueness and nondegeneracy of ground states on high-dimensional Heisenberg groups}

\author{Zongyan Lv}
\author{Zhongwei Tang}
\thanks{Z. Tang is supported by National Natural Science Foundation of China (12071036, 12271223).}
\author{Bingwei Zhang}
\author{Yichen Zhang}
\date{}

\renewcommand{\keywordsname}{Key words}

\begin{abstract}
We study positive ground states of $-\Delta_H Q+Q=Q^p$ on the Heisenberg
group $\mathbb{H}^n$. For all sufficiently large $n$ and every $1<p<1+2/n$,
we prove uniqueness up to left translation and show that the translation
derivatives span the linearized kernel. We also determine the sharp
subcritical Gagliardo--Nirenberg--Sobolev constant in terms of the ground
state and classify all real-valued optimizers. A key step is to show that
after a left translation every ground state depends only on $(|z|,t)$
and is even in $t$. We prove this symmetry for every $n\ge2$ when
$1+4/(4n-3)\le p<1+2/n$.
\end{abstract}

\maketitle
\addtolength{\abovedisplayskip}{-2.50pt}
\addtolength{\belowdisplayskip}{-2.50pt}

\section{Introduction}
We study the sharp subcritical Gagliardo--Nirenberg--Sobolev inequality
on the Heisenberg group $\HH^n$. In sufficiently large dimensions,
all real-valued optimizers agree up to left translation, dilation and
multiplication by a nonzero constant.

For $d\ge3$ and $2<q<2d/(d-2)$, the corresponding inequality on
$\R^d$ reads
\[
 \norm u_q\le K_q\norm{\nabla u}_2^{\theta_d}\norm u_2^{1-\theta_d},
 \qquad \theta_d=\frac{d(q-2)}{2q},\qquad u\in H^1(\R^d).
\]
Weinstein \cite{Weinstein} expressed the best constant $K_q$ in terms
of the positive radial ground state $U$ of $-\Delta U+U=U^{q-1}$
centered at the origin. With this normalization,
\[
 K_q
 =\frac{\norm U_q^{\,1-q/2}}
        {\theta_d^{\theta_d/2}(1-\theta_d)^{(1-\theta_d)/2}} .
\]
Kwong \cite{Kwong} proved that $U$ is the unique positive radial solution
vanishing at infinity. It is strictly decreasing in $|x|$.
The positive optimizers are $aU(\lambda(x-x_0))$ with $a,\lambda>0$ and
$x_0\in\R^d$ \cite[Theorem~1.1]{FrankEuclidean}. Among these functions,
only the translates of $U$ solve the normalized equation.
Chang, Gustafson, Nakanishi and Tsai \cite[Lemma~2.1]{CGNT} give a
direct proof of the nondegeneracy identity
\[
 \Ker\bigl(-\Delta+1-(q-1)U^{q-2}\bigr)
 =\operatorname{span}_{\R}\{\partial_1U,\ldots,\partial_dU\}.
\]

At $q=2d/(d-2)$, $\theta_d=1$ and the sharp Sobolev inequality
on $\dot H^1(\R^d)$ reads
\[
 \norm u_{2d/(d-2)}\le
 \frac{2}{\sqrt{d(d-2)}\,|\mathbb S^d|^{1/d}}\norm{\nabla u}_2 ,
\]
where $|\mathbb S^d|$ is the surface area of the unit sphere in $\R^{d+1}$.
The positive optimizers are precisely the functions
$a(1+\lambda^2|x-x_0|^2)^{-(d-2)/2}$ with $a,\lambda>0$ and
$x_0\in\R^d$ \cite{Aubin,Talenti}.

On $\HH^n=\CC^n\times\R$ the homogeneous dimension $d_H=2n+2$ replaces
$d$, so the critical Sobolev exponent is $2d_H/(d_H-2)=2+2/n$.
We use Haar measure $\mathrm dg=\mathrm dz\,\mathrm dt$ for $g=(z,t)$
and denote the horizontal gradient and the sublaplacian by $\nabla_H$
and $\Delta_H$, respectively.
The \hypertarget{horizontal-sobolev}{Folland--Stein inequality} \cite{FS}
gives $\norm u_{2d_H/(d_H-2)}\le C_n\norm{\nabla_Hu}_2$ whenever both
sides are finite. Jerison and Lee \cite[Corollary~C]{JL} determined
the best constant $C_n$ and classified all positive optimizers.
For $n=1$, Catino, Li, Monticelli and Roncoroni \cite{CLMR} classified
all positive entire solutions of the critical equation
$-\Delta_Hu=u^{(d_H+2)/(d_H-2)}$ without assuming finite energy.
For $n\ge2$, Jungang Li~\cite{JGLi} and Jiahuan Li, Yilu Liu and Xi-Nan Ma~\cite{LiLiuMa}
independently obtained the same classification.

Let $\cH=\{u\in L^2(\HH^n;\R):\nabla_Hu\in L^2\}$, with
$\norm u_{\cH}^2=\norm{\nabla_Hu}_2^2+\norm u_2^2$.
For $2<q<2d_H/(d_H-2)$, interpolation between $L^2$ and
$L^{2d_H/(d_H-2)}$ gives
\[
 \norm u_q\le C_{n,q}\norm{\nabla_Hu}_2^\theta\norm u_2^{1-\theta},
 \qquad \theta=\frac{d_H(q-2)}{2q},\qquad u\in\cH .
\]
Here $C_{n,q}$ denotes the best constant. Ruzhansky, Tokmagambetov and
Yessirkegenov \cite{RTY} expressed such constants in terms of ground
states on graded groups.

The classification of subcritical optimizers depends on uniqueness for
the associated ground state equation. In $\R^d$, radial symmetry reduces
this equation to an ordinary differential equation. On $\HH^n$, the
rotations $z\mapsto Mz$, $M\in U(n)$, leave $t$ fixed, so the reduced
equation still involves $|z|$ and $t$. For the critical Yamabe equation
on groups of Iwasawa type, Garofalo and Vassilev \cite[Theorem~1.3]{GV}
classified solutions with radial symmetry in the first layer.
Here we must first derive this symmetry for every ground state.

To relate optimizers to ground states, consider the quotient
$\mathcal Q(u)=\norm u_{\cH}^2/\norm u_q^2$ for $u\in\cH\setminus\{0\}$.
Minimizing over the dilations $\delta_\lambda(z,t)=(\lambda z,\lambda^2t)$
gives
\[
 \min_{\lambda>0}\mathcal Q(u\circ\delta_\lambda)
 =\frac{\norm{\nabla_Hu}_2^{2\theta}\norm u_2^{2(1-\theta)}}
        {\theta^\theta(1-\theta)^{1-\theta}\norm u_q^2},
 \qquad \lambda_{\min}^2=\frac{\theta\norm u_2^2}{(1-\theta)\norm{\nabla_Hu}_2^2}.
\]
Thus the optimizers are precisely the dilations of the minimizers of
$\mathcal Q$. Multiplying a positive minimizer $Q$ by a suitable constant,
we may assume that $\norm Q_{\cH}^2=\norm Q_q^q$. With $p=q-1$,
the Euler--Lagrange equation and its linearized operator are
\begin{equation}\label{sp:pde}
 -\Delta_HQ+Q=Q^p,\qquad Q>0,\quad Q\in\cH,
 \qquad L_Q=-\Delta_H+1-pQ^{p-1}.
\end{equation}

\begin{definition}\label{sp:ground}
Let $\mathcal N$ denote the Nehari manifold associated with the energy $I$, where
\[
 \mathcal N=\{u\in\cH\setminus\{0\}:\norm u_{\cH}^2=\norm u_q^q\},
 \qquad I(u)=\frac12\norm u_{\cH}^2-\frac1q\norm u_q^q.
\]
A positive function $Q\in\mathcal N$ is a full-space ground state if
$I(Q)=\inf_{\mathcal N}I$.
\end{definition}

As shown in Section~\ref{sp:preliminaries}, a positive $Q\in\mathcal N$
is a ground state precisely when it minimizes $\mathcal Q$ over
$\cH\setminus\{0\}$. We impose no symmetry on the competitors.

To fix the translation, we use the Euclidean barycenter of
$Q^2\dd g$ in the coordinates $g=(z,t)$,
\[
 c(Q)=\frac{\displaystyle\int_{\HH^n}(z,t)\,Q(g)^2\dd g}
           {\displaystyle\int_{\HH^n}Q(g)^2\dd g}.
\]
The integral in the numerator is taken componentwise in the real
coordinates $x_1,y_1,\ldots,x_n,y_n,t$, where $z_j=x_j+iy_j$.
We call $Q$ centered if $c(Q)=(0,0)$. By Proposition~\ref{sp:orbits},
each ground state has a unique centered left translate.
A function is cylindrical if it depends only on $(|z|,t)$. Let $H_e$
denote the subspace of cylindrical functions in $\cH$ that are even in $t$.

The elements of $\Ker_{\cH}L_Q$, namely the weak solutions $\psi\in\cH$
of $L_Q\psi=0$, are called Jacobi fields at $Q$. Since left and right translations
commute, the generators $\bar X_j$, $\bar Y_j$ and $\partial_t$ of left
translations along the coordinate axes are right-invariant vector fields.
Applied to $Q$, they yield Jacobi fields. We call $Q$ nondegenerate
if these fields span $\Ker_{\cH}L_Q$.

\begin{theorem}\label{sp:main}
There exists an integer $n_0$ such that for every $n\ge n_0$ and every
$1<p<1+2/n$, the following conclusions hold.
\begin{enumerate}[label=(\roman*)]
 \item There is a unique centered positive ground state $Q_c$.
 It depends only on $(|z|,t)$ and is even in $t$.
 Every positive ground state is a left translate of $Q_c$.
 \item For every positive ground state $Q$, the kernel of $L_Q$ is given by
 \[
  \Ker_{\cH}L_Q=\operatorname{span}_{\R}\{\bar{X}_j Q,\bar{Y}_j Q,\partial_t Q:1\le j\le n\},\qquad
  \dim\Ker_{\cH}L_Q=2n+1.
 \]
\end{enumerate}
\end{theorem}

Since $Q_c\in H_e$, we have $\inf_{\mathcal N\cap H_e}I=\inf_{\mathcal N}I$.
Thus every minimizer on $\mathcal N\cap H_e$ is a full-space minimizer.

\begin{remark}\label{sp:explicit-threshold}
In Theorem~\ref{sp:main} one may take $n_0=2^{2^{4096}}$.
Appendix~\ref{sp:threshold-appendix} verifies this bound.
\end{remark}

\begin{corollary}\label{sp:best-constant}
Let $n\ge n_0$, $2<q<2+2/n$ and $p=q-1$. With $\theta=d_H(q-2)/(2q)$
and $Q_c$ as in Theorem~\ref{sp:main}, the sharp Gagliardo--Nirenberg--Sobolev constant is
\[
 C_{n,q}=\frac{\norm{Q_c}_q^{1-q/2}}{\theta^{\theta/2}(1-\theta)^{(1-\theta)/2}}
 =\frac{1}{\theta^{\theta/2}(1-\theta)^{(1-\theta)/2}}
 \Bigl(\frac{1-\theta}{\norm{Q_c}_2^2}\Bigr)^{(q-2)/(2q)} .
\]
The real-valued optimizers are precisely the functions
\[
 u(g)=a\,Q_c\bigl(\delta_\lambda(g_0^{-1}\circ g)\bigr),
 \qquad a\in\R\setminus\{0\},\quad \lambda>0,\quad g_0\in\HH^n .
\]
\end{corollary}
\begin{proof}
Let $v$ minimize $\mathcal Q$. If both $v_+$ and $v_-$ were nonzero,
Lemma~\ref{r1:energy-tools} and $q>2$ would give
\[
 \norm v_{\cH}^2=\norm{v_+}_{\cH}^2+\norm{v_-}_{\cH}^2
 \ge\mathcal Q(v)(\norm{v_+}_q^2+\norm{v_-}_q^2)
 >\mathcal Q(v)\norm v_q^2,
\]
a contradiction. Thus $v$ has one sign. Rescaling $|v|$ to lie on $\mathcal N$
gives a nonnegative minimizer $Q$ satisfying $-\Delta_H Q+Q=Q^p$.
It is strictly positive by Lemma~\ref{r1:regularity}.
The classification follows from Theorem~\ref{sp:main}(i) and the minimization
over dilations. Since $Q_c$ attains equality, both formulas for $C_{n,q}$
follow from the identities
$\norm{\nabla_H Q_c}_2^2=\theta\norm{Q_c}_q^q$ and
$\norm{Q_c}_2^2=(1-\theta)\norm{Q_c}_q^q$ from Proposition~\ref{sp:physical-moments}.
\end{proof}

The proof gives three results that do not require large dimension.
For every $n\ge1$ and every subcritical $p$, Proposition~\ref{sp:fourth}
gives $\dim\Ker_{\cH}L_Q<3+4/(p-1)$. For a centered ground state $Q$,
the tangent spaces to the rotation and translation orbits intersect
only at zero. Thus \eqref{sp:orbitdim} bounds the dimension of the
rotation orbit by $\dim\Ker_{\cH}L_Q-(2n+1)$. When $n\ge2$ and
$p\ge1+4/(4n-3)$, this bound forces invariance under scalar rotations. Moving planes in $t$ and
using minimality then yield $Q\in H_e$ (Theorem~\ref{sp:upper}).
For $n\ge2$, a centered ground state in $H_e$ is nondegenerate if and
only if $\Ker_{\cH}L_Q\cap H_e=\{0\}$ (Theorem~\ref{sp:angular-kernel}).

We use large dimension at two stages. For smaller $p$, we transfer the
problem to the sphere and use a Gaussian approximation to prove
nondegeneracy. By \eqref{sp:orbitdim} the rotation orbit then reduces
to a point. In Section~\ref{sp:symmetric-section} we compare all centered
ground states at a common scale on a disk. A second Gaussian approximation
yields a spectral estimate that rules out both a nonzero difference of
two such states and a nonzero Jacobi field in $H_e$. This step requires
large $n$ even in the range of Theorem~\ref{sp:upper}.

\section{Preliminaries}\label{sp:preliminaries}

Throughout this section, we assume only that $n\ge1$ and $1<p<(d_H+2)/(d_H-2)$.
We establish existence and regularity of ground states. Their decay
allows us to count the independent Jacobi fields generated by translations
and rotations and to prove the orthogonality relations \eqref{sp:jacobi-moments}.

For $g=(z,t)$ and $g_0=(z_0,t_0)$, the group law on the Heisenberg group $\HH^n$ is given by
\[
 g_0\circ g=(z_0+z,t_0+t+2\operatorname{Im}(z_0\cdot\bar z)),
 \qquad z_0\cdot\bar z=\sum_{j=1}^nz_{0,j}\bar z_j.
\]
The Korányi norm is $\rho_H(z,t)=(|z|^4+t^2)^{1/4}$.
For $R>0$, let $B_R=\{g\in\HH^n:\rho_H(g)<R\}$ and $B(g_0,R)=g_0\circ B_R$.
The standard left-invariant horizontal vector fields and the associated
sublaplacian are
\[
 X_j=\partial_{x_j}+2y_j\partial_t,\qquad
 Y_j=\partial_{y_j}-2x_j\partial_t,\qquad
 \Delta_H=\sum_{j=1}^n(X_j^2+Y_j^2).
\]
The derivatives in $\nabla_Hu=(X_1u,\ldots,X_nu,Y_1u,\ldots,Y_nu)$
are understood in the sense of distributions.

For $g_0=(z_0,t_0)$, write $z_0=x_0+iy_0$ with $x_0,y_0\in\R^n$.
Following Malchiodi and Uguzzoni \cite[Lemma~5]{MU}, we parametrize the
translates of a smooth function $u$ by
\[
 u_{g_0}(z,t)=u\bigl(g_0^{-1}\circ(z,t)\bigr)
             =u\bigl(z-z_0,t-t_0-2\operatorname{Im}(z_0\cdot\bar z)\bigr).
\]
Differentiating along the coordinate axes at $g_0=0$ gives
\[
 \partial_{x_{0,j}}u_{g_0}\bigr|_{g_0=0}=-\bar{X}_j u,\qquad
 \partial_{y_{0,j}}u_{g_0}\bigr|_{g_0=0}=-\bar{Y}_j u,\qquad
 \partial_{t_0}u_{g_0}\bigr|_{g_0=0}=-\partial_t u .
\]
Here the right-invariant horizontal fields are
$\bar{X}_j=\partial_{x_j}-2y_j\partial_t$ and $\bar{Y}_j=\partial_{y_j}+2x_j\partial_t$.
The central field is $\partial_t$. The minus signs result from
using $g_0^{-1}$ in the definition of the translate.

For $g_0\in\HH^n$ and $M\in U(n)$, define the left translation and rotation by
\[
 \tau_{g_0}(g)=g_0\circ g,\qquad \rho_M(g)=(Mz,t).
\]
Thus $u_{g_0}=u\circ\tau_{g_0^{-1}}$, and a rotation acts on $u$ by
composition with $\rho_M$.

To differentiate a rotation, let $M(s)$ be a smooth curve in $U(n)$
with $M(0)=I$. Differentiating $M(s)^*M(s)=I$ at $s=0$ shows that
$A=M'(0)$ is skew-Hermitian, that is, $A^*=-A$. Conversely, every such
$A$ is the initial velocity of the curve $M(s)=e^{sA}$ in $U(n)$.
The real vector space of these matrices is the Lie algebra $\mathfrak u(n)$
of $U(n)$. By the chain rule, the derivative of $u(M(s)z,t)$ at $s=0$
depends only on $A$. For smooth $u$ we write
\[
 (\Omega_Au)(z,t)=\frac{d}{ds}u(M(s)z,t)\Bigr|_{s=0}
 =\frac{d}{ds}u(e^{sA}z,t)\Bigr|_{s=0}.
\]

We now relate the quotient $\mathcal Q$ to minimization on the Nehari
manifold. For each nonzero $u\in\cH$, let
\[
 t_u=\biggl(\frac{\norm u_{\cH}^2}{\norm u_q^q}\biggr)^{1/(q-2)} .
\]
Then $t_u u$ is the unique positive multiple of $u$ on $\mathcal N$, and
\[
 I(t_u u)=\Bigl(\frac12-\frac1q\Bigr)\mathcal Q(u)^{q/(q-2)} .
\]
Thus $Q\in\mathcal N$ minimizes $I$ on $\mathcal N$ precisely when it
minimizes $\mathcal Q$ over all nonzero functions in $\cH$. For a ground
state, set $P_Q=\int_{\HH^n}Q(g)^q\dd g=\norm Q_{\cH}^2$. The inequality
$\mathcal Q(u)\ge\mathcal Q(Q)=P_Q^{1-2/q}$ then reads
\begin{equation}\label{sp:minimum}
 \frac{\norm u_{\cH}^2}{P_Q}\ge
 \biggl(\frac{\int_{\HH^n}|u(g)|^q\dd g}{P_Q}\biggr)^{2/q}\qquad(u\in\cH).
\end{equation}
We may vary $Q$ in any direction $w\in\cH$.
Differentiating $\mathcal Q(Q+\varepsilon w)$ at $\varepsilon=0$
and using $\norm Q_{\cH}^2=\norm Q_q^q$ gives the weak equation
\[
 \int_{\HH^n}(\nabla_H Q\cdot\nabla_H w+Qw)\dd g=\int_{\HH^n}Q^p w\dd g .
\]
The same calculation applies to any nonnegative Nehari minimizer.

A function $\psi\in\cH$ belongs to $\Ker_{\cH}L_Q$ if and only if
$\int_{\HH^n}(\nabla_H\psi\cdot\nabla_H w+(1-pQ^{p-1})\psi w)\dd g=0$
for every $w\in\cH$.

\begin{proposition}\label{sp:basic}
For $n\ge1$ and $1<p<(d_H+2)/(d_H-2)$, positive full-space ground states exist.
Every such ground state $Q$ is smooth, bounded and strictly positive,
and tends to zero uniformly at infinity. For all
$Z_i,Z_j\in\{X_1,\ldots,X_n,Y_1,\ldots,Y_n\}$ we have
\[
 Q,\quad |\nabla_HQ|,\quad Z_iZ_jQ,\quad \partial_tQ
 \ \in L^2\bigl(\HH^n,(1+|z|^4+t^2)\dd g\bigr).
\]

Left translations and unitary rotations preserve the equation and the
energy. The maps $g_0\mapsto Q\circ\tau_{g_0}$ and
$M\mapsto Q\circ\rho_M$ are continuous in $\cH$.
The one-parameter orbits through $Q$ are differentiable, and
\[
 \bar{X}_j Q,\ \bar{Y}_j Q,\ \partial_t Q,\ \Omega_AQ\in\Ker_{\cH}L_Q
 \qquad(1\le j\le n,\ A\in\mathfrak u(n)).
\]
\end{proposition}
\begin{proof}
By \cite[Theorem~4.3]{RTY}, $I$ attains its minimum on $\mathcal N$.
Indeed, we take the exponent denoted by $p$ there to be $2$, set
$a_1=1$, $a_2=0$ and use $-\Delta_H$ for both Rockland operators.
The required range is then $2<q<2d_H/(d_H-2)$. The identity
$\norm{(-\Delta_H)^{1/2}u}_2^2=\norm{\nabla_Hu}_2^2$ on $C_c^\infty(\HH^n)$
identifies the energy space with $\cH$ by density.

Let $v$ be a minimizer. By Lemma~\ref{r1:energy-tools},
$\mathcal Q(|v|)\le\mathcal Q(v)$, so $|v|$ also minimizes $\mathcal Q$.
Scaling $|v|$ to lie on $\mathcal N$ gives a nonnegative minimizer
$Q=t_{|v|}|v|$ satisfying the weak equation above.
By Lemma~\ref{r1:regularity}, every such minimizer is smooth, bounded
and strictly positive, with uniform decay at infinity.
The weighted estimates follow from Lemma~\ref{r1:weighted}.

The maps $\tau_{g_0}$ and $\rho_M$ preserve Haar measure and
the horizontal metric, hence preserve the weak equation, the Nehari
constraint and the energy. By Lemma~\ref{r1:generators}, the orbit maps
are continuous in $\cH$ and differentiable along one-parameter subgroups.
Differentiating the equation along the coordinate translations
and rotations gives $L_Q(DQ)=0$ for each of the stated fields $D$.
\end{proof}

The weighted estimates in Proposition~\ref{sp:basic} ensure that the
barycenter $c(Q)$ is well defined. Its behavior under translations and
rotations gives a lower bound for the dimension of $\Ker_{\cH}L_Q$.

\begin{proposition}\label{sp:orbits}
Let $Q$ be a ground state. Then
\[
 c(Q\circ\tau_{g_0})=g_0^{-1}\circ c(Q),\qquad
 c(Q\circ\rho_M)=\rho_{M^{-1}}(c(Q)).
\]
In particular, $Q_c=Q\circ\tau_{c(Q)}$ is the unique centered
left translate of $Q$.

Suppose that $Q$ is centered and let
$G_Q=\{M\in U(n):Q\circ\rho_M=Q\}$.
The translation and rotation directions span subspaces of
$\Ker_{\cH}L_Q$ of dimensions $2n+1$ and $n^2-\dim G_Q$,
respectively. These two subspaces intersect only at zero. Hence
\begin{equation}\label{sp:orbitdim}
 \dim\Ker_{\cH}L_Q\ge 2n+1+n^2-\dim G_Q.
\end{equation}
\end{proposition}
\begin{proof}
Let $M_Q=\int_{\HH^n}Q^2\dd g$ and denote by $|g|$ the Euclidean norm
of $(z,t)$. By Proposition~\ref{sp:basic}, $|g|Q\in L^2$, so
$\int_{\HH^n}|g|Q^2\dd g<\infty$. Writing $c(Q)=(\zeta,s)$ and changing
variables $h=g_0\circ g$, we obtain from the group law
\[
 \begin{aligned}
 c(Q\circ\tau_{g_0})
 &=\frac{1}{M_Q}\int_{\HH^n}g\,Q(g_0\circ g)^2\dd g
  =\frac{1}{M_Q}\int_{\HH^n}(g_0^{-1}\circ h)\,Q(h)^2\dd h\\
 &=\bigl(\zeta-z_0,s-t_0-2\operatorname{Im}(z_0\cdot\bar\zeta)\bigr)
  =g_0^{-1}\circ c(Q).
 \end{aligned}
\]
Thus $Q\circ\tau_{g_0}$ is centered if and only if $g_0=c(Q)$.
Similarly, the change of variables $h=\rho_M(g)$ gives
$c(Q\circ\rho_M)=(M^{-1}\zeta,s)=\rho_{M^{-1}}(c(Q))$.

Suppose now that $c(Q)=0$. Rotations fix the barycenter, whereas every
nontrivial translation moves it. For $\psi$ in the real span of the
translation and rotation directions, the first variation of the
barycenter is given by
\[
 b_Q(\psi)=\frac{2}{M_Q}\int_{\HH^n}(z,t)Q\psi\dd g.
\]
For $D=\bar X_j,\bar Y_j,\partial_t$ or $\Omega_A$ and each real
coordinate function $\phi$, integration by parts gives
\[
 2\int_{\HH^n}\phi Q\,DQ\dd g=-\int_{\HH^n}(D\phi)Q^2\dd g .
\]
Since the flow of $D$ preserves Haar measure, the identity holds with
$\chi_R\phi$ in place of $\phi$, where $\chi_R(g)=\chi(g/R)$ in Euclidean
coordinates and $\chi$ is a smooth cutoff equal to one on the unit ball
and zero outside the ball of radius two. The coefficients of $D$ grow
at most linearly, so $|D\chi_R|$ is uniformly bounded and supported in
$\{R\le |g|\le2R\}$ for $R\ge1$. The cutoff error tends to zero since
$|g|Q^2$ is integrable. Dominated convergence applies to the remaining
terms because $|g|Q,DQ\in L^2$ and $|D\phi|\le C(1+|g|)$.

For $a,b\in\R^n$ and $r\in\R$, set
\[
 D=\sum_{j=1}^n(a_j\bar X_j+b_j\bar Y_j)+r\partial_t.
\]
We have $Dz=a+ib$ and $Dt=r+2(b\cdot x-a\cdot y)$, while
$\Omega_A z=Az$ and $\Omega_A t=0$. Since $Q$ is centered, all terms
linear in $x$ and $y$ integrate to zero against $Q^2$. Thus
\[
 b_Q(DQ)=-(a+ib,r),\qquad b_Q(\Omega_A Q)=0.
\]
In particular, $DQ=\Omega_A Q$ implies $a=b=0$ and $r=0$.
Hence the $2n+1$ translation directions are linearly independent and
their span intersects the space of rotation directions only at zero.

To count the independent rotation directions, consider the real linear
map $A\mapsto\Omega_AQ$ on $\mathfrak u(n)$. A skew-Hermitian matrix
is determined by $n$ purely imaginary diagonal entries and $n(n-1)/2$
complex entries above the diagonal. Thus $\dim_{\R}\mathfrak u(n)=n^2$.

We claim that the kernel of this map is the tangent space to $G_Q$ at
the identity. By Proposition~\ref{sp:basic}, $M\mapsto Q\circ\rho_M$ is
continuous, so $G_Q$ is closed in $U(n)$. By the closed subgroup theorem,
$G_Q$ is a smooth submanifold of $U(n)$. Its tangent space at the identity
consists of the initial velocities $A=M'(0)$ of smooth curves $M(s)$ in
$G_Q$ with $M(0)=I$. For any such curve, differentiating
$Q(M(s)z,t)=Q(z,t)$ at $s=0$ gives $\Omega_AQ=0$.
Conversely, if $\Omega_AQ=0$, then for every $s$,
\[
 \frac{d}{ds}Q(e^{sA}z,t)=(\Omega_AQ)(e^{sA}z,t)=0.
\]
Thus $Q(e^{sA}z,t)=Q(z,t)$ for all $s$, so the curve $e^{sA}$ lies
in $G_Q$ and has initial velocity $A$. This proves the claim.

The kernel therefore has dimension $\dim G_Q$. By the rank--nullity
theorem, the rotation directions span a space of dimension $n^2-\dim G_Q$.
By Proposition~\ref{sp:basic}, both the translation and rotation directions
belong to $\Ker_{\cH}L_Q$. The estimate \eqref{sp:orbitdim} now follows.
\end{proof}

By Proposition~\ref{sp:orbits}, uniqueness up to translation reduces
to showing that any two centered ground states coincide. To compare
them, we use the fact that their $L^2$ and $L^q$ norms agree. The first
variations of both norms vanish along every Jacobi field.

\begin{proposition}\label{sp:physical-moments}
For a full-space ground state $Q$, write $P_Q=\norm Q_q^q$ and $M_Q=\norm Q_2^2$. Then
\[
 \norm Q_{\cH}^2=P_Q,\qquad
 I(Q)=\frac{p-1}{2(p+1)}P_Q,\qquad
 M_Q=\frac{2-n(p-1)}{p+1}P_Q.
\]
In particular, $P_Q$ and $M_Q$ depend only on $n$ and $p$.
Every $\psi\in\Ker_{\cH}L_Q$ satisfies
\begin{equation}\label{sp:jacobi-moments}
 \int_{\HH^n}Q^p\psi\dd g=0,\qquad \int_{\HH^n}Q\psi\dd g=0.
\end{equation}
\end{proposition}
\begin{proof}
The Nehari identity gives $\norm Q_{\cH}^2=P_Q$ and therefore
$I(Q)=(1/2-1/q)P_Q$. The minimum of $\mathcal Q(Q\circ\delta_\lambda)$
is attained at $\lambda=1$, so the formula for $\lambda_{\min}$ in Section~1
yields $M_Q=(1-\theta)P_Q$. Since all ground states have the same energy,
$P_Q$ and $M_Q$ depend only on $n$ and $p$.

Equation~\eqref{sp:pde} gives $L_QQ=-(p-1)Q^p$.
To prove the second orthogonality relation in \eqref{sp:jacobi-moments},
we vary the coefficient of the linear term.
For $\omega>0$, the homogeneity of $\Delta_H$ gives
\[
 -\Delta_HQ_\omega+\omega Q_\omega=Q_\omega^p,\qquad
 \text{where}\quad Q_\omega=\omega^{1/(p-1)}Q\circ\delta_{\sqrt\omega}.
\]
Since $Q$ is smooth, we can differentiate this equation pointwise at
$\omega=1$ to obtain $L_QS_Q=-Q$, where
\[
 S_Q=\frac{\partial Q_\omega}{\partial\omega}\Bigr|_{\omega=1}
 =\frac{Q}{p-1}+\frac12\sum_{j=1}^n(x_jX_jQ+y_jY_jQ)+t\partial_tQ.
\]
Here the $\partial_t$ terms in $x_jX_j+y_jY_j$ cancel.
Lemma~\ref{r1:weighted} bounds $|S_Q|+|\nabla_H S_Q|$ by a polynomial
in $|g|$ times $Q$. Since the same lemma gives $|g|^kQ\in L^2$ for
every integer $k\ge0$, we have $S_Q\in\cH$.

Let $\psi\in\Ker_{\cH}L_Q$. Since $Q,Q^p\in L^2$, a density argument
allows us to test $L_QQ=-(p-1)Q^p$ and $L_QS_Q=-Q$ with $\psi$.
By symmetry of the weak form, both left-hand sides vanish because
$L_Q\psi=0$. This proves \eqref{sp:jacobi-moments}.
\end{proof}

\section{Automatic symmetry of ground states}\label{sp:automatic-symmetry}

For a centered ground state $Q$, \eqref{sp:orbitdim} bounds the dimension
of its rotation orbit by $\dim\Ker_{\cH}L_Q-(2n+1)$. To see when this
forces symmetry, write
\[
 \kappa=\frac{(d_H-2)(p-1)}4,\qquad \gamma=1-\kappa,\qquad \alpha=p-1=\frac{4\kappa}{d_H-2}.
\]
When $2n/(4n-3)\le\kappa<1$, a fourth-moment estimate suffices to
prove invariance under scalar rotations. For $0<\kappa\le3/4$ and
large $n$, we prove that the kernel consists of translation derivatives,
which implies $G_Q=U(n)$. The ranges overlap for $n\ge3$.

\begin{proposition}\label{sp:fourth}
Let $n\ge1$, $1<p<(d_H+2)/(d_H-2)$ and let $Q$ be a full-space
ground state. For $0\ne\psi\in\Ker_{\cH}L_Q$, set
\[
 f=\psi/Q,\qquad \mathrm{d}\nu(g)=\frac{Q(g)^{p+1}}{P_Q}\dd g,\qquad
 m_j=\int_{\HH^n} f^j\dd\nu .
\]
Then $f\in L^\infty$, $m_1=m_3=0$, and
\begin{equation}\label{sp:dim}
 m_4\le R_pm_2^2,\qquad R_p=\frac{3(3p+1)}{5p-1}<3,\qquad \dim\Ker_{\cH}L_Q<3+\frac4{p-1}.
\end{equation}
\end{proposition}
\begin{proof}
To justify the variations below, we first prove $|\psi|\le CQ$.
By Lemma~\ref{r1:regularity}, both $Q$ and $\psi$ are smooth, and
$Q$ is positive, bounded and tends uniformly to zero at infinity.
Set $e=Q-Q^p$. Since $Q$ is bounded, $Q^p\in\cH$. The equation for $Q$ yields
\[
 L_QQ=-\alpha Q^p,\qquad L_Qe=p\alpha Q^{p-2}|\nabla_HQ|^2\ge0.
\]
Choose $R$ so large that $pQ^{p-1}\le1/2$ and $e\ge Q/2$ outside $B_R$.
Since $e>0$ on the compact annulus $R\le\rho_H(g)\le R+1$,
we can choose $C>0$ such that $|\psi|\le Ce$ there.
Set $w=(\psi-Ce)_+$ outside $B_R$ and extend it by zero inside $B_R$.
Since $w$ vanishes on this annulus, Lemma~\ref{r1:energy-tools} gives $w\in\cH$.
By cutting off $w$ at infinity and then smoothing, we can approximate it
in $\cH$ by nonnegative functions in $C_c^\infty(\HH^n\setminus\overline{B_R})$.
As $Q$ is bounded, we may therefore test $L_Q(\psi-Ce)\le0$ with $w$ to obtain
\[
 \int_{\HH^n}\bigl(|\nabla_Hw|^2+(1-pQ^{p-1})w^2\bigr)\dd g\le0.
\]
Since $1-pQ^{p-1}\ge1/2$ outside $B_R$, it follows that $w=0$
and hence $\psi\le Ce$ there. Applying the same argument to $-\psi$,
we obtain $|\psi|\le Ce\le CQ$ outside $B_R$.
By continuity and the positivity of $Q$, the estimate $|\psi|\le CQ$
holds throughout $\HH^n$ after increasing $C$ if necessary.

Let $h$ be smooth and bounded with $Q\nabla_Hh\in L^2$.
This class is closed under multiplication and contains all polynomials
in $f$, since $f$ is bounded and $Q\nabla_Hf=\nabla_H\psi-f\nabla_HQ\in L^2$.
Testing the equation for $Q$ with $Qh^2$ and applying \eqref{sp:minimum}
to $Qh$, we obtain
\[
 \frac{\norm{Qh}_{\cH}^2}{P_Q}
 =\int h^2\dd\nu+\frac1{P_Q}\int_{\HH^n}Q^2|\nabla_Hh|^2\dd g
 \ge\biggl(\int |h|^q\dd\nu\biggr)^{2/q}.
\]
Writing $\psi=Qf$ turns the Jacobi equation into a weighted eigenvalue
problem in $L^2(\nu)$ with eigenvalue $\alpha$. Indeed, testing
$L_Q(Qf)=0$ with $Qh$ and the equation for $Q$ with $Qfh$, then subtracting, gives
\[
 \frac1{P_Q}\int_{\HH^n}Q^2\nabla_H f\cdot\nabla_Hh\dd g
       =\alpha\int fh\dd\nu.
\]
Taking $h=1,f,f^3$ gives $m_1=0$ and
\[
 \int_{\HH^n}Q^2|\nabla_Hf|^2\dd g=\alpha P_Q m_2,\qquad
 3\int_{\HH^n}Q^2 f^2|\nabla_H f|^2\dd g=\alpha P_Q m_4.
\]

Since $f$ is bounded, $1+\varepsilon f>0$ for small $|\varepsilon|$.
Taking $h=1+\varepsilon f$ in the variational inequality above and
subtracting $1+pm_2\varepsilon^2$ from both sides gives
\[
 0\ge\frac{p\alpha}{3}m_3\varepsilon^3+O(\varepsilon^4).
\]
As $\varepsilon$ may have either sign, $m_3=0$.

To bound $m_4$, we apply the same inequality to
$1+\varepsilon f+\varepsilon^2h$, where $\int h\dd\nu=0$.
Since $f$ and $h$ are bounded, the Taylor expansion is uniform in $g$.
The weighted equation for $f$ and the identity $m_3=0$ give the same
cubic term $2p\varepsilon^3\int fh\dd\nu$ on both sides.
Comparing the coefficients of $\varepsilon^4$ yields
\[
 \frac1{P_Q}\int_{\HH^n}Q^2|\nabla_H h|^2\dd g-\alpha\int(h^2+pf^2h)\dd\nu
 -\frac{p\alpha(p-2)}{12}m_4+\frac{p^2\alpha}{4}m_2^2\ge0.
\]
The term in $m_2^2$ comes from the quadratic term in the Taylor expansion
of $t^{2/q}$ at $t=1$.

Since $\int f^2h\dd\nu=\int(f^2-m_2)h\dd\nu$, we take
$h=c(f^2-m_2)$. By the identity for $m_4$, the gradient term then equals
$4\alpha c^2m_4/3$. Completing the square in $c$ gives
\[
 \Bigl[(c+p/2)^2-\frac{8p}{5p-1}(c-c_0)^2\Bigr]m_4
 \le R_p(c+p/2)^2m_2^2,\qquad c_0=\frac{p+1}{4}.
\]
Taking $c=c_0$ gives the best bound in this family, $m_4\le R_pm_2^2$.

To bound the dimension of the kernel, we apply the fourth-moment estimate
to linear combinations of Jacobi fields. Choose a basis $\psi_1,\ldots,\psi_m$
of an arbitrary $m$-dimensional subspace of the kernel so that the functions
$f_i=\psi_i/Q$ are orthonormal in $L^2(\nu)$.
Write $\mathbf f=(f_1,\ldots,f_m)$. For $a\in S^{m-1}$, we have
$\int(a\cdot\mathbf f)^2\dd\nu=1$, so $\int(a\cdot\mathbf f)^4\dd\nu\le R_p$.
By rotation invariance, the average of $(a\cdot b)^4$ over $a\in S^{m-1}$
is $c|b|^4$ for $b\in\R^m$. Applying $\Delta_b^2$ to both sides gives
$24=8m(m+2)c$. Averaging the fourth-power bound over $a$ and using
Cauchy--Schwarz with $\int|\mathbf f|^2\dd\nu=m$, we obtain
\[
 \frac{3m}{m+2}\le\frac{3}{m(m+2)}\int|\mathbf f|^4\dd\nu\le R_p.
\]
Thus $m\le(3p+1)/\alpha=3+4/\alpha$, so the kernel is finite dimensional.

It remains to exclude equality. Suppose that $m=\dim\Ker_{\cH}L_Q=3+4/\alpha$.
Both inequalities above are then equalities. The continuous function
$a\mapsto\int(a\cdot\mathbf f)^4\dd\nu$ has spherical average $R_p$
and is bounded above by $R_p$, so it equals $R_p$ on $S^{m-1}$.
For each such $a$, set $f=a\cdot\mathbf f$. Equality holds in the
fourth-order inequality for $h=c_0(f^2-1)$. Given $\eta\in C_c^\infty(\HH^n)$,
replace $h$ by $h+s\bigl(\eta-\int\eta\dd\nu\bigr)$ so that its integral remains zero.
The left-hand side is nonnegative for all $s$ and vanishes at $s=0$.
Its derivative there is therefore zero, which gives
\[
 \frac{c_0}{P_Q}\int_{\HH^n}Q^2\nabla_H(f^2)\cdot\nabla_H\eta\dd g
       =\alpha(c_0+p/2)\int(f^2-1)\eta\dd\nu.
\]
Testing the weighted equation with $f\eta$ gives
\[
 \frac{1}{P_Q}\int_{\HH^n} Q^2\nabla_H(f^2)\cdot\nabla_H\eta\dd g
 =2\alpha\int f^2\eta\dd\nu
 -\frac{2}{P_Q}\int_{\HH^n} Q^2|\nabla_H f|^2\eta\dd g .
\]
Combining these identities with $c_0=(p+1)/4$ and using the smoothness
of $Q$ and $f$, we obtain
\[
 2(p+1)|\nabla_H f|^2=\alpha Q^\alpha\bigl(3p+1-\alpha f^2\bigr).
\]
Fix $g\in\HH^n$. The conditions $f(g)=0$ and $\nabla_Hf(g)=0$ impose
$2n+1$ homogeneous linear equations on the coefficients of $f=a\cdot\mathbf f$.
Since $p$ is subcritical, $m=3+4/\alpha>2n+1$, so we can choose a unit
vector $a$ satisfying all these equations. Evaluating the last identity
at $g$ gives $0=\alpha(3p+1)Q(g)^\alpha$, contradicting $Q(g)>0$.
This proves \eqref{sp:dim}.
\end{proof}

Birindelli and Prajapat \cite{BP} used moving planes on $\HH^n$ for
cylindrical solutions of $-\Delta_Hu=u^p$. For \eqref{sp:pde}, invariance
under scalar rotations suffices to reflect a solution in $t$. For ground
states, minimality then yields full cylindrical symmetry.

\begin{proposition}\label{sp:phase}
Let $Q$ be a nonzero nonnegative finite-energy solution of \eqref{sp:pde}
satisfying
\[
 Q(e^{i\theta}z,t)=Q(z,t)\qquad\text{for all }\theta\in\R.
\]
Then $Q$ is symmetric about a unique plane $t=t_*$. If $t_*=0$, then
\[
 Q_t(g)<0\quad(z\ne0,\ t>0),\qquad
 Q_t(g)>0\quad(z\ne0,\ t<0),\qquad Q_{tt}(z,0)\le0.
\]
If $Q$ is a ground state, then $Q$ is cylindrical and $t_*$ is the
$t$-coordinate of $c(Q)$. In particular, if $Q$ is centered, then
$t_*=0$ and $Q\in H_e$.
\end{proposition}
\begin{proof}
Invariance under scalar rotations allows us to move planes in the
$t$-direction. By Lemma~\ref{r1:regularity}, $Q$ is smooth, bounded
and positive, and decays uniformly at infinity. For $z=(x,y)\in\R^{2n}$,
set $Jz=(y,-x)$ and $T_J=(Jz)\cdot\nabla_z$. Then
\[
 \Delta_H=\mathcal A+4T_J\partial_t,\qquad
 \mathcal A=\Delta_z+4|z|^2\partial_t^2,\qquad
 |\nabla_HQ|^2=|\nabla_zQ|^2+4|z|^2Q_t^2+4(T_JQ)Q_t.
\]
Since $e^{sJ}z=e^{-is}z$, differentiating $Q(e^{sJ}z,t)=Q(z,t)$
at $s=0$ gives $T_JQ=0$.
Consequently $-\mathcal A Q+Q=Q^p$, and both $|\nabla_zQ|$ and
$|z|Q_t$ belong to $L^2$.

For $\lambda\in\R$, define $\Sigma_\lambda=\{t>\lambda\}$,
$Q_\lambda(z,t)=Q(z,2\lambda-t)$ and $w_\lambda=Q_\lambda-Q$.
Reflection across $t=\lambda$ preserves $\mathcal A$ and the above
$L^2$ bounds. Since $T_JQ_\lambda=0$, we have $Q_\lambda\in\cH$ and
$Q_\lambda$ solves \eqref{sp:pde}.

Let $\eta_\lambda=(Q-Q_\lambda)_+$ in $\Sigma_\lambda$ and extend it
by zero elsewhere. Since $Q-Q_\lambda$ vanishes on $t=\lambda$, this
extension is locally Lipschitz and satisfies
\[
 \nabla_H\eta_\lambda=\chi_{D_\lambda}\nabla_H(Q-Q_\lambda),
 \qquad D_\lambda=\{g\in\Sigma_\lambda:Q(g)>Q_\lambda(g)\}.
\]
Thus $\eta_\lambda\in\cH$. By Lemma~\ref{r1:energy-tools}, we may
test the difference of the two equations against $\eta_\lambda$ to obtain
\[
 \norm{\eta_\lambda}_{\cH}^2
 =\int_{D_\lambda}(Q^p-Q_\lambda^p)\eta_\lambda\dd g
 \le p\int_{D_\lambda}Q^{p-1}\eta_\lambda^2\dd g .
\]

Choose a compact set $K$ outside which $pQ^{p-1}\le1/2$.
For large $\lambda$, $\Sigma_\lambda\cap K=\varnothing$, so the estimate
gives $\eta_\lambda=0$ and hence $w_\lambda\ge0$ in $\Sigma_\lambda$. Set
\[
 t_*=\inf\{a\in\R:w_\lambda\ge0\text{ in }\Sigma_\lambda
                       \text{ for every }\lambda\ge a\}.
\]
If $t_*=-\infty$, then $Q(z,2\lambda)\ge Q(z,0)>0$ for all
$\lambda<0$, contrary to decay. Thus $t_*$ is finite, and by
continuity $w_\lambda\ge0$ in $\Sigma_\lambda$ for all $\lambda\ge t_*$.

We claim that $w_{t_*}\equiv0$. For every $\lambda\ge t_*$,
we have $(-\mathcal A+1)w_\lambda=Q_\lambda^p-Q^p\ge0$ in $\Sigma_\lambda$.
The operator is locally uniformly elliptic on
$\Sigma_\lambda\cap\{z\ne0\}$, which is connected since $2n\ge2$.
If $w_{t_*}$ were not identically zero, the strong minimum principle
would give $w_{t_*}>0$ throughout $\Sigma_{t_*}\cap\{z\ne0\}$.
We show that the plane could then be moved further.

Indeed, as $\lambda$ approaches $t_*$ from below, continuity gives
$\chi_{D_\lambda}\to0$ except possibly on $t=t_*$ or $z=0$.
Thus $|D_\lambda\cap K|\to0$ by dominated convergence. With
$M=p\norm Q_\infty^{p-1}$, H\"older's inequality on $D_\lambda\cap K$
and the horizontal Sobolev inequality give
\[
 \norm{\eta_\lambda}_{\cH}^2\le \tfrac12\norm{\eta_\lambda}_2^2+
 C_n^2 M |D_\lambda\cap K|^{2/d_H}\norm{\nabla_H\eta_\lambda}_2^2 .
\]
For $\lambda<t_*$ sufficiently close to $t_*$, the last
coefficient is at most $1/2$. Hence $\eta_\lambda=0$ and $w_\lambda\ge0$
in $\Sigma_\lambda$, contrary to the definition of $t_*$.
We conclude that $Q(z,2t_*-t)=Q(z,t)$ everywhere.
Two different reflection planes would give a nonzero period in $t$,
which is incompatible with positivity and decay.

After a central translation we may assume $t_*=0$.
For every $\lambda>0$, uniqueness of the plane and the strong
minimum principle give $w_\lambda>0$ on
$\Sigma_\lambda\cap\{z\ne0\}$. Since $\mathcal A$ is uniformly elliptic
in a neighborhood of each $(z,\lambda)$ with $z\ne0$, Hopf's boundary
point lemma yields
\[
 -2Q_t(z,\lambda)=\partial_t w_\lambda(z,\lambda)>0.
\]
The opposite sign for $t<0$ follows by evenness. By continuity,
$Q_t(z,t)\le0$ for all $z$ and $t>0$. Since $Q_t(z,0)=0$, we obtain
$Q_{tt}(z,0)\le0$ by taking the right derivative at $t=0$.

Now suppose that $Q$ is a full-space ground state. We use its minimizing
property to prove cylindrical symmetry. For functions even in $t$, every
orthogonal transformation of $z$ preserves the horizontal Dirichlet energy.
Indeed, if $u$ is smooth and even in $t$, then $4(T_Ju)u_t$ is odd in $t$, so
\[
 \tfrac12\bigl(|\nabla_Hu(z,t)|^2+|\nabla_Hu(z,-t)|^2\bigr)
 =|\nabla_z u(z,t)|^2+4|z|^2u_t(z,t)^2 .
\]
For $O\in O(2n)$ put $Q_O(z,t)=Q(Oz,t)$. Integrating this identity
and changing variables gives $\norm{Q_O}_{\cH}=\norm Q_{\cH}$.
Since $\norm{Q_O}_q=\norm Q_q$, $Q_O$ also minimizes $I$ on $\mathcal N$
and hence solves \eqref{sp:pde} by the argument following \eqref{sp:minimum}.

In the equation for $Q_O$, the only term odd in $t$ is
$-4T_J\partial_t Q_O$. Subtracting the equation at $-t$ from that at $t$
gives $\partial_t(T_JQ_O)=0$. For fixed $z$ and $s$, the difference
\[
 Q_O(e^{sJ}z,t)-Q_O(z,t)=\int_0^s (T_JQ_O)(e^{aJ}z,t)\dd a
\]
is therefore independent of $t$. Its limit as $t\to\infty$ is zero by
Proposition~\ref{sp:basic}. Differentiating in $s$ at zero gives
$T_JQ_O=0$. In the original coordinates this reads
$(OJO^{-1}z)\cdot\nabla_z Q(z,t)=0$ for every $O\in O(2n)$.

Fix $z\ne0$ and a unit vector $v\perp z$. For any unit vector $e$,
the pairs $(e,Je)$ and $(z/|z|,v)$ are orthonormal, so we can choose
$O\in O(2n)$ such that
\[
 Oe=\frac{z}{|z|},\qquad OJe=v.
\]
Then $OJO^{-1}z=|z|v$, so $v\cdot\nabla_zQ(z,t)=0$. Thus all tangential
derivatives of $Q$ vanish on each sphere $|z|=r>0$. Since these spheres
are connected, $Q$ depends only on $(|z|,t)$.

Central translations preserve cylindrical symmetry, so the original
ground state is cylindrical as well. Since $tQ^2\in L^1$ by the proof
of Proposition~\ref{sp:orbits}, reflection across $t=t_*$ gives
\[
 \int_{\HH^n}tQ^2\dd g=\int_{\HH^n}(2t_*-t)Q^2\dd g,\qquad
 t_*=\frac{1}{M_Q}\int_{\HH^n}tQ^2\dd g .
\]
Thus $t_*$ is the $t$-coordinate of $c(Q)$. If $Q$ is centered,
then $t_*=0$ and $Q\in H_e$.
\end{proof}

We now use the dimension estimate in Proposition~\ref{sp:fourth}
to establish invariance under scalar rotations.

\begin{theorem}\label{sp:upper}
Let $n\ge2$ and let $Q$ be any full-space ground state. If
\[
 1+\frac4{4n-3}\le p<\frac{d_H+2}{d_H-2},
 \qquad\text{equivalently}\qquad
 \frac{2n}{4n-3}\le\kappa<1,
\]
then the centered left translate $Q_c$ of $Q$ belongs to $H_e$.
\end{theorem}
\begin{proof}
By Proposition~\ref{sp:orbits}, we may assume that $Q$ is centered.
For $p$ in the stated range, \eqref{sp:dim} gives
$\dim\Ker_{\cH}L_Q<3+4/(p-1)\le4n$.
Combining this with \eqref{sp:orbitdim}, we obtain
\[
 2n+1+n^2-\dim G_Q\le\dim\Ker_{\cH}L_Q\le4n-1,\qquad
 \dim G_Q\ge n^2-2n+2.
\]
Let $G_Q^\circ$ denote the connected component of $G_Q$ containing the
identity. It is a closed subgroup of $U(n)$ with $\dim G_Q^\circ=\dim G_Q$.
By Isaev's classification \cite[Lemma~4.4]{Isaev}, up to unitary conjugation
$G_Q^\circ$ is $U(n)$, $SU(n)$ or $U(n-1)\times U(1)$, with two further
possibilities for $n=4$, namely $\operatorname{Sp}(2)$ and
$e^{i\R}\operatorname{Sp}(2)$. The block diagonal group contains all scalar
rotations. Each of the other groups acts transitively on the unit sphere.
Indeed, for $\operatorname{Sp}(2)$ this follows by extending any unit vector
in the quaternionic plane to an orthonormal basis. Thus in every case
$Q(e^{i\theta}z,t)=Q(z,t)$ for all $\theta\in\R$.

Since $Q$ is centered, Proposition~\ref{sp:phase} gives $Q\in H_e$.
\end{proof}

We turn to $0<\kappa\le3/4$. To compare the linearized operator with
a harmonic oscillator, we first normalize the ground state on the sphere.
The condition $c(Q)=0$ centers $Q^2\dd g$ on the group. Here we seek a
translated and rescaled ground state $v$ for which the image of
$v^q\dd g$ under the Cayley transform has zero barycenter on the sphere. This normalization works
for all $0<\kappa<1$. For related normalizations on spheres, see
Onofri \cite{Onofri}, Chang and Yang \cite[Appendix]{CY},
Li \cite[Section~5]{Li1995} and Li, Lu and Lu \cite{LLL}.

Let $\sigma_m$ denote the normalized surface measure on
$S^{2m+1}\subset\CC^{m+1}$ and $\nabla_S$ the gradient with respect to
the standard metric on the sphere. The horizontal space at $\xi$ is
$H_\xi=\{v\in T_\xi S^{2m+1}:v\perp i\xi\}$.
The horizontal gradient $\nabla_b\Phi(\xi)$ is the orthogonal projection
of $\nabla_S\Phi(\xi)$ onto $H_\xi$. Set
\[
 E_m(\Phi)=\frac14\int_{S^{2m+1}}|\nabla_b\Phi|^2\dd\sigma_m,
 \qquad \mathcal E_m(\Phi)=E_m(\Phi)+\frac{m^2}4\norm\Phi_2^2.
\]
Let $\mathcal F_m$ be the completion of $C^\infty(S^{2m+1};\R)$ in the
norm $\mathcal E_m^{1/2}$ and $A_S$ the nonnegative self-adjoint operator
associated with $E_m$.

For $g=(z,t)\in\HH^n$ and $\xi=(\xi',\zeta)\in S^{2n+1}$ with $\zeta\ne-1$,
the Cayley transform and its associated weight are
\[
 \mathcal C(g)=\biggl(\frac{2z}{1+|z|^2-it},
                    \frac{1-|z|^2+it}{1+|z|^2-it}\biggr),\qquad
 w_{\mathcal C}(\xi)=|1+\zeta|^{-2}.
\]
For $\Phi\in\mathcal F_n$, set
\[
 D(\Phi)=\frac4nE_n(\Phi),\qquad
 P(\Phi)=\int w_{\mathcal C}\Phi^2\dd\sigma_n,\qquad
 N_q(\Phi)=\int w_{\mathcal C}^{\gamma}|\Phi|^q\dd\sigma_n.
\]
We call $\Phi$ admissible if $\norm\Phi_{L^2(\sigma_n)}=1$ and $P(\Phi)<\infty$.
For such $\Phi$, define
\[
 G(\Phi)=(1+D(\Phi)/n)^{\kappa d_H/(d_H-2)}
                  \frac{P(\Phi)^\gamma}{N_q(\Phi)}.
\]

\begin{proposition}\label{sp:balance}
Let $0<\kappa<1$ and let $Q$ be a full-space ground state.
For $g_0\in\HH^n$ and $\lambda>0$, set
\[
 v(g)=\lambda^{2/(p-1)}Q(g_0\circ\delta_\lambda(g)),\qquad
 F(\mathcal C(g))=c_v\bigl((1+|z|^2)^2+t^2\bigr)^{n/2}v(g),
\]
where $c_v>0$ is determined by $\norm F_{L^2(\sigma_n)}=1$.
We can choose $g_0$ and $\lambda$ so that $F$ is balanced, in the sense that
\begin{equation}\label{sp:balance-eq}
 \int\xi_i w_{\mathcal C}^{\gamma}F^q\dd\sigma_n=0\qquad(1\le i\le2n+2).
\end{equation}
Here $\xi_1,\ldots,\xi_{2n+2}$ are the real coordinates of $\xi$.
The functions $v$ and $F$ satisfy
\[
 -\Delta_Hv+\lambda^2v=v^p,\qquad
 \Bigl(A_S+\frac{n^2}{4}\Bigr)F+b_\lambda w_{\mathcal C}F
       =a_F w_{\mathcal C}^{\gamma}F^p,
\]
where $b_\lambda=\lambda^2/4$ and $a_F=[4(2^n c_v)^{p-1}]^{-1}$.
Moreover, $F$ is admissible and
\[
 0\le D(F)\le\frac\gamma{1+\kappa/n},\qquad
 1\le G(F)\le G(H)\quad\text{for every admissible }H.
\]
No balance or symmetry condition is imposed on $H$. If $n\ge16$, then
\[
 0\le\log G(F)\le\frac{64\gamma\kappa}{n}.
\]
\end{proposition}
\begin{proof}
Let $\mu$ be the image of $Q^q\dd g/P_Q$ under $\mathcal C$. Since $\mu$
has mass one and is absolutely continuous with respect to $\sigma_n$,
the center of mass lemma of Frank and Lieb \cite[Lemma~B.1]{FL}
gives a ball automorphism $\Psi$ with $\int\Psi\dd\mu=0$.

As in Ho's normalization of the Webster scalar curvature flow
\cite{HoSphere}, we realize the change of variables on the sphere by a
translation and a dilation on $\HH^n$. Let $B$ be the ball automorphism
with boundary values $\mathcal C\circ\tau_{g_0}\circ\delta_\lambda\circ\mathcal C^{-1}$.
For $a=(a',a_{n+1})=\Psi^{-1}(0)$ and $g_0=(z_0,t_0)$, the formula
for $\mathcal C$ gives $B(0)=a$ if
\[
 z_0=\frac{a'}{1+a_{n+1}},\qquad
 t_0=\frac{2\operatorname{Im} a_{n+1}}{|1+a_{n+1}|^2},\qquad
 \lambda=\frac{\sqrt{1-|a|^2}}{|1+a_{n+1}|}.
\]

With this choice, $M=\Psi\circ B$ fixes the origin and is therefore
unitary. Since $B^{-1}=M^{-1}\circ\Psi$, the change of variables
$h=g_0\circ\delta_\lambda(g)$ gives
\[
 \frac{\int_{\HH^n}\mathcal C(g)v(g)^q\dd g}{\int_{\HH^n}v(g)^q\dd g}
 =\int B^{-1}\dd\mu=M^{-1}\int\Psi\dd\mu=0.
\]

The equation for $v$ follows from the homogeneity of $\Delta_H$.
To transfer it to the sphere, write $\xi=\mathcal C(g)$ and
$\Omega(g)=|1+\zeta|=2/((1+|z|^2)^2+t^2)^{1/2}$, so that
$v=(2^nc_v)^{-1}\Omega^n F\circ\mathcal C$.
For $H\in\mathcal F_n$, set $u=\Omega^n(H\circ\mathcal C)$.
With our normalization of $\sigma_n$, the formulas in
\cite[pp.~3, 7]{CLTW} take the form
\[
 \dd\sigma_n(\xi)=c_n\Omega(g)^{d_H}\dd g,\qquad
 c_n\norm{\nabla_Hu}_2^2=4\mathcal E_n(H),\qquad
 c_n=\frac{1}{2|S^{2n+1}|}.
\]
Polarizing the energy identity and changing variables, we obtain
\[
 -\Delta_Hu=4\Omega^{n+2}\bigl[(A_S+n^2/4)H\bigr]\circ\mathcal C
\]
in the weak sense. The Jacobian formula gives
$c_n\norm u_2^2=P(H)$ and $c_n\norm u_q^q=N_q(H)$.
Approximating $v$ in $\cH$ by smooth compactly supported functions,
we deduce from the energy and $L^2$ identities that $F\in\mathcal F_n$
and $P(F)<\infty$. Thus $F$ is admissible. The same change of variables gives
\[
 \frac{v^q\dd g}{\int_{\HH^n}v^q\dd g}
 =\frac{w_{\mathcal C}^{\gamma}F^q}{N_q(F)}\dd\sigma_n .
\]
Integrating $\xi=\mathcal C(g)$ against these measures gives
\eqref{sp:balance-eq} by our choice of $g_0$ and $\lambda$.
The transformation law for $\Delta_H$ yields the equation for $F$.

We now use the balance condition to estimate $D(F)$.
By Proposition~\ref{sp:physical-moments},
\[
 \frac{b_\lambda P(F)}{a_F N_q(F)}
 =\frac{\lambda^2\int_{\HH^n}v^2\dd g}{\int_{\HH^n}v^q\dd g}
 =\frac{M_Q}{P_Q}=\frac{\gamma}{1+\kappa/n}.
\]
Testing the spherical equation with $F$ gives
$\mathcal E_n(F)=a_F N_q(F)-b_\lambda P(F)$.
For fixed $\lambda$, \eqref{sp:minimum} implies that $v$ minimizes
$\norm{\nabla_Hu}_2^2+\lambda^2\norm u_2^2$ subject to $\norm u_q=\norm v_q$.
Equivalently, $F$ minimizes $\mathcal E_n(H)+b_\lambda P(H)$ subject to $N_q(H)=N_q(F)$.
For a smooth real function $h$, set $k=h-\bar h$, where
$\bar h=\int h\dd\nu$ and $\dd\nu=w_{\mathcal C}^{\gamma}F^q\dd\sigma_n/N_q(F)$.
Since $N_q'(F)[Fk]=qN_q(F)\int k\dd\nu=0$, the direction $Fk$ is tangent
to the constraint. The nonnegativity of the constrained second variation gives
\[
 \mathcal E_n(Fk)+b_\lambda P(Fk)\ge pa_F\int w_{\mathcal C}^{\gamma}F^qk^2\dd\sigma_n .
\]
We test the equation for $F$ with $Fk^2$ and subtract the resulting identity to obtain
\begin{equation}\label{r3:index-test}
 (p-1)a_F\int w_{\mathcal C}^{\gamma}F^q(h-\bar h)^2\dd\sigma_n
 \le \tfrac14\int F^2|\nabla_bh|^2\dd\sigma_n .
\end{equation}
By \eqref{sp:balance-eq}, $\int\xi_i\dd\nu=0$ for each $i$. Following
Frank and Lieb \cite[(3.4)--(3.6)]{FL}, we take $h=\xi_i$ in
\eqref{r3:index-test} and sum over $i$. We obtain $(p-1)a_F N_q(F)\le n/2$
since
$\sum_i\xi_i^2=1$ and $\sum_i|\nabla_b\xi_i|^2=2n$, the trace of the
horizontal projection.
Substituting the mass ratio into the energy identity for $F$ gives
\begin{equation}\label{r3:index-size}
 a_F N_q(F)=\frac{n^2}{4\kappa}
       \frac{(1+D(F)/n)(1+\kappa/n)}{1+1/n}.
\end{equation}
The preceding upper bound now gives $D(F)\le\gamma/(1+\kappa/n)$.

For admissible $H$, \cite[Theorem~3.1]{FL} gives
$\norm H_{2d_H/(d_H-2)}^2\le4\mathcal E_n(H)/n^2=1+D(H)/n$.
Combining this sharp Sobolev inequality with H\"older's inequality
and $q=2\gamma+2\kappa d_H/(d_H-2)$, we obtain
\[
 N_q(H)\le P(H)^\gamma\norm H_{2d_H/(d_H-2)}^{2\kappa d_H/(d_H-2)}
 \le P(H)^\gamma(1+D(H)/n)^{\kappa d_H/(d_H-2)}.
\]
Thus $N_q(H)<\infty$ and $G(H)\ge1$. To compare $G(F)$ with $G(H)$,
we now minimize over dilations. For $u=\Omega^n(H\circ\mathcal C)\in\cH$,
the formula in Section~1 shows that $\min_{r>0}\mathcal Q(u\circ\delta_r)^{q/2}$
is a fixed positive multiple of $G(H)$. When $H=F$, taking $r=1/\lambda$
undoes the dilation in $v$ and gives
$u\circ\delta_{1/\lambda}=2^nc_v\lambda^{2/(p-1)}Q\circ\tau_{g_0}$.
Since $Q$ minimizes $\mathcal Q$, the minimum in this case is
$\mathcal Q(Q)^{q/2}$. Hence $G(F)\le G(H)$.

For $n\ge16$ we compare $F$ with $1$. Set $Y=|1+\zeta|^{-2}$ and
$I_s=\int Y^s\dd\sigma_n$. For functions of $\zeta$ alone, integration over
the sphere reduces to integration on the unit disk with weight
$(n/\pi)(1-|\zeta|^2)^{n-1}$. At fixed $r=|\zeta|$, the angular averages
of $Y$ and $Y^2$ are $(1-r^2)^{-1}$ and $(1+r^2)(1-r^2)^{-3}$.
Radial integration gives
\[
 I_1=\frac n{n-1},\qquad I_2=\frac{n(n-1)}{(n-2)(n-3)},\qquad
 \int(Y-I_1)^2\dd\sigma_n=I_2-I_1^2\le4/n.
\]
Since $Y\ge1/4$, the absolute second derivative of $x^\gamma$ on its
range is at most $16\gamma\kappa$. Taylor expansion at $I_1\ge1$ and
integration give $I_\gamma\ge I_1^\gamma(1-32\gamma\kappa/n)$.
The last bound follows from $G(F)\le G(1)=I_1^\gamma/I_\gamma$ and
$-\log(1-x)\le2x$ for $0\le x\le1/2$.
\end{proof}

For $|\zeta|<1$, write $\xi=(\sqrt{1-|\zeta|^2}\,\omega,\zeta)$ with
$\omega\in S^{2n-1}$. To control the variation of $F$ in $\omega$, we use
the following entropy inequality with $m=n-1$.
For $m\ge2$, set $d_H(m)=2m+2$ and $s=2d_H(m)/(d_H(m)-2)$.
The optimizers of the sharp Sobolev inequality on the CR sphere
$S^{2m+1}$, together with zero, form the cone
\[
 \mathcal M_m=\{c|1-\eta\cdot\bar\xi|^{-m}:
                       c\in\R,\ \eta\in\CC^{m+1},\ |\eta|<1\}.
\]

For $\int\dd\mu=1$ and $h\ge0$ with $\int h\dd\mu=1$, write
$\Ent_\mu(h)=\int h\log h\dd\mu$, where $0\log0=0$.

\begin{theorem}\label{sp:critical}
There exists a constant $\beta>0$, independent of $m$, such that
for every integer $m\ge2$ and every real $u\in\mathcal F_m$ with
$\norm u_2=1$,
\begin{equation}\label{sp:entropy-stable}
 \Ent_{\sigma_m}(u^2)
 \le\frac{4(m+1)}{m^2}E_m(u)
       -\frac\beta2\dist_2(u,\mathcal M_m)^2,
\end{equation}
where $\dist_2$ denotes the distance in $L^2(\sigma_m)$.
\end{theorem}
\begin{proof}
With normalized surface measure, the stability theorem of Chen, Lu, Tang
and Wang \cite[Theorem~2.1]{CLTW} gives a constant $\beta>0$, independent
of $m$, such that for every real $u\in\mathcal F_m$,
\[
 \mathcal E_m(u)-\frac{m^2}4\norm u_s^2
 \ge\frac\beta{2m+2}\inf_{v\in\mathcal M_m}\mathcal E_m(u-v).
\]
For $\norm u_2=1$, Jensen's inequality with respect to $u^2\dd\sigma_m$
and the identity $m(s-2)=2$ give
\[
 \Ent_{\sigma_m}(u^2)\le m\log\!\int |u|^s\dd\sigma_m
 =(m+1)\log\norm u_s^2\le(m+1)(\norm u_s^2-1).
\]
Since $\mathcal E_m(u-v)\ge(m^2/4)\norm{u-v}_2^2$, the stability
estimate now gives \eqref{sp:entropy-stable}.
\end{proof}

We fix $\beta$ throughout as in Appendix~\ref{sp:threshold-appendix},
where the local estimate in Lemma~\ref{r3:critical-local} gives an explicit choice.

We next compare $F$ with a trial function $V$ depending only on the
last complex coordinate $\zeta$. Set
\[
 \begin{gathered}
 b=\frac{1+\sqrt{1+8\gamma}}2,\quad b(b-1)=2\gamma,\quad X=\sqrt n(\operatorname{Re}\zeta,\operatorname{Im}\zeta),\quad \mathbb D_n=\{|X|<\sqrt n\},\\
 A=1-|X|^2/n,\quad \varrho_n(X)=\pi^{-1}A^{n-1},\quad V(X)=K e^{-(b-1)X_1^2/2},\quad K>0,\quad\int_{\mathbb D_n}V^2\varrho_n\dd X=1.
 \end{gathered}
\]
The image of $\sigma_n$ under $\xi\mapsto X$ has density $\varrho_n$,
which tends to $\pi^{-1}e^{-|X|^2}$ for fixed $X$. To see why $V$ modifies
only the first coordinate, write $\dd\rho_\Phi=\Phi^2\dd\sigma_n$ for
$\|\Phi\|_2=1$, $x=\operatorname{Re}\zeta$, $\bar x=\int x\dd\rho_\Phi$ and
\[
 J(\Phi)=D(\Phi)-\Ent_{\sigma_n}(\Phi^2)
            +2\gamma n\int(x-\bar x)^2\dd\rho_\Phi,
 \qquad j=b-1-\tfrac12\log b.
\]
The expansion of $\log G$ below shows how the linear term in
$\log w_{\mathcal C}=-2x+O(|\zeta|^2)$ gives rise to the last term of
$J$. Its coefficient in the centered $X_1$ variable is $2\gamma=b(b-1)$.
We bound $J(F)$ from above using $G(F)\le G(V)$ and from below by
separating the variables.

\begin{proposition}\label{sp:quotient}
Assume $n\ge2^{24}$ and $0<\kappa\le3/4$, and let $F$ be a balanced
Cayley transform as in Proposition~\ref{sp:balance}.
For both $\Phi=F$ and $\Phi=V$,
\begin{equation}\label{sp:J-upper}
 \Bigl|\frac n\kappa\log G(\Phi)-J(\Phi)\Bigr|\le\frac{C}{\sqrt n},\qquad
 J(F)\le j+\frac{C}{\sqrt n},
\end{equation}
where $C$ is independent of $n$, $\kappa$ and $F$.
\end{proposition}
\begin{proof}
Write $P=P(\Phi)$, $N_q=N_q(\Phi)$, $D=D(\Phi)$ and $G=G(\Phi)$.
With $\rho=\rho_\Phi$, $\ell=\log\Phi$ and $\phi=\log w_{\mathcal C}$,
the normalized weights are
\[
 \dd\nu_2=P^{-1}e^\phi\dd\rho,\qquad
 \dd\nu_q=N_q^{-1}e^{\gamma\phi+\alpha\ell}\dd\rho .
\]
Thus $\dd\nu_q=(P/N_q)e^{\kappa\vartheta}\dd\nu_2$,
where $\vartheta=2\ell/n-\phi$. Let $K_\Phi(t)=\log\int e^{t\vartheta}\dd\nu_2$
for $0\le t\le\kappa$. Then $K_\Phi(\kappa)=\log(N_q/P)$, $K_\Phi'(0)=\int\vartheta\dd\nu_2$, and
\[
 \frac n\kappa\log G=\frac{d_H}{2}\log(1+D/n)-n\log P-\frac n\kappa K_\Phi(\kappa).
\]
Put $\bar\phi=\int\phi\dd\rho$ and $S=\int(\phi-\bar\phi)^2\dd\rho$.
By Lemma~\ref{app:expansion},
\[
 K_\Phi(\kappa)=\kappa K_\Phi'(0)+\tfrac12\kappa^2 S+O(\kappa^2 n^{-3/2}),\qquad
 \int\phi\dd\nu_2-\log P=\tfrac12 S+O(n^{-3/2}).
\]
After multiplication by $n/\kappa$, the first remainder is
$O(\kappa n^{-1/2})$, so the error remains uniform as $\kappa$ tends to zero.
Substituting $K_\Phi'(0)=\frac2n\int\ell\dd\nu_2-\int\phi\dd\nu_2$ and using
$0\le D\le1$, we obtain
\[
 \frac n\kappa\log G=D-2\int\ell\dd\nu_2+\frac{\gamma n}{2}S+O(n^{-1/2}).
\]
The same lemma gives $2\int\ell\dd\nu_2=\Ent_{\sigma_n}(\Phi^2)+O(n^{-1/2})$
and $S=4\int(x-\bar x)^2\dd\rho+O(n^{-3/2})$. This proves the first bound.

Since $\|V\|_2=1$ and $P(V)\le\|V\|_\infty^2 n/(n-1)$, we have $G(F)\le G(V)$.
Applying the first bound to both functions and using \eqref{r3:q-trial}, we find
$J(F)\le J(V)+O(n^{-1/2})=j+O(n^{-1/2})$.
The constants are computed in Appendix~\ref{sp:threshold-appendix}.
\end{proof}

For the lower bound, we write $F(X,\omega)=f(X)h(X,\omega)$, where
\[
 \xi=(\sqrt A\,\omega,\zeta),\quad \omega\in S^{2n-1},\qquad
 f(X)=\norm{F(X,\cdot)}_{L^2(\sigma_{n-1})},\quad \varphi=\sqrt{\varrho_n}f.
\]
Thus $\|h(X,\cdot)\|_{L^2(\sigma_{n-1})}=1$ wherever $f(X)>0$.
Where $f(X)=0$, we take the weighted integrands involving $h$ to be zero.
Since $\dd\sigma_n=\varrho_n(X)\dd X\,\dd\sigma_{n-1}(\omega)$, integrating
$F^2$ first in $\omega$ gives $\int\varphi^2\dd X=1$ and
$\int X_1\varphi^2\dd X=\sqrt n\,\bar x$ for $\Phi=F$.
We extend the planar functions by zero outside $\mathbb D_n$.

The contribution of $f$ to $J(F)$ is given by
\[
 D_X(f)=\int A|\nabla_X f|^2\varrho_n\dd X,\qquad
 J_X(f)=D_X(f)-\Ent_{\varrho_n\dd X}(f^2)+2\gamma\int(X_1-\sqrt n\,\bar x)^2\varphi^2\dd X.
\]
For the terms involving $h$, let $T_\omega$ be the Hopf derivative
generated by $\omega\mapsto e^{it}\omega$ and set
\[
 \begin{gathered}
 D_c=\nabla_X-\frac{X^\perp}{nA}T_\omega,\quad X^\perp=(-X_2,X_1),\qquad
 \norm[\big]{\sqrt A\,f D_c h}_{L^2(\sigma_n)}^2=\int_{\mathbb D_n}A\varphi^2\norm{D_c h}_{L^2(\sigma_{n-1})}^2\dd X,\\
 B_F=\frac4n\int A^{-1}\varphi^2E_{n-1}(h)\dd X,\qquad
 \mathcal R(F)=\int\varphi^2\dist_2(h,\mathcal M_{n-1})^2\dd X.
 \end{gathered}
\]

\begin{proposition}\label{sp:conditional}
Let $n\ge3$ and let $F$ be a balanced Cayley transform as in
Proposition~\ref{sp:balance}. Then
\[
 D(F)\ge D_X(f)+\norm[\big]{\sqrt A\,f D_c h}_{L^2(\sigma_n)}^2+B_F,\enspace \Ent_{\sigma_n}(F^2)=\Ent_{\varrho_n\dd X}(f^2)+\int\varphi^2\Ent_{\sigma_{n-1}}(h^2)\dd X,
\]
and
\begin{equation}\label{sp:conditional-final}
 J(F)\ge J_X(f)+\norm[\big]{\sqrt A\,f D_c h}_{L^2(\sigma_n)}^2+\frac\beta2\mathcal R(F)-\frac4n.
\end{equation}
The lower bound for $D(F)$ holds for every $F\in\mathcal F_n$.
\end{proposition}
\begin{proof}
The parametrization $(\sqrt A\,\omega,\zeta)$ gives the round metric
$A g_{S^{2n-1}}+|\mathrm d\zeta|^2+(\zeta\cdot\mathrm d\zeta)^2/A$.
The inverse metric on the disk is $I-\zeta\zeta^{\mathsf T}$, and the
unit Hopf field on the whole sphere is $T_\omega+(\zeta^\perp)\cdot\nabla_\zeta$
with $\zeta^\perp=(-\operatorname{Im}\zeta,\operatorname{Re}\zeta)$. Subtracting the square of the Hopf derivative from the squared norm of
the round gradient and completing the square gives
\[
 |\nabla_b F|^2
  = n A|D_cF|^2+A^{-1}|\nabla_{b,\omega}F|^2 .
\]
Differentiating the squared fiber norm gives
$\partial_{X_i}(f^2)=2\int F(D_cF)_i\dd\sigma_{n-1}$ in distributions,
since the Hopf flow preserves $\sigma_{n-1}$.
Both identities are justified by smooth approximation on compact
subsets of $\mathbb D_n$.
On each such subset, the weak derivatives of $f$ satisfy
$\partial_{X_i}f=\int h(D_cF)_i\dd\sigma_{n-1}$ wherever $f>0$.
Indeed, the chain rule and Cauchy--Schwarz give
$\bigl|\partial_{X_i}(f^2+\varepsilon^2)^{1/2}\bigr|
\le\norm{(D_cF)_i}_{L^2(\sigma_{n-1})}$, so we may let
$\varepsilon\to0$ by dominated convergence.

Thus on $\{f>0\}$, $fD_ch=D_cF-h\nabla_Xf$ is the component of $D_cF$
orthogonal to $h$ in $L^2(\sigma_{n-1})$.
Since $\nabla_{b,\omega}F=f\nabla_{b,\omega}h$, integration over compact
subsets of $\mathbb D_n$ followed by monotone convergence gives the
first inequality for every $F\in\mathcal F_n$, with the convention
above on $\{f=0\}$.

On $\{F>0\}$, write $\log F^2=\log f^2+\log h^2$. Multiplying by $F^2$
and integrating first in $\omega$ gives the stated entropy identity,
since $\int h^2\dd\sigma_{n-1}=1$ wherever $f>0$. The same integration gives
$n\int(x-\bar x)^2\dd\rho_F=\int(X_1-\sqrt n\,\bar x)^2\varphi^2\dd X$.
Applying \eqref{sp:entropy-stable} with $m=n-1$ on each fiber,
integrating against $\varphi^2\dd X$ and using $A\le1$, we obtain
\[
 \int\varphi^2\Ent_{\sigma_{n-1}}(h^2)\dd X
 \le\frac{4n}{(n-1)^2}\int\varphi^2 E_{n-1}(h)\dd X-\frac\beta2 \mathcal R(F)
 \le\frac{n^2}{(n-1)^2}B_F-\frac\beta2 \mathcal R(F).
\]
Since $B_F\le D(F)\le1$, we have $(2n-1)B_F/(n-1)^2\le4/n$.
The energy inequality and the entropy identity now give \eqref{sp:conditional-final}.
\end{proof}

To estimate $J_X(f)$ in \eqref{sp:conditional-final}, we pass from
$\varrho_n\dd X$ to Lebesgue measure on $\R^2$. For $1\le b\le2$, set
\[
 G_b(X)=b^{1/4}\pi^{-1/2}e^{-(bX_1^2+X_2^2)/2},\qquad
 C_b=b+1+\log\pi-\tfrac12\log b.
\]
In fact, \eqref{r3:q-trial} gives $\|\sqrt{\varrho_n}V-G_b\|_{L^2(\dd X)}\le22/n$.
For the stability estimate, set
\[
 \begin{gathered}
 D_b(\varphi)=\int_{\R^2}\bigl(|\nabla\varphi|^2+b(b-1)X_1^2\varphi^2
                        -\varphi^2\log\varphi^2\bigr)\dd X-C_b,\\
 K_b(\varphi)=\max\Bigl(1,\int(bX_1^2+X_2^2)\varphi^2\dd X\Bigr).
 \end{gathered}
\]
\begin{proposition}\label{sp:gaussian}
Let $\varphi\in H^1(\R^2)$ be nonnegative with
$\int\varphi^2\dd X=1$ and $\int X\varphi^2\dd X=0$.
Assume further that $|X|^2\varphi^2$ and
$\varphi^2|\log\varphi^2|$ belong to $L^1(\R^2)$. Then
\begin{equation}\label{sp:gaussian-est}
 D_b(\varphi)\ge\frac\beta{2^{18}K_b(\varphi)}\norm{\varphi-G_b}_{L^2(\dd X)}^2.
\end{equation}
\end{proposition}
\begin{proof}
Set $Y=(\sqrt b X_1,X_2)$ and $H(Y)=\varphi(X)/G_b(X)$.
Under this change of variables,
$G_b^2\dd X=\pi^{-1}e^{-|Y|^2}\dd Y=:\dd\Gamma(Y)$.
Consequently, $\int H^2\dd\Gamma=1$, $\int YH^2\dd\Gamma=0$,
and $\max(1,\int|Y|^2H^2\dd\Gamma)=K_b(\varphi)$. Integration by parts
with $-\Delta G_b/G_b=b+1-b^2X_1^2-X_2^2$ and the formula for
$\log G_b^2$ gives
\[
 D_b(\varphi)=\int\bigl(b|\partial_{Y_1}H|^2+
 |\partial_{Y_2}H|^2\bigr)\dd\Gamma-\Ent_\Gamma(H^2).
\]
The assumptions on $\varphi$ and the explicit form of $G_b$ imply that
$\nabla H\in L^2(\Gamma)$ and $H^2|\log H^2|\in L^1(\Gamma)$.
The integration by parts is justified by a standard cutoff argument.
Since $b\ge1$ and $\int YH^2\dd\Gamma=0$, Lemma~\ref{r3:gaussian-transfer} gives
\[
 D_b(\varphi)\ge\int|\nabla H|^2\dd\Gamma-\Ent_\Gamma(H^2)
 \ge\frac{\beta}{32K_b(\varphi)}\norm{H-1}_{L^2(\Gamma)}^2.
\]
Since $\norm{H-1}_{L^2(\Gamma)}=\norm{\varphi-G_b}_{L^2(\dd X)}$,
this implies \eqref{sp:gaussian-est} with the weaker constant used below.
\end{proof}

We first approximate $F$ in $L^2$ by $V(X)g_\eta(\omega)$, where
$g_\eta$ is a normalized Sobolev optimizer on $S^{2n-1}$.
The balance condition \eqref{sp:balance-eq} then forces $g_\eta$ to be close to $1$.

\begin{theorem}\label{sp:full-profile}
Let $F$ be a balanced Cayley transform as in Proposition~\ref{sp:balance}.
For all sufficiently large $n$ and $0<\kappa\le3/4$,
\[
 \norm[\big]{\sqrt A\,f D_c h}_{L^2(\sigma_n)}^2+\frac\beta2\mathcal R(F)\le Cn^{-1/3},\qquad
 |J(F)-j|\le Cn^{-1/3}.
\]
Moreover, the error in approximating $F$ by $V$ satisfies
\begin{equation}\label{sp:epsilon}
 \norm{F-V}_{L^2(\sigma_n)}^2+\frac4nE_n(F-V)
 \le\epsilon_n^2,\qquad \epsilon_n=C\beta^{-1/32}n^{-1/96},
\end{equation}
where $C>0$ is independent of $n$, $\kappa$ and $F$.
\end{theorem}
\begin{proof}
Here $C$ may vary from line to line. Appendix~\ref{sp:threshold-appendix} gives explicit bounds.

Since \eqref{sp:balance-eq} involves $F^q$ with a weight, it need not give
$\int X\varphi^2\dd X=0$. To apply Proposition~\ref{sp:gaussian}, we
center $\varphi$ after truncation and normalization.
Set $\dd\rho=F^2\dd\sigma_n$. Integrating in $\omega$ and using
\eqref{r3:q-r2}, \eqref{r3:q-r4} and \eqref{r3:q-means}, we obtain
\[
 \int (|X|^2+|X|^4)\varphi^2\dd X\le C,\qquad
 \Bigl|\int X\varphi^2\dd X\Bigr|\le Cn^{-1/2}.
\]
Choose $R_n=n^{1/6}$ and a radial cutoff $0\le\chi\le1$ equal to one
on $|X|\le R_n$ and to zero on $|X|\ge2R_n$, as in \eqref{r3:base-localization}.
Set
\[
 m=\int\chi^2\varphi^2\dd X,\qquad
 \varphi_{R_n}=m^{-1/2}\chi\varphi,\qquad
 \mu=\int X\varphi_{R_n}^2\dd X,\qquad
 \widetilde\varphi_{R_n}(X)=\varphi_{R_n}(X+\mu).
\]
The moment bounds give $1-m\le CR_n^{-4}$ and
$m|\mu|\le C(n^{-1/2}+R_n^{-3})$. Thus $m\ge1/2$ and
$|\mu|\le Cn^{-1/2}$ for all sufficiently large $n$.
By construction, $\widetilde\varphi_{R_n}$ is nonnegative and compactly
supported, with unit $L^2$ norm and zero barycenter.
It is Lipschitz since, by Proposition~\ref{sp:balance} and
Lemma~\ref{r1:regularity}, $F$ is smooth and positive on the fibers
over $|X|\le2R_n<\sqrt n$. Translation preserves the Dirichlet energy
and entropy of $\varphi_{R_n}$ and gives
$D_b(\widetilde\varphi_{R_n})=D_b(\varphi_{R_n})-2\gamma\mu_1^2$.

The localization estimate \eqref{r3:base-localization} gives
$J_X(f)\ge j+mD_b(\widetilde\varphi_{R_n})-Cn^{-1/3}$.
Combining this with \eqref{sp:conditional-final} and the upper bound
$J(F)\le j+Cn^{-1/2}$ in \eqref{sp:J-upper}, we obtain
\[
 mD_b(\widetilde\varphi_{R_n})+\|\sqrt A\,fD_ch\|_2^2+\tfrac{\beta}{2}\mathcal R(F)
 -Cn^{-1/3}\le J(F)-j\le Cn^{-1/2}.
\]
The first two estimates follow since $D_b(\widetilde\varphi_{R_n})\ge0$
by Proposition~\ref{sp:gaussian}.

To prove \eqref{sp:epsilon}, we first compare $\varphi_{R_n}$ with $G_b$.
The preceding bounds on $m$ and $\mu$ give
$D_b(\varphi_{R_n})=D_b(\widetilde\varphi_{R_n})+2\gamma\mu_1^2\le Cn^{-1/3}$.
The second moment bound gives $K_b(\widetilde\varphi_{R_n})\le C$, so
Proposition~\ref{sp:gaussian} yields
$\|\widetilde\varphi_{R_n}-G_b\|_2^2\le C\beta^{-1}n^{-1/3}$.
Since $\|G_b(\cdot-\mu)-G_b\|_2^2=2(1-e^{-(b\mu_1^2+\mu_2^2)/4})\le|\mu|^2$,
we obtain $\|\varphi_{R_n}-G_b\|_2^2\le h_*$, where $h_*$ is the multiple
of $\beta^{-1}n^{-1/3}$ specified in Appendix~\ref{sp:threshold-appendix}.

We next approximate $U_{R_n}(X,\omega)=\varphi_{R_n}(X)h(X,\omega)$
by a product $G_b(X)h_0(\omega)$.
By construction, $U_{R_n}$ has unit norm in $L^2(\dd X\,\dd\sigma_{n-1})$.
Let $h_0$ be the $L^2(\sigma_{n-1})$ normalization of the
nonnegative function $\int G_b(X)U_{R_n}(X,\cdot)\dd X$.
By \eqref{r3:fiber-separation},
\[
 \|U_{R_n}-G_bh_0\|_2^2\le C h_*^{1/4}.
\]
Since $\mathcal M_{n-1}$ is a cone, applying the triangle inequality
on each fiber and taking $L^2(\dd X)$ norms gives
\[
 \dist_2(h_0,\mathcal M_{n-1})\le
 \|G_bh_0-U_{R_n}\|_2+\bigl(2\mathcal R(F)\bigr)^{1/2},
\]
where we used $\|G_b\|_{L^2(\dd X)}=1$ and $\varphi_{R_n}^2\le2\varphi^2$.
The first estimate of the theorem gives
$\mathcal R(F)\le C\beta^{-1}n^{-1/3}\le C h_*$. Choose a nonzero element of $\mathcal M_{n-1}$ whose
squared distance to $h_0$ is within $h_*^{1/4}$ of the infimum, and let $g_\eta$
be its positive unit normalization, that is, the normalization of
$|1-\eta\cdot\bar\omega|^{-(n-1)}$, $|\eta|<1$.
For unit nonnegative $h_0,g_\eta$, optimizing the real amplitude gives
$\|h_0-g_\eta\|_2^2\le 2\inf_{c\in\R}\|h_0-cg_\eta\|_2^2$.
Thus $\|h_0-g_\eta\|_2^2\le C h_*^{1/4}$.
The cutoff and normalization give
$\|\sqrt{\varrho_n}F-U_{R_n}\|_2\le2\sqrt{1-m}\le Cn^{-1/3}$.
Using $\|\sqrt{\varrho_n}V-G_b\|_2\le22/n$ from \eqref{r3:q-trial}
and the triangle inequality, we conclude that
$d=\|F-Vg_\eta\|_{L^2(\sigma_n)}\le C h_*^{1/8}$.

Set $r=|\eta|$. By \eqref{r3:optimizer-three},
$\|g_\eta-1\|_2^2\le(n-1)r^2/(1-r^2)$, so it suffices to estimate
$\sqrt n\,r$. For $r>0$, take $e=\eta/r$ and let
$l(\xi)=\sqrt A\,\operatorname{Re}\langle\omega,e\rangle$ for the standard Hermitian
product. Then \eqref{sp:balance-eq} gives $\int l\dd\nu_q=0$ for
$\dd\nu_q=w_{\mathcal C}^{\gamma}F^q\dd\sigma_n/N_q(F)$.
Since $(p-1)a_F N_q(F)\ge n/4$ by \eqref{r3:index-size},
\eqref{r3:index-test} yields
$n\int l^2\dd\nu_q\le\int|\nabla_b l|^2\dd\rho\le1$.
At $t=\kappa$, \eqref{r3:q-path} gives
$\|\sqrt{\mathrm d\nu_q/\mathrm d\sigma_n}-F\|_2\le Cn^{-1/2}$.
Thus $\|lF\|_2\le Cn^{-1/2}$ since $|l|\le1$. By Cauchy--Schwarz,
\[
 \Bigl|\int l\dd\rho\Bigr|=\Bigl|\int l\dd\rho-\int l\dd\nu_q\Bigr|
 \le \bigl(\|lF\|_2+\|l\|_{L^2(\nu_q)}\bigr)
 \Bigl\|F-\sqrt{\mathrm d\nu_q/\mathrm d\sigma_n}\Bigr\|_2\le C/n.
\]

Since $(Vg_\eta)^2\dd\sigma_n=V^2\varrho_n\dd X\,g_\eta^2\dd\sigma_{n-1}$,
the integrals of $l$ and $l^2$ split into products by Fubini's theorem.
For $u=\operatorname{Re}\langle\omega,e\rangle$, \eqref{r3:optimizer-three}
with $m=n-1$ gives $\int u g_\eta^2\dd\sigma_{n-1}\ge r/2$ and
$\int u^2g_\eta^2\dd\sigma_{n-1}\le2r^2+C/n$.
Also $\int\sqrt A\,V^2\varrho_n\dd X\ge1-2/n$, since $\sqrt A\ge A$,
$V^2\le e^{1/2}$ and $\int|X|^2\varrho_n\dd X=n/(n+1)$.
Applying the Cauchy--Schwarz inequality once more, we obtain
\[
 (1-2/n)r/2\le C/n+d\bigl(C/\sqrt n+\sqrt2\,r\bigr).
\]
Since $d$ tends to zero as $n$ increases, we can absorb the last term
on the left and obtain $\sqrt n\,r\le C(n^{-1/2}+d)\le C h_*^{1/8}$.
The same bound is trivial for $r=0$. Hence $\|g_\eta-1\|_2\le C h_*^{1/8}$.
Since $\|V\|_2=1$, we conclude that
$\|F-V\|_2\le d+\|g_\eta-1\|_2\le C h_*^{1/8}$.

To complete the proof of \eqref{sp:epsilon}, it remains to
estimate $E_n(F-V)$. By \eqref{r3:energy-upgrade}, we have
$|D(F)-D(V)|\le C h_*^{1/16}$ and $\|A_SV/n\|_2\le C$.
Expanding the spherical quadratic form yields
\[
 \frac4n E_n(F-V)=D(F)-D(V)-8\langle F-V,A_SV/n\rangle_{L^2(\sigma_n)}.
\]
By Cauchy--Schwarz and the $L^2$ estimate,
$\|F-V\|_2^2+4E_n(F-V)/n\le C h_*^{1/16}$.
Taking square roots gives \eqref{sp:epsilon}, since
$h_*^{1/32}\le C\beta^{-1/32}n^{-1/96}$.
\end{proof}

We now compare the linearized operator with a harmonic oscillator
using the Gaussian approximation \eqref{sp:epsilon}. To this end, we first
estimate the $L^2$ mass of Jacobi fields outside a large disk in $X$
and in the higher spherical harmonics of $\omega$.

Fix a full-space ground state $Q$ and choose $F$ as in
Theorem~\ref{sp:full-profile}. For all Jacobi fields at $Q$, we use
the same balanced coordinates. Set
\[
 \mathrm d\rho=F^2\dd\sigma_n,\qquad
 \mathrm d\nu=N_q(F)^{-1}w_{\mathcal C}^{\gamma}F^q\dd\sigma_n.
\]

\begin{proposition}\label{sp:phase-normalization}
Suppose $0<\kappa\le3/4$ and $n$ is sufficiently large.
\begin{enumerate}[label=(\roman*),ref=(\roman*)]
\item\label{sp:normalized-field} The spherical representative $\psi=Fv$
of any nonzero Jacobi field can be scaled so that
\begin{equation}\label{sp:nonzero-mass}
 \int v\dd\nu=0,\qquad \int v^2\dd\nu=1,\qquad \int v^4\dd\nu\le R_p<3,\qquad \frac12\le\norm\psi_{L^2(\sigma_n)}^2\le2.
\end{equation}
\item\label{sp:concentration} Let $\mathcal Y_m$ denote the space of real
spherical harmonics of degree $m$ on $S^{2n-1}$, and let $P_L$ be the
orthogonal projection in the variable $\omega$ onto
$\bigoplus_{m=0}^L\mathcal Y_m$. For $\psi$ normalized as in
part~\ref{sp:normalized-field} and any $R_0>0$, $T\ge1$ and $1\le L\le n-1$, we have
\[
 \int_{|X|>R_0}\psi^2\dd\sigma_n\le\frac9{R_0^2}+\frac{2^7}{\sqrt n},\qquad \norm{(1-P_L)\psi}_{L^2(\sigma_n)}^2\le\frac6{T^2}+\frac{2^8}{\sqrt n}+\frac{6T^2}{L}.
\]
\end{enumerate}
\end{proposition}
\begin{proof}
Let $\varphi_0$ be a nonzero Jacobi field at $Q$. With $g_0$ and
$\lambda$ as in Proposition~\ref{sp:balance}, set
$S(g)=g_0\circ\delta_\lambda(g)$, $Q_*=\lambda^{2/\alpha}Q\circ S$
and $\varphi_*=\lambda^{2/\alpha}\varphi_0\circ S$.
Here $Q_*$ is the rescaled ground state denoted by $v$ in
Proposition~\ref{sp:balance}. Applying the same Cayley multiplier to
$Q_*$ and $\varphi_*$ gives $F$ and $Fv_0$, respectively, where
\[
 v_0(\mathcal C(g))=\frac{\varphi_*(g)}{Q_*(g)}
                   =\frac{\varphi_0(S(g))}{Q(S(g))}.
\]
The map $\mathcal C\circ S^{-1}$ sends $Q^q\dd g/P_Q$ to $\dd\nu$.
Choose $c>0$ so that $v=cv_0$ satisfies $\int v^2\dd\nu=1$.
Proposition~\ref{sp:fourth} then gives $\int v\dd\nu=0$ and
$\int v^4\dd\nu\le R_p<3$. To pass from $\nu$ to $\rho$, we use
\eqref{r4:phase-transfer} in the form
$\bigl|\int g\dd\rho-\int g\dd\nu\bigr|\le2^6 n^{-1/2}\|g\|_{L^2(\nu)}$.
Taking $g=v^2$ gives $\bigl|\|Fv\|_2^2-1\bigr|\le2^6\sqrt{3/n}\le1/2$.
This proves part~\ref{sp:normalized-field}.

For the first estimate in part~\ref{sp:concentration}, let $D=\{|X|>R_0\}$.
Since $|X|=\sqrt n\,|\zeta|$ and $\nu=\nu_q$, the bound
$\int|\zeta|^4\dd\nu_q\le20/n^2$ in \eqref{r3:q-r4} gives
$\nu(D)\le20/R_0^4$. By Cauchy--Schwarz,
$\int_D v^2\dd\nu\le\sqrt{3\nu(D)}\le9/R_0^2$. Applying
\eqref{r4:phase-transfer} to $v^2\mathbf1_D$, we obtain
$\int_D\psi^2\dd\sigma_n=\int_D v^2\dd\rho\le9/R_0^2+2^6\sqrt{3/n}$.

For the second estimate, set $v_T=\max(-T,\min(v,T))$.
Since $|v-v_T|\le\min\{|v|,v^2/T\}$, the fourth moment bound and
\eqref{r4:phase-transfer} applied to $(v-v_T)^2$ give
\[
 \|\psi-Fv_T\|_2^2\le 3/T^2+2^6\sqrt{3/n}.
\]
We test the equation for $F$ with $Fv^2$ and the linearized equation
with $\psi$. Subtracting the two identities gives
$\tfrac14\int F^2|\nabla_b v|^2\dd\sigma_n=\alpha a_F N_q(F)\le n/2$,
as shown in \eqref{r4:phase-form}. Since $E_n(F)\le n/4$ and
$|\nabla_b v_T|\le|\nabla_b v|$, the product rule yields
$E_n(Fv_T)\le nT^2/2+n\le3nT^2/2$. By \eqref{r4:phase-tail},
$\|(1-P_L)Fv_T\|_2^2\le2E_n(Fv_T)/[(n-1)(L+1)]\le3T^2/L$,
where the last step uses $L\le n-1$.
Combining these bounds with
$\|(1-P_L)\psi\|_2^2\le2\|\psi-Fv_T\|_2^2+2\|(1-P_L)Fv_T\|_2^2$
proves the claim.
\end{proof}

By Proposition~\ref{sp:phase-normalization}, we may restrict the comparison
to a fixed disk and finitely many harmonic degrees with a small $L^2$ error.
To work with Lebesgue measure in $X$, set $U_\psi=\sqrt{\varrho_n}\,\psi$
on $\mathbb D_n$ and extend it by zero to $\R^2$.
Then $\|U_\psi\|_{L^2(\dd X\,\dd\sigma_{n-1})}=\|\psi\|_{L^2(\sigma_n)}$.
In these coordinates, the weak form of the Jacobi equation
\eqref{r4:phase-linear} divided by $n$ is
\[
 \langle U_\psi,(\mathcal A_n+W_F)\Psi\rangle=0,\qquad
 \mathcal A_n=\sqrt{\varrho_n}\,\frac{A_S}{n}\,\varrho_n^{-1/2},\qquad
 W_F=\frac n4+\frac{b_\lambda w_{\mathcal C}-pa_F w_{\mathcal C}^\gamma F^{p-1}}n .
\]
Here $a_F$ and $b_\lambda$ are the coefficients in
Proposition~\ref{sp:balance}. As in \eqref{r4:proj-weak}, $\Psi$ is a finite
sum of spherical harmonics in $\omega$ with coefficients in $H^2(\R^2)$
supported in $|X|\le2R_0<\sqrt n$.

The potential $W_F$ may still depend on $\omega$. Replacing it by a
function of $X$ alone allows us to study the model operator separately
on each space of spherical harmonics. For harmonics of degree $m$, set
\[
 \mathcal A_\infty=\frac{-\Delta_X+|X|^2-2}{4}+\frac m2,\qquad
 W_\infty=\frac{(b^2-1)X_1^2-b-1}{4}.
\]
We first determine the spectrum of the model operator. In the proof of
Proposition~\ref{sp:two-projections} we use the Gaussian approximation
\eqref{sp:epsilon} to control the error in replacing $W_F$ by $W_\infty$.

\begin{proposition}\label{sp:full-model}
Fix an integer $L\ge1$ and let $H=\mathcal A_\infty+W_\infty$ on
$L^2(\R^2)\otimes\bigoplus_{m=0}^L\mathcal Y_m$.
The restriction $H_m$ of $H$ to $L^2(\R^2)\otimes\mathcal Y_m$
and its eigenvalues are given by
\[
 H_m=\frac{-\Delta_X+b^2X_1^2+X_2^2-(b+3)}4+\frac m2,\qquad \lambda_{k,l,m}=\frac{bk+l+m-1}{2},
\]
where $k,l\in\mathbb N_0$ and $m\in\{0,\ldots,L\}$.
Let $Z=\Ker H$. For $0<\kappa\le3/4$, we have
\[
 Z=\operatorname{span}\{X_2G_b\}\oplus G_b\mathcal Y_1,
 \qquad \dim Z=2n+1,\qquad |\lambda|\ge\frac16\quad(\lambda\ne0).
\]
The only negative eigenvalue is $-1/2$, with eigenfunction $G_b\in Z^\perp$.
In this range of $\kappa$, the inverse of $H$ on $Z^\perp$ satisfies
\[
 \norm[\big]{H^{-1}_{Z^\perp}z}_2\le6\norm z_2\qquad (z\in Z^\perp).
\]
\end{proposition}
\begin{proof}
Let $h_j$ be the normalized Hermite function satisfying
$(-\partial_x^2+x^2)h_j=(2j+1)h_j$. The functions
$b^{1/4}h_k(\sqrt b\,X_1)$ form an orthonormal basis of $L^2(\R)$
and diagonalize $-\partial_{X_1}^2+b^2X_1^2$ with eigenvalues $b(2k+1)$.
Taking products with $h_l(X_2)$ and the elements of an orthonormal
basis of $\mathcal Y_m$ gives an orthonormal basis of eigenfunctions
of $H_m$ with eigenvalues $(bk+l+m-1)/2$.

Since $0<\kappa\le3/4$, we have $4/3\le b\le2$. For $k\ge1$,
$\lambda_{k,l,m}\ge(b-1)/2\ge1/6$. For $k=0$, the eigenvalue is
$(l+m-1)/2$. Thus $G_b$ spans the eigenspace for $-1/2$, and the
eigenvalue vanishes exactly when $(l,m)=(1,0)$ or $(0,1)$.
The corresponding subspaces of $Z$ are $\operatorname{span}\{X_2G_b\}$
and $G_b\mathcal Y_1$, respectively.
Since $\mathcal Y_1$ consists of the restrictions of real linear
functions to $S^{2n-1}$, it has dimension $2n$. Hence $\dim Z=2n+1$.
All remaining eigenvalues with $k=0$ are at least $1/2$.
The inverse bound follows from Parseval's identity, since every
nonzero eigenvalue has absolute value at least $1/6$.
\end{proof}

To bound $\dim\Ker_{\cH}L_Q$ by $\dim Z$, we show that $U_\psi$ has a
nonzero projection onto $Z$ for every normalized $\psi$.
By \eqref{sp:nonzero-mass}, $\|U_\psi\|_2\ge2^{-1/2}$, so it suffices to
show that the component orthogonal to $Z$ has norm less than $2^{-1/2}$.

\begin{proposition}\label{sp:two-projections}
Suppose $0<\kappa\le3/4$ and let $\psi$ be normalized as in
Proposition~\ref{sp:phase-normalization}\ref{sp:normalized-field}.
If $\Pi$ denotes the orthogonal projection onto $Z$ in
$L^2(\mathrm dX\,\mathrm d\sigma_{n-1})$, then
\begin{equation}\label{sp:complement}
 \norm{(1-\Pi)U_\psi}_2\le\frac12
\end{equation}
for all sufficiently large $n$.
\end{proposition}
\begin{proof}
By \eqref{sp:nonzero-mass}, $\|U_\psi\|_2=\|\psi\|_{L^2(\sigma_n)}\le\sqrt2$.
Fix $R_0,T,L$ as in \eqref{r4:proj-cutoff}. The radial cutoff $\chi_{R_0}$
equals one on $|X|\le R_0$ and vanishes for $|X|\ge2R_0$.
Set $u_L=\chi_{R_0}P_LU_\psi$. Since $P_L$ commutes with
multiplication by $\chi_{R_0}$ and $\sqrt{\varrho_n}$,
Proposition~\ref{sp:phase-normalization}\ref{sp:concentration}
gives
\[
 \|U_\psi-u_L\|_2
 \le\Bigl(\frac{9}{R_0^2}+\frac{2^7}{\sqrt n}\Bigr)^{1/2}
 +\Bigl(\frac6{T^2}+\frac{2^8}{\sqrt n}+\frac{6T^2}{L}\Bigr)^{1/2} .
\]

It remains to estimate $z=(1-\Pi)u_L$. Since $P_L$ acts as the
identity on $Z$ and $P_Lu_L=u_L$, we have $P_Lz=z$.
Set $\Phi=H^{-1}_{Z^\perp}z$ as in Proposition~\ref{sp:full-model}.
Using $H\Phi=z\perp Z$ and the self-adjointness of $P_L$, we obtain
$\|z\|_2^2=\langle u_L,H\Phi\rangle=\langle U_\psi,\chi_{R_0}H\Phi\rangle$.
By \eqref{r4:phase-inverse}, each spherical harmonic coefficient of $\Phi$
belongs to $H^2(\R^2)$. We can therefore test \eqref{r4:proj-weak} with
$\Psi=\chi_{R_0}\Phi$. Subtracting $\langle U_\psi,(\mathcal A_n+W_F)\Psi\rangle=0$
from the preceding identity and expanding $\Delta_X(\chi_{R_0}\Phi)$, we obtain
\[
 \|z\|_2^2=\langle U_\psi,(\mathcal A_\infty-\mathcal A_n)\Psi\rangle
 +\langle (W_\infty-W_F)U_\psi,\Psi\rangle
 +\tfrac14\langle U_\psi,(\Delta_X\chi_{R_0})\Phi+2\nabla_X\chi_{R_0}\cdot\nabla_X\Phi\rangle.
\]
By \eqref{r4:proj-test}, $\|(\mathcal A_n-\mathcal A_\infty)\Psi\|_2\le\beta^{-1}n^{-1}\|z\|_2$.
Since $\|U_\psi\|_2\le\sqrt2$, the Cauchy--Schwarz inequality bounds the
first term by $\sqrt2\,\beta^{-1}n^{-1}\|z\|_2$.
For the second term we apply H\"older's inequality on $|X|\le2R_0$,
where \eqref{r4:proj-test} and \eqref{r4:potential} give
\[
 \|\Psi\|_4\le\beta^{-1/4}\|z\|_2,\qquad
 \|(W_\infty-W_F)U_\psi\|_{L^{4/3}(|X|\le2R_0)}
 \le\beta^{-1}(\epsilon_n^{1/8}+n^{-1/2}).
\]
For the last term, Proposition~\ref{sp:full-model} and \eqref{r4:phase-inverse}
give $\|\Phi\|_2\le6\|z\|_2$ and $\|\nabla_X\Phi\|_2\le14\|z\|_2$.
The cutoff satisfies $|\Delta_X\chi_{R_0}|\le6/R_0^2$ and
$|\nabla_X\chi_{R_0}|\le2/R_0$ by \eqref{r4:proj-cutoff}.
Hence the last term is bounded in absolute value by
$\tfrac{\sqrt2}{4}(36/R_0^2+56/R_0)\|z\|_2\le(32/R_0)\|z\|_2$.
Combining these bounds gives
\[
 \|z\|_2\le 32/R_0+\sqrt2\,\beta^{-1}n^{-1}
        +\beta^{-5/4}(\epsilon_n^{1/8}+n^{-1/2}).
\]
The last two terms tend to zero uniformly for $0<\kappa\le3/4$.
Since $1-\Pi$ is an orthogonal projection,
$\|(1-\Pi)U_\psi\|_2\le\|U_\psi-u_L\|_2+\|z\|_2$.
For the chosen cutoffs, Appendix~\ref{sp:threshold-appendix} shows that
the two bounds sum to less than $1/2$ for all sufficiently large $n$.
\end{proof}

\begin{theorem}\label{sp:lower-kernel}
For all sufficiently large $n$ and every $0<\kappa\le3/4$, each
full-space ground state $Q$ is nondegenerate. More precisely,
\[
 \Ker_{\cH}L_Q=\operatorname{span}_{\R}\{\bar{X}_j Q,\bar{Y}_j Q,\partial_t Q:1\le j\le n\},\qquad
 \dim\Ker_{\cH}L_Q=2n+1.
\]
No symmetry of $Q$ is assumed.
\end{theorem}
\begin{proof}
Fix the balanced coordinates for $Q$. For each Jacobi field $\varphi$,
let $\psi_\varphi$ denote its spherical representative before normalization.
Since the change of variables and the multiplier are fixed, the map
$\varphi\mapsto\Pi U_{\psi_\varphi}$ from $\Ker_{\cH}L_Q$ to $Z$ is linear.
Suppose that $\Pi U_{\psi_\varphi}=0$ for some nonzero $\varphi$.
The normalized representative $\psi$ is a scalar multiple of $\psi_\varphi$
and hence satisfies $\Pi U_\psi=0$.
By \eqref{sp:nonzero-mass} and \eqref{sp:complement}, this would imply
\[
 2^{-1/2}\le\|\psi\|_{L^2(\sigma_n)}=\|U_\psi\|_2
 =\|(1-\Pi)U_\psi\|_2\le\frac12.
\]
This contradiction proves injectivity. Hence
$\dim\Ker_{\cH}L_Q\le\dim Z=2n+1$.

If $Q$ is centered, Propositions~\ref{sp:basic} and~\ref{sp:orbits}
give $2n+1$ linearly independent translation derivatives in the kernel.
They therefore span $\Ker_{\cH}L_Q$. For arbitrary $Q$, the left translation
that centers $Q$ carries both $\Ker_{\cH}L_Q$ and the tangent space to
the translation orbit at $Q$ onto the corresponding spaces at $Q_c$.
Since the two spaces coincide at $Q_c$, they also coincide at $Q$.
\end{proof}

By Proposition~\ref{sp:orbits}, a nontrivial rotation orbit of a centered
ground state would give rise to Jacobi fields independent of the
translation derivatives. Theorem~\ref{sp:lower-kernel} rules this out
for $0<\kappa\le3/4$. Together with Theorem~\ref{sp:upper}, this yields
symmetry for the full subcritical range.

\begin{theorem}\label{sp:symmetry}
Let $n$ be sufficiently large and $1<p<(d_H+2)/(d_H-2)$.
For every positive full-space ground state $Q$, the centered left
translate $Q_c$ satisfies
\[
 Q_c(Mz,t)=Q_c(g)=Q_c(z,-t)
 \qquad(g=(z,t)\in\HH^n,\ M\in U(n)).
\]
In particular, $Q_c\in H_e$.
\end{theorem}
\begin{proof}
Take $n\ge3$ sufficiently large for Theorem~\ref{sp:lower-kernel}.
By Proposition~\ref{sp:orbits}, $Q_c=Q\circ\tau_{c(Q)}$ is the unique
centered left translate of $Q$. For $0<\kappa\le3/4$,
Theorem~\ref{sp:lower-kernel} and \eqref{sp:orbitdim} yield
\[
 2n+1=\dim\Ker_{\cH}L_{Q_c}\ge 2n+1+n^2-\dim G_{Q_c}.
\]
Thus $\dim G_{Q_c}=n^2=\dim U(n)$, so $G_{Q_c}$ is open in $U(n)$.
Since $G_{Q_c}$ is also closed and $U(n)$ is connected, we have
$G_{Q_c}=U(n)$. Hence $Q_c$ depends only on $(|z|,t)$.
In particular, $Q_c$ is invariant under scalar rotations. Since $Q_c$
is centered, Proposition~\ref{sp:phase} gives $Q_c(z,t)=Q_c(z,-t)$.

For $2n/(4n-3)\le\kappa<1$, Theorem~\ref{sp:upper} gives $Q_c\in H_e$.
These two cases cover all $\kappa\in(0,1)$.
The dimension threshold in Theorem~\ref{sp:lower-kernel} is independent
of $\kappa$, so the same choice of $n$ works for all subcritical $p$.
\end{proof}

\section{Uniqueness and nondegeneracy of ground states}\label{sp:symmetric-section}
We prove uniqueness for all $0<\kappa<1$. For nondegeneracy only
$\kappa>3/4$ remains after Theorem~\ref{sp:lower-kernel}, but the same
argument applies throughout the subcritical range. We use a fixed
change of variables to compare two centered ground states on a disk.
Their difference and a Jacobi field in $H_e$ satisfy equations of the
same form. In the first case the two conditions in (H3) follow from
equality of the $L^2$ and $L^q$ norms (Proposition~\ref{sp:physical-moments}),
and in the second from
\eqref{sp:jacobi-moments}. Proposition~\ref{sp:exclusion} rules out a
nonzero solution in either case.

The identities in Proposition~\ref{sp:common-equation} require only $n\ge3$.
All lower bounds on $n$ are independent of $\kappa$.
Recall that $b=(1+\sqrt{1+8\gamma})/2\in(1,2)$. Set
\[
 a_0=\frac{n^2}{4\kappa},\quad b_0=\gamma a_0,\quad
 \lambda_0^2=4b_0,\quad c_0^\alpha=4a_0.
\]
Here $\lambda_0,c_0>0$. For a cylindrical function
$f(z,t)=v(|z|^2,t)$, define its lift by
\begin{equation}\label{sp:lift}
 (\Lambda f)(s,t)=\frac{\lambda_0^{2/\alpha}}{c_0}
             s^{n/2}v(\lambda_0^2s,\lambda_0^2t),\qquad s>0.
\end{equation}
The factor $s^{n/2}$ also appears in the change of variables of Monti
and Morbidelli \cite[(1.6)]{MM} for the critical Grushin equation.
The map $\Lambda$ is linear and depends only on $(n,p)$. We identify
the half-plane with the disk $\mathbb D_n$ and write $h_n$ for the hyperbolic
metric, $r$ for the distance from the origin and $U_G$ for the comparison
Gaussian. Explicitly,
\[
 \begin{gathered}
 \zeta=\frac{1-s+it}{1+s-it},\quad
 X=\sqrt n(\operatorname{Re}\zeta,\operatorname{Im}\zeta),\quad
 \mathbb D_n=\{|X|<\sqrt n\},\quad A=1-|X|^2/n,\\
 s=\frac{A}{|1+(X_1+iX_2)/\sqrt n|^2},\qquad
 h_n=n\frac{\dd s^2+\dd t^2}{s^2}=\frac{4|\dd X|^2}{A^2},\qquad
 \dd\operatorname{vol}=4A^{-2}\dd X,\\
 r=2\sqrt n\operatorname{artanh}(|X|/\sqrt n),\qquad
 U_G=e^{(b-1)/2}e^{-(bX_1^2+X_2^2)/2}.
 \end{gathered}
\]
We estimate the distance to $U_G$ in $L^2(\dd X)$ and normalize
both differences of solutions and Jacobi fields in $L^2(\dd\operatorname{vol})$.

\begin{proposition}\label{sp:common-equation}
Let $Q$ be a cylindrical full-space ground state. Then $U=\Lambda Q$
is smooth and positive on $\mathbb D_n$ and satisfies
\begin{equation}\label{sp:common-pde}
 -\Delta_{h_n}U+\Bigl(\frac{n-2}4+\frac{b_0}ns\Bigr)U
       =\frac{a_0}ns^\gamma U^{1+\alpha}.
\end{equation}
Moreover,
\[
 \int_{\mathbb D_n}|\nabla_XU|^2\dd X
       +\int_{\mathbb D_n}(1+s)U^2\dd\operatorname{vol}<\infty.
\]
There are positive constants $C_2$ and $C_q$, depending only on $(n,p)$,
such that
\[
 \int_{\mathbb D_n}sU^2\dd\operatorname{vol}=C_2 M_Q,\qquad
 \int_{\mathbb D_n}s^\gamma U^q\dd\operatorname{vol}=C_q P_Q .
\]
Finally, $U$ is even in $X_2$ if and only if $Q$ is even in $t$.
\end{proposition}
\begin{proof}
Write $v(g)=\lambda_0^{2/\alpha}Q(\delta_{\lambda_0}g)=V(|z|^2,t)$.
By homogeneity, $-\Delta_Hv+\lambda_0^2v=v^{1+\alpha}$.
For $s=|z|^2>0$, we have $\Delta_Hv=4(sV_{ss}+nV_s+sV_{tt})$.
Substituting $V=c_0s^{-n/2}U$, we find
\[
 sV_{ss}+nV_s+sV_{tt}
 =c_0s^{-n/2}\Bigl[s(U_{ss}+U_{tt})-\frac{n(n-2)}{4s}U\Bigr].
\]
We insert this identity into the equation for $v$ and multiply by
$s^{1+n/2}/(4nc_0)$. This yields \eqref{sp:common-pde} since
$\Delta_{h_n}=s^2(\partial_s^2+\partial_t^2)/n$,
$\lambda_0^2=4b_0$, $c_0^\alpha=4a_0$ and $1-n\alpha/2=\gamma$.
Smoothness and positivity follow
from \eqref{sp:lift}. The reflection $t\mapsto-t$ corresponds to
$\zeta\mapsto\bar\zeta$, or equivalently $X_2\mapsto-X_2$.

Let $K_n=|S^{2n-1}|/2=\pi^n/(n-1)!$.
Using polar coordinates in $z$ and
$\dd\operatorname{vol}=n s^{-2}\dd s\dd t$, we obtain
\[
 \int_{\HH^n} |v|^\theta\dd g
 =\frac{K_nc_0^\theta}{n}
   \int_{\mathbb D_n}s^{n+1-n\theta/2}|U|^\theta\dd\operatorname{vol}.
\]
The left-hand side equals
$\lambda_0^{2\theta/\alpha-d_H}\int_{\HH^n}|Q|^\theta\dd g$.
Taking $\theta=2$ and $\theta=q$ gives the stated identities with
$C_\theta=n\lambda_0^{2\theta/\alpha-d_H}/(K_nc_0^\theta)$.
Finally, by \eqref{r5:form-domain},
\[
 \int_{\mathbb D_n}|\nabla_XU|^2\dd X+\frac{n-2}4\int_{\mathbb D_n}U^2\dd\operatorname{vol}
 =\frac{\|\nabla_H v\|_2^2}{4K_nc_0^2}.
\]
Both integrals are finite since $n\ge3$.
\end{proof}

The scale $\lambda$ in Proposition~\ref{sp:balance} may depend on $Q$.
To compare two ground states, we show that their lifts at the fixed
scale $\lambda_0$ in \eqref{sp:lift} are close to the same Gaussian $U_G$.

\begin{proposition}\label{sp:common-profile}
Let $n$ be sufficiently large and $0<\kappa<1$. For every full-space
ground state $Q\in H_e$, the lift $U=\Lambda Q$ satisfies the pointwise bounds
\[
 U\le C_1\quad\text{on }\mathbb D_n,\qquad
 U\le C_1e^{-(r-R_*)}\quad\text{for }r\ge R_*.
\]
The error in the Gaussian approximation satisfies
\begin{equation}\label{sp:common-close}
 \norm{U-U_G}_{L^2(\dd X)}^2
       \le C\beta^{-1}n^{-1/2}.
\end{equation}
The lower bound on $n$ and the constants $C_1,R_*,C>0$ in
Appendix~\ref{sp:threshold-appendix} are independent of $\kappa$ and $Q$.
\end{proposition}
\begin{proof}
Since $Q$ is cylindrical and even in $t$, a dilation alone suffices to
impose the balance condition \eqref{sp:balance-eq}, as shown in
Appendix~\ref{r5:technical}. Let $\lambda$ be such a scale and $F$ the
corresponding Cayley transform. Comparing \eqref{sp:lift} with the
formula for $F$ in Proposition~\ref{sp:balance} gives, in half-plane coordinates,
\[
 U(s,t)=c\widetilde U(ds,dt),\qquad \widetilde U=A^{n/2}F,\qquad
 d=\frac{\lambda_0^2}{\lambda^2},\qquad c=\frac{d^{\gamma/\alpha}}{2^nc_vc_0}.
\]
For fixed $n$, $\lambda_0^2=n^2(1-\kappa)/\kappa$ tends to infinity as
$\kappa$ tends to $0$ and to zero as $\kappa$ tends to $1$.
The two scales remain comparable. Indeed, by \eqref{r5:env-frame},
$d=1+O(n^{-1})$ and $|\log c|=O(1)$ uniformly in $Q$ and $0<\kappa<1$.
For $R\ge2$, \eqref{r5:env-energy} gives
\[
 1\le\int U^2\dd\operatorname{vol}\le C_1,\qquad
 \int_{r>R}U^2\dd\operatorname{vol}\le C_1(R^{-2}+n^{-1}).
\]
Lemma~\ref{app:decay} gives the pointwise bounds.

To prove \eqref{sp:common-close}, we first compare the $L^2$ norms
of $U$ and $U_G$ with respect to Lebesgue measure.
Extend $U$ by zero to $\R^2$ and set
\[
 m=\int_{\R^2} U^2\dd X,\qquad
 m_*=\int_{\R^2}U_G^2\dd X=\frac{\pi e^{b-1}}{\sqrt b}.
\]
For a nonnegative function $W$, let
\[
 I_W=\int_{\mathbb D_n}s^\gamma W^q\dd\operatorname{vol},\qquad
 \mathcal D_*(W)=\int_{\R^2}
 \bigl(|\nabla W|^2+2\gamma X_1^2W^2-W^2\log W^2-2W^2\bigr)\dd X .
\]
Testing \eqref{sp:common-pde} with $U$ and using
\eqref{r5:profile-moments}--\eqref{r5:profile-residual}, we obtain
$\mathcal D_*(U)=O(n^{-1/2})$ and $I_U=4m+O(n^{-1/2})$,
uniformly in $Q$ and $\kappa$.

The uniform moment bound \eqref{r5:profile-moments} gives
$\int_{\mathbb D_n}(1+r)^3(1+|\log U|)^2U^2\dd\operatorname{vol}=O(1)$.
On $|X|\le\sqrt n/2$ we have $4A^{-2}\le64/9$. Elsewhere $r>\sqrt n$,
so the remaining mass is at most
$n^{-1/2}\int rU^2\dd\operatorname{vol}=O(n^{-1/2})$. Thus for large $n$,
\[
 1\le\int U^2\dd\operatorname{vol}\le (64/9)m+O(n^{-1/2}),\qquad m\ge1/8.
\]

The condition $c(Q)=0$ centers $Q^2\dd g$ on $\HH^n$. To apply
Proposition~\ref{sp:gaussian}, we normalize $U$ and center $U^2\dd X$
on $\R^2$. Set
\[
 \varphi=U/\sqrt m,\qquad \mu=\int_{\R^2}X\varphi^2\dd X,\qquad
 \varphi_c=\varphi(\cdot+\mu).
\]
By \eqref{r5:form-domain}, $\varphi\in H^1(\R^2)$.
Since $2|X|\le r$, the moment estimate above implies that
$|X|^2\varphi^2$ and $\varphi^2|\log\varphi^2|$ are integrable.
The Dirichlet integral and the entropy are invariant under translations,
whereas $\int X_1^2\varphi_c^2\dd X=\int X_1^2\varphi^2\dd X-\mu_1^2$.
Since $\varphi_c$ has unit $L^2$ norm and zero barycenter,
Proposition~\ref{sp:gaussian} yields
\[
 0\le D_b(\varphi_c)=D_b(\varphi)-2\gamma\mu_1^2 .
\]
Substituting $U=\sqrt m\,\varphi$ and using $\log m_*=C_b-2$, we find
$\mathcal D_*(U)=m[D_b(\varphi)+\log(m_*/m)]$.
Since $m\ge1/8$ and $\pi\le m_*\le2\pi$, we have
$m_*-m\le m_*\log(m_*/m)\le8m_*|\mathcal D_*(U)|=O(n^{-1/2})$.

For the upper bound, let $W=\min(1,(2-|X|/n^{1/64})_+)U_G$
and choose $t_W>0$ so that $t_W W$ satisfies the Nehari constraint.
The minimality of $Q$ in \eqref{r5:profile-comparison} and the bound
on $t_W^q I_W$ in \eqref{r5:profile-trial} give
\[
 I_U\le t_W^q I_W\le4m_*+O(n^{-1/2}).
\]
Since $I_U=4m+O(n^{-1/2})$, the two bounds yield $m=m_*+O(n^{-1/2})$.
Returning to the identity for $\mathcal D_*(U)$, we obtain
\[
 0\le D_b(\varphi_c)\le D_b(\varphi)
 =\frac{\mathcal D_*(U)}{m}+\log(m/m_*)=O(n^{-1/2}).
\]

It remains to estimate the effect of the translation by $\mu$.
Comparing the barycenters before and after dilation gives
$|\mu|=O(n^{-1/2})$ by \eqref{r5:profile-center}. Moreover,
$\int(bX_1^2+X_2^2)\varphi_c^2\dd X
\le(8m)^{-1}\int r^2U^2\dd\operatorname{vol}=O(1)$.
Thus $K_b(\varphi_c)$ is bounded, and \eqref{sp:gaussian-est} gives
$\|\varphi_c-G_b\|_2^2=O(\beta^{-1}n^{-1/2})$.
Since
$\|\mu\cdot\nabla G_b\|_2^2=(b\mu_1^2+\mu_2^2)/2\le|\mu|^2$,
we have $\|G_b(\cdot-\mu)-G_b\|_2\le|\mu|$.
Recalling that $U_G=\sqrt{m_*}G_b$, we obtain
\[
 \|U-U_G\|_2^2\le4m\|\varphi_c-G_b\|_2^2+4m|\mu|^2
                         +2(m-m_*)^2/m_* .
\]
The last two terms are $O(n^{-1})$, which proves \eqref{sp:common-close}.
We verify the value of $C$ after \eqref{r5:profile-center}.
\end{proof}

The difference of two positive solutions $U_1,U_2$ of \eqref{sp:common-pde}
satisfies a linear equation. To treat this equation and the linearized
equation at a single solution together, set
\[
 \begin{gathered}
 U_\theta=(1-\theta)U_1+\theta U_2,\qquad
 q_n=(1+\alpha)\int_0^1U_\theta^\alpha\dd\theta,\\
 \bar W=\int_0^1U_\theta^{1+\alpha}\dd\theta,\qquad
 \bar V=\frac{U_1+U_2}{2},\qquad
 V_n=\frac{n-2}4+\frac{b_0}ns-\frac{a_0}ns^\gamma q_n.
 \end{gathered}
\]
Since $U_1^{1+\alpha}-U_2^{1+\alpha}=q_n(U_1-U_2)$, the potential in
the equation for $U_1-U_2$ is $V_n$. For $U_1=U_2=U$, we have
$q_n=(1+\alpha)U^\alpha$, so $V_n$ is the linearized potential at $U$.
The weights $\bar V$ and $\bar W$ arise from the differences
$U_1^2-U_2^2$ and $U_1^q-U_2^q$, respectively.

\begin{proposition}\label{sp:exclusion}
Let $n$ be sufficiently large and $0<\kappa<1$.
Fix $C_1$, $R_*$ and $C$ as in Appendix~\ref{sp:threshold-appendix}.
Suppose that $U_1$ and $U_2$ satisfy the following conditions.
\begin{enumerate}[label=(F\arabic*)]
 \item $U_1$ and $U_2$ are smooth positive solutions of
       \eqref{sp:common-pde} on $\mathbb D_n$.
 \item Each $U_i$ satisfies the pointwise estimates in Proposition~\ref{sp:common-profile}.
 \item The $L^2$ estimate \eqref{sp:common-close} holds for both $U_1$ and $U_2$.
\end{enumerate}
Then every function $\Psi$ satisfying (H1)--(H3) below vanishes identically.
\begin{enumerate}[label=(H\arabic*)]
 \item $\Psi\in H^1_{\mathrm{loc}}(\mathbb D_n)$ is real and even in $X_2$, with
 \[
  \int|\nabla_X\Psi|^2\dd X+\int\Psi^2\dd\operatorname{vol}<\infty.
 \]
 \item For every $\Xi\in C_c^\infty(\mathbb D_n)$,
 \[
  \int\nabla\Psi\cdot\nabla\Xi\dd X
       +\int V_n\Psi\Xi\dd\operatorname{vol}=0.
 \]
 \item $\Psi$ satisfies the orthogonality conditions
 \[
  \int s^\gamma\bar W\Psi\dd\operatorname{vol}=0,\qquad
  \int s\bar V\Psi\dd\operatorname{vol}=0.
 \]
\end{enumerate}
\end{proposition}
\begin{proof}
Suppose that $\Psi\ne0$ and normalize it by $\int\Psi^2\dd\operatorname{vol}=1$.
Since $\dd X=A^2\dd\operatorname{vol}/4$, we have
$\|\Psi\|_{L^2(\dd X)}\le1/2$. In what follows, norms and inner products
are taken with respect to $\dd X$.

Write $D_a(x)=\{X\in\R^2:|X-x|\le a\}$ and $D_a=D_a(0)$.
For $R$ as in Proposition~\ref{sp:margins}, choose a radial cutoff
$\chi$ equal to one on $D_R$ and zero outside $D_{2R}$,
with $|\nabla\chi|\le2/R$ and $|\Delta\chi|\le6/R^2$.
Extend $u=\chi\Psi$ by zero to $\R^2$. By \eqref{r5:exc-mass},
$\|u\|_2^2\ge\int_{D_R}\Psi^2\dd X>16/R^2$.
We will show that $\|u\|_2<4/R$.

We compare the operator in (H2) with the harmonic oscillator
\[
 H_b=\tfrac14(-\Delta+W_0),\qquad W_0=b^2X_1^2+X_2^2-b-3 ,
\]
and let $\Pi_1$ be the orthogonal projection onto $\mathbb R X_1U_G$.
Taking $m=0$ in the Hermite expansion of Proposition~\ref{sp:full-model}
gives the eigenvalues $(bk+l-1)/2$ of $H_b$. The same rescaling of $X_1$
applies for every $1<b<2$. Since $u$ is even in $X_2$, its Hermite
coefficients vanish for odd $l$.
The eigenvalue $(b-1)/2$ corresponding to $X_1U_G$ tends to zero as
$\kappa$ tends to $1$. We shall use (H3) to control $\Pi_1u$.
The remaining eigenvalues are $-1/2$ for $(k,l)=(0,0)$ and at least
$1/2$ for $k\ge2$ or $l\ge2$.

Let $z=(1-\Pi_1)u$ and denote by $z_j$ the sum of the terms with
$k+l\le j$ in its Hermite expansion. Dividing each coefficient of
$z_j$ by the corresponding eigenvalue gives a function $\Phi_j$
such that $H_b\Phi_j=z_j$ and $\|\Phi_j\|_2\le2\|z_j\|_2$.
Taking the inner product with $\Phi_j$, we also obtain
\[
 \tfrac14\|\nabla\Phi_j\|_2^2
 \le\langle z_j+(b+3)\Phi_j/4,\Phi_j\rangle
 \le7\|z_j\|_2^2 .
\]
With $W_n=4A^{-2}V_n$, condition (H2) reads $-\Delta\Psi+W_n\Psi=0$
in the weak sense. By density we may test this equation with
$\chi\Phi_j$. Integration by parts gives
\[
 4\langle u,z_j\rangle
 =\langle (W_0-W_n)u,\Phi_j\rangle
  +2\langle\Psi\nabla\chi,\nabla\Phi_j\rangle
  +\langle\Psi\Delta\chi,\Phi_j\rangle .
\]
By \eqref{r5:exc-flat}, $\|W_n-W_0\|_{L^\infty(D_{2R})}\le R^{-2}$.
Using $\|\Psi\|_2\le1/2$ and the bounds on $\Phi_j$ and its gradient,
we obtain
\[
 4|\langle u,z_j\rangle|
 \le \tfrac12(2/R^2+24/R+12/R^2)\|z_j\|_2
 \le (13/R)\|z_j\|_2.
\]
Since $z_j\to z$ in $L^2$ and $\langle u,z\rangle=\|z\|_2^2$,
we conclude that $\|(1-\Pi_1)u\|_2\le13/(4R)$.

Since $u=\chi\Psi$, the projection $\Pi_1u$ is determined by
$\langle\Psi,\chi X_1U_G\rangle$. We use (H3) to construct a weight
orthogonal to $\Psi$ and close to $8\chi X_1U_G$ in $L^2(\dd X)$.
Subtracting the second identity in (H3) from the first, multiplying
by $\sqrt n/\kappa$ and using $\dd\operatorname{vol}=4A^{-2}\dd X$, we obtain
\[
 \int_{\mathbb D_n}\Psi\phi_n\dd X=0,\qquad
 \phi_n=4A^{-2}\frac{\sqrt n}{\kappa}
                (s^\gamma\bar W-s\bar V).
\]
To estimate $\phi_n$ uniformly as $\kappa$ tends to zero, we write
$h_\theta=-\log s+(2/n)\log U_\theta$ and use the identity
\[
 s^\gamma U_\theta^{1+\alpha}-sU_\theta
 =sU_\theta(e^{\kappa h_\theta}-1)
 =\kappa sU_\theta h_\theta\int_0^1e^{a\kappa h_\theta}\dd a .
\]
Averaging in $\theta$ removes the factor $1/\kappa$ in $\phi_n$.
On $D_R$, the leading terms of $\sqrt n\,h_\theta$ and $4A^{-2}sU_\theta$
are $2X_1$ and $4U_G$, respectively. Their product gives $8X_1U_G$.
The estimate \eqref{r5:exc-moment} also controls the contribution from
outside $D_R$ and gives $\|8\chi X_1U_G-\phi_n\|_2\le R^{-2}$ after
extending $\phi_n$ by zero. Since $\int\Psi\phi_n\dd X=0$, we have
$8|\langle u,X_1U_G\rangle|
=|\langle\Psi,8\chi X_1U_G-\phi_n\rangle|\le1/(2R^2)$.
As $e^{b-1}\ge b$, we have
$\|X_1U_G\|_2^2=\pi e^{b-1}/(2b^{3/2})\ge\pi/(2\sqrt2)>1$.
Thus $\|\Pi_1u\|_2\le1/(16R^2)$. It follows that
$\|u\|_2\le13/(4R)+1/(16R^2)<4/R$, contradicting the lower bound above.
\end{proof}

Lenzmann \cite[Propositions~2 and~3]{Lenzmann} used nondegeneracy of a
limiting ground state to prove local uniqueness for the pseudorelativistic
Hartree equation. Here we apply Proposition~\ref{sp:exclusion} directly to
the difference of two ground states in the common coordinates.

\begin{proposition}\label{sp:uniqueness}
For all sufficiently large $n$ and every $1<p<(d_H+2)/(d_H-2)$,
there is a unique centered positive ground state. Every positive
ground state is a left translate of this solution.
\end{proposition}
\begin{proof}
Proposition~\ref{sp:basic} gives a positive ground state, and
Proposition~\ref{sp:orbits} gives a unique centered translate of
each such state. Suppose that $Q_1$ and $Q_2$ are distinct centered
ground states for the same $n$ and $p$. By Theorem~\ref{sp:symmetry},
both belong to $H_e$. Hence their lifts $U_i=\Lambda Q_i$ satisfy
(F1)--(F3) by Propositions~\ref{sp:common-equation} and~\ref{sp:common-profile}.

Since the dilation in \eqref{sp:lift} is invertible and $s^{n/2}>0$
for $s>0$, the map $\Lambda$ is injective. Thus
$0<a=\|U_1-U_2\|_{L^2(\mathrm d\operatorname{vol})}<\infty$.
The normalized difference $\Psi=(U_1-U_2)/a$ is even in $X_2$
and satisfies the energy bound in (H1).
Since $U_1^{1+\alpha}-U_2^{1+\alpha}=q_n(U_1-U_2)$,
subtracting the equations for $U_1$ and $U_2$ and dividing by $a$
gives (H2) in weak form. Applying the fundamental theorem of calculus
to $U_\theta^2$ and $U_\theta^q$, we obtain
\[
 2a\bar V\Psi=U_1^2-U_2^2,\qquad qa\bar W\Psi=U_1^q-U_2^q.
\]
We integrate these identities against $s\,\dd\operatorname{vol}$
and $s^\gamma\dd\operatorname{vol}$, respectively.
By Proposition~\ref{sp:common-equation}, the integrals converge
absolutely and the right-hand sides equal
$C_2(M_{Q_1}-M_{Q_2})$ and $C_q(P_{Q_1}-P_{Q_2})$.
Both vanish by Proposition~\ref{sp:physical-moments}, proving (H3).
Proposition~\ref{sp:exclusion} now gives $\Psi=0$, contrary to
$\|\Psi\|_{L^2(\dd\operatorname{vol})}=1$.
\end{proof}

By Theorem~\ref{sp:symmetry}, the unique centered ground state $Q_c$
given by Proposition~\ref{sp:uniqueness} is cylindrical and even in $t$.
This proves part~(i) of Theorem~\ref{sp:main}.

We now turn to nondegeneracy. When $U_1=U_2$ in
Proposition~\ref{sp:exclusion}, (H2) is the linearized equation on the disk.

\begin{proposition}\label{sp:even-kernel}
For all sufficiently large $n$ and every $0<\kappa<1$, each full-space
ground state $Q\in H_e$ satisfies
\[
 \Ker_{\cH}L_Q\cap H_e=\{0\}.
\]
\end{proposition}
\begin{proof}
Let $\psi\in\Ker_{\cH}L_Q\cap H_e$ and set $U_1=U_2=U=\Lambda Q$,
$\Psi=\Lambda\psi$. Then $q_n=(1+\alpha)U^\alpha$, $\bar V=U$
and $\bar W=U^{q-1}$.
Propositions~\ref{sp:common-equation} and~\ref{sp:common-profile}
give (F1)--(F3), while \eqref{r5:form-domain} and the evenness of
$\psi$ in $t$ give (H1).

To verify (H2), set $v=\lambda_0^{2/\alpha}Q\circ\delta_{\lambda_0}$
and $h=\lambda_0^{2/\alpha}\psi\circ\delta_{\lambda_0}$.
After this rescaling, the weak form of $L_Q\psi=0$ is
\[
 \int_{\HH^n}\big[\nabla_Hh\cdot\nabla_Hw+
       (\lambda_0^2-pv^\alpha)hw\big]\dd g=0\qquad (w\in\cH).
\]
Given $\Xi\in C_c^\infty(\mathbb D_n)$, write $\Xi$ in half-plane
coordinates and take $w(z,t)=c_0s^{-n/2}\Xi(s,t)$, where $s=|z|^2$.
This test function vanishes near $s=0$. Polarizing \eqref{r5:form-domain}
gives
\[
 \frac{1}{4K_nc_0^2}\int_{\HH^n}\nabla_H h\cdot\nabla_Hw\dd g
 =\int_{\mathbb D_n}\nabla_X\Psi\cdot\nabla_X\Xi\dd X
 +\frac{n-2}4\int_{\mathbb D_n}\Psi\Xi\dd\operatorname{vol}.
\]
After division by $4K_nc_0^2$, the lower order terms contribute
$\frac{b_0}ns-\frac{p a_0}ns^\gamma U^\alpha$ to the potential.
This proves (H2).

The same change of variables in the two orthogonality relations gives
\[
 \int_{\mathbb D_n}sU\Psi\dd\operatorname{vol}=C_2\int_{\HH^n}Q\psi\dd g,\qquad
 \int_{\mathbb D_n}s^\gamma U^{q-1}\Psi\dd\operatorname{vol}
     =C_q\int_{\HH^n}Q^p\psi\dd g .
\]
Since $Q,Q^p,\psi\in L^2$, both integrals on the right converge
absolutely. They vanish by \eqref{sp:jacobi-moments}, proving (H3).
It follows from Proposition~\ref{sp:exclusion} that $\Psi=0$,
and hence $\psi=0$ by the injectivity of $\Lambda$.
\end{proof}

To identify the remaining Jacobi fields, we expand each field in
spherical harmonics in the $z$ variable and split the coefficient of
the constant harmonic into its even and odd parts in $t$.
This argument requires only $n\ge2$.
Let $Q\in H_e$ be a centered full-space ground state.
Write $Q(g)=v(|z|^2,t)$ and set
\[
 \mathcal O=(0,\infty)\times\R,\qquad d\varpi=s^{n-1}\dd s\dd t,
 \qquad \psi_0=\sqrt{s}\,(v_s+i v_t).
\]
Let $Y$ be the restriction to $S^{2n-1}$ of a complex harmonic
polynomial of bidegree $(j,k)$. Set $m=j+k$, $\ell=j-k$ and
$c_m=m(m+2n-2)$. On the coefficient of $Y$, the linearized operator
takes the form
\[
 \mathcal L_{j,k}G=-4(sG_{ss}+nG_s+sG_{tt})
              +\frac{c_m}sG+4i\ell G_t+(1-pv^{p-1})G.
\]
Although the Jacobi fields are real, their coefficients in this expansion
may be complex.

\begin{proposition}\label{sp:sectors}
Let $n\ge2$ and let $Q(g)=v(|z|^2,t)$ be a centered full-space ground
state in $H_e$.
\begin{enumerate}[label=(\roman*),ref=(\roman*)]
\item\label{sp:seed} On $\mathcal O$,
\[
 v_{ss}+v_{tt}>0,\qquad v_s(s,0)<0\quad(s>0),\qquad
 v_s+i v_t\ne0.
\]
\item Suppose $j+k\ge1$ and $G\in C^\infty(\mathcal O)$ satisfies
$\mathcal L_{j,k}G=0$ and
\[
 \int_{\mathcal O}|G|^2(1+s^{-1})\dd\varpi<\infty.
\]
Then $G=0$ unless $(j,k)=(1,0)$ or $(0,1)$. In these two cases,
\[
 G=c\psi_0\quad\text{if }(j,k)=(1,0),\qquad
 G=c\overline{\psi_0}\quad\text{if }(j,k)=(0,1),\qquad c\in\CC.
\]
\item Suppose $G$ is a smooth bounded solution of $\mathcal L_{0,0}G=0$
in $\mathcal O$. If $G$ is odd in $t$ and belongs to $L^2(d\varpi)$,
then $G=cv_t$ for some constant $c$.
\end{enumerate}
\end{proposition}
The proof is given in Appendix~\ref{r5:technical}.
In degree one, \eqref{r6:angular-form} forces the quotient of $G$ by
the translation mode to be constant. In higher degrees, the additional
positive term forces $G=0$.

\begin{theorem}\label{sp:angular-kernel}
Let $n\ge2$ and let $Q\in H_e$ be a centered full-space ground state. Then
\[
 \Ker_{\cH}L_Q=(\Ker_{\cH}L_Q\cap H_e)\oplus
 \operatorname{span}_{\R}\{\bar X_jQ,\bar Y_jQ,\partial_tQ:1\le j\le n\}.
\]
In particular, $Q$ is nondegenerate if and only if $\Ker_{\cH}L_Q\cap H_e=\{0\}$.
\end{theorem}
\begin{proof}
Let $\psi\in\Ker_{\cH}L_Q$ be real. By Lemma~\ref{r1:regularity},
$\psi$ is a smooth solution of $L_Q\psi=0$.
Write $z=\sqrt s\,\omega$. By \cite[(5.5)]{FL}, the spherical harmonics
of bidegrees $(j,k)$, $j,k\ge0$, give an orthogonal decomposition
of $L^2(S^{2n-1},\sigma_{n-1})$. We expand $\psi$ in an orthonormal
basis of such harmonics. Each basis function $Y$ satisfies
\[
 -\Delta_S Y=c_mY,\qquad T_JY=-i\ell Y,\qquad m=j+k,\quad\ell=j-k.
\]
The second identity follows by differentiating
$Y(e^{-ia}\omega)=e^{-i\ell a}Y(\omega)$ at $a=0$, since
$T_J=-T_\omega$ generates these rotations. The coefficient of $Y$ is
\[
 G_Y(s,t)=\int_{S^{2n-1}}\psi(\sqrt s\,\omega,t)
                       \overline{Y(\omega)}\dd\sigma_{n-1}(\omega).
\]
For $s>0$, $G_Y$ is smooth and
$\Delta_z=4(s\partial_{ss}+n\partial_s)+s^{-1}\Delta_S$.
Since $\Delta_S$ is symmetric and $T_J$ is skew-symmetric,
the coefficient of $Y$ in $T_J\psi_t$ is $-i\ell\,\partial_tG_Y$.
Projecting the equation
$(-\Delta_z-4s\partial_{tt}-4T_J\partial_t+1-pv^{p-1})\psi=0$
onto $Y$ therefore gives $\mathcal L_{j,k}G_Y=0$.

By Proposition~\ref{sp:fourth}, $|\psi|\le C Q$. The decay estimate in
Lemma~\ref{r1:weighted} therefore gives, for every $a>0$,
\[
 |G_Y(s,t)|\le C_{a,Y}(1+s^2+t^2)^{-a/2}.
\]
Thus $G_Y$ is bounded and belongs to $L^2((1+s^{-1})\dd\varpi)$.
Indeed, $s^{n-2}$ is integrable at zero for $n\ge2$, and $a>n+1$
suffices at infinity.

For $Y=1$, the function $u_0(z,t)=G_1(|z|^2,t)$ is the average of
$\psi(Mz,t)$ over $U(n)$ with respect to normalized Haar measure.
Since rotations preserve the $\cH$ norm and leave $Q$ invariant,
averaging the weak equation gives $u_0\in\Ker_{\cH}L_Q$.
The map $(z,t)\mapsto(\bar z,-t)$ preserves Haar measure, fixes $Q$
and sends $X_j,Y_j$ to $X_j,-Y_j$, respectively.
Since $u_0$ is cylindrical, $u_0(z,-t)$ is also a Jacobi field.
The even part of $u_0$ belongs to $\Ker_{\cH}L_Q\cap H_e$.
The odd part of $G_1$ is a bounded solution of $\mathcal L_{0,0}G=0$
in $L^2(\dd\varpi)$. By Proposition~\ref{sp:sectors}(iii) it equals $cv_t$
for some $c\in\R$.

In degree one, the functions $\sqrt n\,\omega_a$ and
$\sqrt n\,\bar\omega_a$, $1\le a\le n$, form an orthonormal basis
since $\int\omega_a\bar\omega_b\dd\sigma_{n-1}=\delta_{ab}/n$.
By Proposition~\ref{sp:sectors}(ii), the coefficient of $\sqrt n\,\omega_a$
is $d_a\psi_0$, $d_a\in\CC$, and all coefficients of higher degree vanish.
Since $\psi$ is real, $G_{\bar Y}=\overline{G_Y}$.
By the definition of the right-invariant fields,
\[
 \bar X_aQ+i\bar Y_aQ=2z_a(v_s+i v_t)=2\omega_a\psi_0 .
\]
Each conjugate pair thus contributes
$\sqrt n\,\operatorname{Re}[d_a(\bar X_aQ+i\bar Y_aQ)]$.
By completeness, subtracting these translation derivatives and $c\,\partial_tQ$
from $\psi$ leaves only the even part of $u_0$. The sum is direct by parity.
The horizontal translation derivatives are odd in $z$, while among the
terms even in $z$ only $\partial_tQ$ is odd in $t$.
By Propositions~\ref{sp:basic} and~\ref{sp:orbits}, the $2n+1$ translation
derivatives are linearly independent Jacobi fields.
\end{proof}

Fix $n$ large enough for part~(i) of Theorem~\ref{sp:main} and
Proposition~\ref{sp:even-kernel} to hold throughout the subcritical range.
For any positive ground state $Q$, its centered translate $Q_c$ belongs
to $H_e$ and satisfies $\Ker_{\cH}L_{Q_c}\cap H_e=\{0\}$.
By Theorem~\ref{sp:angular-kernel}, the $2n+1$ translation derivatives
of $Q_c$ form a basis of $\Ker_{\cH}L_{Q_c}$.

By left invariance, $Tu=u\circ\tau_{c(Q)^{-1}}$ maps $Q_c$ to $Q$
and $\Ker_{\cH}L_{Q_c}$ onto $\Ker_{\cH}L_Q$.
Differentiating $T(Q_c\circ\tau_h)=Q\circ\tau_{c(Q)\circ h\circ c(Q)^{-1}}$
at the identity shows that $T$ also maps the tangent space to the
translation orbit at $Q_c$ onto that at $Q$, since conjugation is a
smooth automorphism. Thus the $2n+1$ translation derivatives of $Q$
form a basis of $\Ker_{\cH}L_Q$. This proves part~(ii) of Theorem~\ref{sp:main}.

\appendix
\section{Verification of the dimension threshold}\label{sp:threshold-appendix}
We verify the bound $n_0=2^{2^{4096}}$ in Remark~\ref{sp:explicit-threshold}.
We first fix a stability constant in Theorem~\ref{sp:critical} that is
independent of the dimension. Set
\[
 \beta=2^{-28}B^{-2},\qquad B=(L_0+1)(4L_0)^{L_0},\qquad L_0=2^{108}.
\]
For $m\ge2$, let $s=2d_H(m)/(d_H(m)-2)$ and $a=m^2/4$. Write
$\Delta(u)=\mathcal E_m(u)-a\norm u_s^2$ and
$d(u)^2=\inf_{v\in\mathcal M_m}\mathcal E_m(u-v)$.
With $\tau=16\beta/(1+16\beta)\ge8\beta$, Lemma~\ref{r3:critical-local}
gives $\Delta(u)\ge d(u)^2/(8m)$ for $u\ge0$ and
$d(u)^2\le\tau\mathcal E_m(u)$.

We apply \cite[(2.16)]{CLTW} with $\delta=\tau$. Normalizing the surface
measure leaves the ratios $d(u)^2/\mathcal E_m(u)$ and $\Delta(u)/d(u)^2$
unchanged for $d(u)>0$. The global stability constant for nonnegative
functions is at least $\tau$ times the local one. Hence
$\Delta(u)\ge\tau d(u)^2/(8m)$ for every nonnegative $u\in\mathcal F_m$.
To pass to real-valued functions we apply the estimate for the positive and
negative parts in \cite[Proposition~2.3]{CLTW}. This gives
\[
 \Delta(u)\ge\min\Bigl\{\frac{\tau}{16m},1-2^{-1/(m+1)}\Bigr\}d(u)^2
 \ge\frac{\beta}{2m+2}d(u)^2,
\]
since $\tau\ge8\beta$ and $1-2^{-1/(m+1)}\ge1/[4(m+1)]$.
This proves \eqref{sp:entropy-stable} with the stated $\beta$.

For $0<\kappa\le3/4$ we use the dimension bounds
\[
 n_1=(2^{3000}/\beta)^3,\qquad n_2=(2^{3000}/\beta)^{2^{30}}
\]
for Theorems~\ref{sp:full-profile} and~\ref{sp:lower-kernel}, respectively.
In Theorem~\ref{sp:full-profile} we take
$h_*=2^{120}\beta^{-1}n^{-1/3}$ and $\epsilon_n=2^{215/4}\beta^{-1/32}n^{-1/96}$.

For $n\ge2^{1000000}$ and $0<\kappa<1$, Proposition~\ref{sp:common-profile}
holds with $C_1=2^{300}$, $R_*=2^{401}$ and $C=2^{60000}$.
With these constants in (F2) and (F3), $n\ge n_0$ ensures that the error
in \eqref{sp:common-close} is small enough for the proof of Proposition~\ref{sp:exclusion}.

\begin{proposition}\label{sp:margins}
We have $2^{24}<n_1<n_2<n_0$ and $2^{1000000}<n_0$.
For $n\ge n_1$ we have $h_*\le 2^{-2880}$, and for $n\ge n_2$ we have
$\epsilon_n,n^{-1/2}\le\beta^{2^{20}}$.
For $n\ge n_0$, set
\[
 R=2^{410},\qquad \varepsilon_*=2^{-2^{2048}},\qquad
 C_R=2^{1000}(1+R)^{10}e^{32R^2}.
\]
Then
\[
 2^{16000}(R+1)\beta^{-1/4}n^{-1/8}\le\varepsilon_*,\qquad
 C_R(\varepsilon_*+n^{-1/2})\le2^{-2000}.
\]
\end{proposition}

\begin{proof}
Let $t=\log_2(\beta^{-1})$ and $s=\log_2 n$. By the definition of $\beta$,
\[
 t=28+2\log_2(2^{108}+1)+220\cdot2^{108},
 \qquad 2^{115}<t<2^{116}.
\]
Since $24<\log_2 n_1=3(3000+t)<\log_2 n_2=2^{30}(3000+t)<2^{147}$
and $\log_2 n_0=2^{4096}$, the dimension bounds follow.
For $n\ge n_1$, substitution gives $h_*\le2^{-2880}$.
For $n\ge n_2$, $s\ge2^{30}(3000+t)$ implies
$\log_2\epsilon_n=215/4+t/32-s/96\le-2^{20}t$ and $-s/2\le-2^{20}t$.

For \eqref{sp:complement}, take $n\ge n_2$ and fix $R_0=2^{40}$, $T=2^{20}$,
$L=2^{100}$ as in \eqref{r4:proj-cutoff}. Since $n^{-1/2}<2^{-160}$,
the two square roots in Proposition~\ref{sp:two-projections} give
$\|U_\psi-u_L\|_2\le4/R_0+3/T<2^{-18}$. For $z=(1-\Pi)u_L$ we use
\[
 \sqrt2\,\beta^{-1}n^{-1}
 +\beta^{-5/4}(\epsilon_n^{1/8}+n^{-1/2})
 \le 4\beta^{2^{17}-5/4}\le\beta^{100}.
\]
Hence $\|z\|_2\le32/R_0+\beta^{100}\le2^{-34}$ and
$\|(1-\Pi)U_\psi\|_2\le2^{-18}+2^{-34}<2^{-17}<1/2$.
To compare the logarithms in the proof of \eqref{r4:potential}, we need
$\epsilon_n^{1/4}\le\beta^{2^{18}}\le e^{-2R_0^2}/2$.
This follows from $2^{18}\log_2(\beta^{-1})>2^{133}>1+2R_0^2\log_2 e$.

For Proposition~\ref{sp:exclusion}, $R=2^{410}$ and $s\ge2^{4096}$, so
\[
 \log_2\bigl(2^{16000}(R+1)\beta^{-1/4}n^{-1/8}\bigr)
 <16000+411+2^{114}-2^{4093}<-2^{2048}=\log_2\varepsilon_*.
\]
Also $\log_2 C_R<1000+4110+1.45\cdot2^{825}<2^{826}$.
Since $n^{-1/2}\le\varepsilon_*$,
$\log_2[C_R(\varepsilon_*+n^{-1/2})]\le1+2^{826}-2^{2048}<-2000$.
\end{proof}

We first specify the constants in \eqref{sp:J-upper} for $n\ge2^{24}$ and
$0<\kappa\le3/4$. Since $0\le D\le1$, the error in replacing
$\frac{d_H}{2}\log(1+D/n)$ by $D$ is at most $2/n$.
The bounds in \eqref{r3:q-path} and \eqref{r3:q-pure} then give
\[
 \Bigl|\frac n\kappa\log G(\Phi)-J(\Phi)\Bigr|
 \le \frac2n+\frac{2^{27}\kappa+2^{25}+2^{28}+2^{16}\gamma}{\sqrt n}
 \le \frac{2^{40}}{\sqrt n}.
\]
Applying this estimate to $F$ and $V$ and using $|J(V)-j|\le2^{15}/n$
from \eqref{r3:q-trial}, we get $J(F)\le j+2^{42}/\sqrt n$.

We now verify the constants in Theorem~\ref{sp:full-profile} for
$n\ge n_1$ and $0<\kappa\le3/4$. By \eqref{r3:q-r2}, \eqref{r3:q-r4} and \eqref{r3:q-means},
the second and fourth moments of $\varphi^2\dd X$ are at most $6$
and $2^{12}$, respectively, and the barycenter has norm at most $2^9/\sqrt n$.
The cutoff at radius $R_n=n^{1/6}$ therefore gives
$1-m\le2^{12}R_n^{-4}$ and $m|\mu|\le2^9n^{-1/2}+2^{12}R_n^{-3}$.
In particular, $m\ge1/2$, $|\mu|\le2^{14}n^{-1/2}$ and
$K_b(\widetilde\varphi_{R_n})\le 2\cdot6/m\le24$.

The upper bound $J(F)-j\le2^{42}n^{-1/2}$ gives
$J(F)-j+|J(F)-j|\le2^{43}n^{-1/2}$.
Combining \eqref{sp:conditional-final} with \eqref{r3:base-localization}
and using $2\gamma m\mu_1^2\le2^{29}/n$, we obtain
\begin{equation}\label{app:balanced-small}
 mD_b(\varphi_{R_n})+\|\sqrt A\,fD_ch\|_2^2+\tfrac\beta2 \mathcal R(F)+|J(F)-j|
 \le 2^{27}n^{-1/3},
\end{equation}
since $2^{26}+2^{43}n^{-1/6}+(4+2^{29})n^{-2/3}\le2^{27}$ for $n\ge n_1$.
Since $D_b(\varphi_{R_n})\ge D_b(\widetilde\varphi_{R_n})\ge0$ and $m\ge1/2$,
this proves the first two bounds in Theorem~\ref{sp:full-profile} with
$C=2^{27}$ and gives $D_b(\varphi_{R_n})\le2^{28}n^{-1/3}$.
Applying \eqref{sp:gaussian-est} to $\widetilde\varphi_{R_n}$ and using
$\|G_b(\cdot-\mu)-G_b\|_2\le|\mu|$, we obtain
\begin{equation}\label{app:balanced-plane}
 \|\varphi_{R_n}-G_b\|_2^2
 \le 2\cdot2^{18}\cdot24\cdot2^{28}\beta^{-1}n^{-1/3}+2^{29}/n
 \le 2^{52}\beta^{-1}n^{-1/3}\le h_*.
\end{equation}

To estimate $d=\|F-Vg_\eta\|_2$, we first use
$\|U_{R_n}-G_bh_0\|_2\le2^{13}h_*^{1/8}$ from \eqref{r3:fiber-separation}.
Since $2\mathcal R(F)\le h_*$ by \eqref{app:balanced-small}, the choice of $g_\eta$ gives
$\|h_0-g_\eta\|_2^2\le2[(2^{13}+1)^2+1]h_*^{1/4}\le2^{30}h_*^{1/4}$.
Combining these bounds with $2\sqrt{1-m}\le2^7n^{-1/3}$ and
$\|\sqrt{\varrho_n}V-G_b\|_2\le22/n$ from \eqref{r3:q-trial}, we obtain
\[
 d\le2^7n^{-1/3}+(2^{13}+2^{15})h_*^{1/8}+22/n
 \le2^{16}h_*^{1/8}\le2^{-344}.
\]
To replace $g_\eta$ by $1$, we use the balance condition \eqref{sp:balance-eq}.
Let $r=|\eta|>0$ and $l=\sqrt A\,\operatorname{Re}\langle\omega,\eta/r\rangle$.
At $t=\kappa$, \eqref{r3:q-path} gives
$\|F-\sqrt{\mathrm d\nu_q/\mathrm d\sigma_n}\|_2\le2^9/\sqrt n$.
Since $|l|\le1$ and $\|l\|_{L^2(\nu_q)}\le1/\sqrt n$, we obtain
$\|lF\|_2\le(2^9+1)/\sqrt n=513/\sqrt n$ and
$|\int l\dd\rho|\le2^9(513+1)/n\le2^{19}/n$.
Comparing the first moments of $F^2$ and $(Vg_\eta)^2$ as in
Theorem~\ref{sp:full-profile}, we obtain from Lemma~\ref{r3:optimizer-moments}
and $\sqrt{32/(n-1)}\le6/\sqrt n$ that
\[
 \tfrac13 r\le\bigl((1-2/n)/2-\sqrt2\,d\bigr)r
 \le 2^{19}/n+519d/\sqrt n .
\]
Thus $\sqrt n\,r\le 2^{21}/\sqrt n+2^{11}d\le2^{28}h_*^{1/8}<1/2$.
The same bound holds for $r=0$. Since \eqref{r3:optimizer-three} gives
$\|g_\eta-1\|_2^2\le(n-1)r^2/(1-r^2)\le2nr^2$, we have
\begin{equation}\label{app:balanced-l2}
 \|F-V\|_2\le d+\sqrt{2n}\,r\le2^{29}h_*^{1/8}.
\end{equation}
By \eqref{r3:energy-upgrade}, $|D(F)-D(V)|\le2^{40}h_*^{1/16}$ and
$\|A_SV/n\|_2\le2$. Expanding the quadratic form gives
$\tfrac4n E_n(F-V)\le |D(F)-D(V)|+8\|F-V\|_2\|A_SV/n\|_2$.
Using \eqref{app:balanced-l2} and $h_*\le1$, we obtain
\[
 \|F-V\|_2^2+\tfrac4n E_n(F-V)
 \le \bigl((2^{29})^2+2^{40}+8\cdot2^{29}\cdot2\bigr)h_*^{1/16}
 \le 2^{100}h_*^{1/16}=\epsilon_n^2.
\]
Thus all the estimates in Theorem~\ref{sp:full-profile} hold with
$C=2^{50+120/32}=2^{215/4}$.

\begin{proof}[Proof of Remark~\ref{sp:explicit-threshold}]
For $n\ge n_0$, Proposition~\ref{sp:margins} gives $n\ge n_2>n_1>2^{24}$.
If $0<\kappa\le3/4$, Theorem~\ref{sp:lower-kernel} and \eqref{sp:orbitdim}
give $G_{Q_c}=U(n)$, so $Q_c\in H_e$ by Proposition~\ref{sp:phase}.
Theorem~\ref{sp:upper} covers the remaining exponents since $2n/(4n-3)<3/4$ for $n\ge3$.

By Proposition~\ref{sp:margins}, $n\ge2^{1000000}$, so Proposition~\ref{sp:common-profile} applies.
The last two estimates in Proposition~\ref{sp:margins} control the errors
$U_i-U_G$ and $4A^{-2}V_n-W_0$ on $D_{2R}$. For $R=2^{410}$,
\[
 \log_2\!\bigl((R+3)^4 n^{-1/2}\bigr)
 < 4\cdot411-2^{4095}<-2^{4094}.
\]
Moreover, $R_*=2^{401}$ gives $R_*+2^9\le2^{-8}R$.
Since $1+8R^2\log_2 e<2^{825}<2^{2047}$ and
$-\log_2\varepsilon_*=2^{2048}$, we have
$\varepsilon_*\le\tfrac12 e^{-8R^2}$ and
$e^{4R^2}\varepsilon_*\le2^{-2^{2047}}$.
Proposition~\ref{sp:exclusion} thus applies both to the difference of the lifts
in Proposition~\ref{sp:uniqueness} and to the lifted Jacobi field in
Proposition~\ref{sp:even-kernel}. The angular decomposition in
Proposition~\ref{sp:sectors} and Theorem~\ref{sp:angular-kernel} requires only $n\ge2$.
\end{proof}

\section{Energy-space estimates and automatic symmetry}\label{r1:fixed-app}
The next four lemmas establish the regularity and decay in
Proposition~\ref{sp:basic} and justify differentiation along translation
and rotation orbits. Throughout these lemmas we assume $n\ge1$ and
$1<p<(d_H+2)/(d_H-2)$. We write $(Z_1,\ldots,Z_{2n})=(X_1,\ldots,X_n,Y_1,\ldots,Y_n)$
and use Haar measure $\dd g$ on $\HH^n$. Constants may depend on $n$, $p$ and the solution.

\begin{lemma}\label{r1:energy-tools}
The space $C_c^\infty(\HH^n)$ is dense in $\cH$, and $\cH$ embeds
continuously into $L^s(\HH^n)$ for $2\le s\le 2d_H/(d_H-2)$.
If $u\in\cH$ and $G\in C^1(\R)$ has bounded derivative and $G(0)=0$,
then $G(u)\in\cH$ and $\nabla_H G(u)=G'(u)\nabla_Hu$.
Both $u_+=\max(u,0)$ and $u_-=(-u)_+$ belong to $\cH$.
\end{lemma}

\begin{proof}
Choose a smooth nonincreasing cutoff $\chi$ on $[0,\infty)$, equal to
one on $[0,1]$ and zero on $[2,\infty)$. Since
$|\nabla_H\rho_H^4|=4|z|\rho_H^2$, we have $|\nabla_H\rho_H|=|z|/\rho_H\le1$
away from the identity. Thus $\chi_R(g)=\chi(\rho_H(g)/R)$ is smooth,
has support in $\overline{B(0,2R)}$ and satisfies
$\norm{\nabla_H\chi_R}_\infty\le \norm{\chi'}_\infty/R$.
By the product rule, $\chi_Ru\to u$ in $\cH$. We may therefore assume
that $u$ has compact support. Let $\varphi_\varepsilon$ be a smooth nonnegative
approximate identity of mass one supported in $B(0,\varepsilon)$ and set
\[
 u_\varepsilon(g)=\int\varphi_\varepsilon(h)u(h^{-1}\circ g)\dd h
                 =\int\varphi_\varepsilon(g\circ h^{-1})u(h)\dd h .
\]
The second expression shows that $u_\varepsilon\in C_c^\infty(\HH^n)$,
while the first gives $Z_i u_\varepsilon=(Z_i u)_\varepsilon$ in distributions
by left invariance. Continuity of left translations in $L^2$ now gives
$u_\varepsilon\to u$ in $\cH$. By density, the \hyperlink{horizontal-sobolev}{horizontal
Sobolev inequality of Section~1} extends to $\cH$.
Interpolation with $L^2$ gives the remaining embeddings.

Let $u_k\in C_c^\infty(\HH^n)$ converge to $u$ in $\cH$ and almost everywhere.
Since $G'$ is bounded, $G(u_k)\to G(u)$ in $L^2$.
Since $Z_i u_k\to Z_i u$ in $L^2$ and $G'(u_k)Z_i u\to G'(u)Z_i u$
in $L^2$ by dominated convergence, we obtain the chain rule.
Applying it to $G_\varepsilon(s)=\mathbf 1_{\{s>0\}}
(\sqrt{s^2+\varepsilon^2}-\varepsilon)$ and letting $\varepsilon\to0$
gives $\nabla_H u_+=\mathbf 1_{\{u>0\}}\nabla_Hu$.
Replacing $u$ by $-u$ gives the formula for $u_-$.
\end{proof}

\begin{lemma}\label{r1:regularity}
Every nonnegative weak solution $Q\in\cH$ of $-\Delta_HQ+Q=Q^p$
with $Q\not\equiv0$ has a smooth, bounded, strictly positive representative
that tends uniformly to zero as $\rho_H(g)\to\infty$.
Every element of $\Ker_{\cH}L_Q$ is smooth.
\end{lemma}

\begin{proof}
Let $s_*=2d_H/(d_H-2)$, $V=Q^{p-1}$ and $r=s_*/(p-1)>d_H/2$.
Then $V\in L^r$ and $2<2r'<s_*$, where $r'=r/(r-1)$.
For $a\ge1$ and $L>0$, let $G(s)=s^a$ on $[0,L]$, extend $G$ by the
tangent line at $L$ for $s>L$, and then by oddness to $\R$.
Set $H(s)=\int_0^sG'(\sigma)^2\dd\sigma$. Both $G$ and $H$ satisfy
the hypotheses of Lemma~\ref{r1:energy-tools}.
For $s\ge0$, monotonicity of $G'$ and $sG'(s)\le aG(s)$ give
$sH(s)\le a^2 G(s)^2$. By H\"older's inequality and the embedding
$\cH\hookrightarrow L^q$, we may test the equation with $H(Q)$.
Dropping the nonnegative term $\int QH(Q)$ and applying the Sobolev
inequality, we obtain
\[
 \norm{G(Q)}_{s_*}^2\le C_n^2 a^2\int V G(Q)^2
     \le C_n^2 a^2\norm V_r\norm{Q}_{2r'a}^{2a}.
\]
Letting $L\to\infty$ and applying Fatou's lemma gives
$\norm Q_{s_*a}\le(C_n^2\norm V_r a^2)^{1/(2a)}\norm Q_{2r'a}$.
Set $\mu=s_*/(2r')>1$. Starting from $Q\in L^{2r'}$, we iterate
with $a=\mu^j$, $j\ge0$. The product of the resulting factors converges
since $\sum_{j\ge0}(1+j)\mu^{-j}<\infty$. Hence $Q\in L^\infty$.

For higher regularity we use the following local estimate in Euclidean
Sobolev spaces. If
$u,\Delta_Hu\in W^{k,s}_{\rm loc}$, $k\ge0$ and $1<s<\infty$,
then $u\in W^{k+1,s}_{\rm loc}$. Indeed, the right-invariant fields
$\bar{X}_j,\bar{Y}_j$ $(1\le j\le n)$ and $\partial_t$ form a smooth
frame and commute with each $Z_i$. For any product $D$ of at most $k$
of these fields, $\Delta_H Du=D\Delta_Hu\in L^s_{\rm loc}$.
Folland's local estimate \cite[Theorem~6.1]{Folland} gives
$Z_i Du,Z_i Z_j Du\in L^s_{\rm loc}$. It applies since $\Delta_H$
is homogeneous of degree $2<d_H$ and the bracket relation
$[X_1,Y_1]=-4\partial_t$ ensures that $\Delta_H$ and its formal adjoint
are hypoelliptic. The same relation gives $\partial_t Du\in L^s_{\rm loc}$.
Since the Euclidean first derivatives of $Du$ are smooth linear combinations
of $Z_i Du$ and $\partial_t Du$, the assertion follows.

Since $\Delta_HQ=Q-Q^p\in L^\infty$, taking $s>2n+1$ gives a continuous
representative of $Q$ by Sobolev embedding.
In the equation $\Delta_HQ=(1-Q^{p-1})Q$, the coefficient $1-Q^{p-1}$
is bounded and thus belongs to $L^a_{\rm loc}$ for every $a>d_H/2$.
On a sufficiently small Carnot--Carath\'eodory ball $D$ about the identity,
the Harnack inequality of Capogna, Danielli and Garofalo
\cite[Theorem~3.1]{CDG} gives $\sup_{g\circ D}Q\le C\inf_{g\circ D}Q$,
with the same $C$ for every $g$ by left invariance and the uniform
bound on the coefficient. Thus the zero set of $Q$ is open as well as
closed. Since $\HH^n$ is connected and $Q\not\equiv0$, we have $Q>0$.
The same inequality gives
\[
 Q(g)\le C|D|^{-1/2}\norm Q_{L^2(g\circ D)} .
\]
As $\rho_H(g)\to\infty$, the translates $g\circ D$ eventually lie outside
any fixed compact set. Since $Q\in L^2$, this proves uniform decay.
On each compact set $Q$ is bounded away from zero. We may therefore
apply the chain rule to $Q-Q^p$ and use H\"older's inequality for products
of derivatives. Iterating the local estimate gives $Q\in W^{k,s}_{\rm loc}$
for all $k$ and $1<s<\infty$, hence $Q\in C^\infty$.
For $\Delta_Hu=(1-pQ^{p-1})u$, the coefficient is now smooth,
so the same argument with $s=2$ gives $u\in C^\infty$.
\end{proof}

\begin{lemma}\label{r1:weighted}
For a solution $Q$ as in Lemma~\ref{r1:regularity}, put $w=(1+\rho_H^4)^{1/2}$.
Then $w^aQ\in L^2\cap L^\infty$ for every $a>0$, and
$w|\nabla_HQ|$, $wZ_iZ_jQ$ and $w\partial_t Q$ belong to $L^2$.
Moreover, $|DQ|\le C_DQ$ for every product $D$ of at most four of the
fields $Z_i$ and $\partial_t$. The constant $C_D$ may depend on $Q,n,p$.
\end{lemma}

\begin{proof}
Since $|\nabla_H\rho_H^4|=4|z|\rho_H^2$ and $|z|\le\sqrt w$, we have
$|\nabla_H w|\le2\sqrt w$.

Fix $a>0$ and set $\eta_L=w^a/(1+w^a/L)$ for $L\ge1$.
Since $\eta_L\le L$ and $|\nabla_H\eta_L|\le2a\eta_L/\sqrt w$,
testing the equation with $\eta_L^2Q\in\cH$ gives
\[
 \norm{\eta_L Q}_{\cH}^2
 =\int|\nabla_H\eta_L|^2Q^2+\int Q^{p-1}(\eta_LQ)^2 .
\]
By uniform decay, $4a^2/w+Q^{p-1}\le1/2$ outside a compact set.
The contribution of this region is at most $\tfrac12\norm{\eta_LQ}_2^2$,
while that of the compact set is bounded independently of $L$.
Absorbing the first term into the left-hand side and using the product
rule, we obtain uniform bounds for $\norm{\eta_LQ}_{\cH}$ and
$\norm{\eta_L\nabla_H Q}_2$. Monotone convergence gives
$w^aQ,w^a|\nabla_HQ|\in L^2$. For $h\in g\circ D$, with $D$ as in
the proof of Lemma~\ref{r1:regularity}, the triangle inequality for $\rho_H$
gives $w(g)\le C_D w(h)$. The bound $Q(g)\le C|D|^{-1/2}\norm Q_{L^2(g\circ D)}$
then yields $w(g)^a Q(g)\le C_{a,D}\norm{w^aQ}_2$.

To estimate the derivatives, set $Q_g(h)=Q(g\circ h)$.
The Harnack inequality in the proof of Lemma~\ref{r1:regularity} holds
for $Q_g$ with a constant independent of $g$. By equivalence of the two
distances, $\overline{B(0,2)}$ lies in a fixed Carnot--Carath\'eodory ball.
Applying the inequality along finite chains of overlapping balls gives
$C^{-1}Q(g)\le Q_g(h)\le CQ(g)$ on $B(0,2)$.

Put $u=Q_g/Q(g)$ and $\lambda=Q(g)^{p-1}$.
Then $\Delta_Hu=u-\lambda u^p$. On $[C^{-1},C]$, the derivatives of
$a\mapsto a-\lambda a^p$ of each fixed order are uniformly bounded for
$0\le\lambda\le\|Q\|_\infty^{p-1}$.
For Euclidean balls $E'\Subset E\Subset B(0,2)$, $a=2n+2$ and
each integer $k\ge0$, the argument in Lemma~\ref{r1:regularity} gives
\[
 \|v\|_{W^{k+1,a}(E')}\le C_{k,E,E'}
 \bigl(\|v\|_{L^a(E)}+\|\Delta_Hv\|_{W^{k,a}(E)}\bigr).
\]
Indeed, the space with the norm on the right is complete by distributional
convergence. Iterating the local regularity result shows that restriction
to $E'$ maps this space into $W^{k+1,a}(E')$. The estimate follows from
the closed graph theorem.

Starting with the uniform bound on $u$, we apply the estimate on
successively smaller balls about the identity. For $k\ge1$, Sobolev
embedding bounds the derivatives of $u$ through order $k-1$ in $L^\infty$
since $a>2n+1$. The chain rule then bounds $\|u-\lambda u^p\|_{W^{k,a}}$
in terms of $\|u\|_{W^{k,a}}$. Iteration gives a uniform $W^{5,a}$ bound
and hence bounds for all derivatives of $u$ through order four at the origin.
By left invariance, $|(DQ)(g)|=Q(g)|(Du)(0)|\le C_DQ(g)$ for each $D$
in the statement. Since $wQ\in L^2$, the remaining weighted estimates follow.
\end{proof}

\begin{lemma}\label{r1:generators}
Left translations and unitary rotations act continuously by isometries on
$\cH$, preserve the weak equation and map ground states to ground states.
For any $Q$ as in Lemma~\ref{r1:regularity}, $g_0=(z_0,t_0)\in\HH^n$ and
$A\in\mathfrak u(n)$, the orbits $s\mapsto Q\circ\tau_{(sz_0,st_0)}$ and
$s\mapsto Q\circ\rho_{e^{sA}}$ are $C^1$ in $\cH$.
Their derivatives at $s=0$ belong to $\Ker_{\cH}L_Q$.
\end{lemma}

\begin{proof}
Each $\tau_{g_0}$ preserves the horizontal fields, while $\rho_M$ sends
the horizontal field in direction $v\in\CC^n$ to that in direction $Mv$.
Both maps preserve Haar measure and the horizontal metric.
Thus composition with either map preserves the $\cH$ and $L^q$ norms,
first on $C_c^\infty$ and then by density on $\cH$.
Strong continuity in $g_0$ and $M$ follows by dominated convergence on
$C_c^\infty$ and by density on $\cH$. A change of variables shows that the
weak equation is invariant. Both maps also preserve positivity, the Nehari
constraint and the energy $I$.

Writing $z_0=x_0+iy_0$ and differentiating along the translation orbit,
we obtain
\[
 \frac{d}{ds}\bigl(Q\circ\tau_{(sz_0,st_0)}\bigr)\Bigr|_{s=0}
 =\sum_{j=1}^n\bigl(x_{0,j}\bar{X}_j Q+y_{0,j}\bar{Y}_j Q\bigr)+t_0\partial_t Q .
\]
For rotations the corresponding derivative is $(Az)\cdot\nabla_z Q$
in real coordinates. Denote either derivative by $W$.
Both $W$ and its first horizontal derivatives are sums of left-invariant
derivatives of $Q$ with polynomial coefficients. Thus $W\in\cH$ by
Lemma~\ref{r1:weighted}. Differentiating the equation for the translated
or rotated solution gives $L_QW=0$ pointwise and hence weakly by density.

For either one-parameter group $S_s$, the fundamental theorem of calculus gives
$Q\circ S_s-Q=\int_0^s W\circ S_\sigma\dd\sigma$ pointwise.
Since $\sigma\mapsto W\circ S_\sigma$ is continuous in $\cH$, the integral
also exists in $\cH$. Testing against compactly supported smooth functions
shows that the two integrals agree. Thus $s\mapsto Q\circ S_s$ is $C^1$
in $\cH$ with derivative $W\circ S_s$.
\end{proof}

\medskip\noindent\textit{Stability on the sphere and Gaussian approximation.}\par\nopagebreak[4]
We prove the local stability estimate used in Appendix~\ref{sp:threshold-appendix}
to determine the constant $\beta$ in Theorem~\ref{sp:critical}.
Recall that $d_H(m)=2m+2$ and $s=2d_H(m)/(d_H(m)-2)$. Set
$a=m^2/4$, $\Delta(u)=\mathcal E_m(u)-a\norm u_s^2$ and
$d(u)=\inf_{v\in\mathcal M_m}\mathcal E_m(u-v)^{1/2}$.
For $m\ge2$, let $r\in\mathcal F_m$ satisfy $r\ge-1$ and be orthogonal
to constants and first harmonics. If $\norm r_s$ is sufficiently small,
Chen, Lu, Tang and Wang \cite[Lemma~3.1]{CLTW} prove that
$\Delta(1+r)\ge c\,\mathcal E_m(r)/m$ with $c>0$ independent of $m$.
We give an explicit smallness condition in terms of $d(u)^2/\mathcal E_m(u)$.

\begin{lemma}\label{r3:critical-local}
Let $m\ge2$ and let $L_0,B,\beta$ be as in Appendix~\ref{sp:threshold-appendix}.
Set $\tau_0=16\beta$ and $\tau=\tau_0/(1+\tau_0)$. If
$0\le u\in\mathcal F_m$ and $d(u)^2\le\tau\mathcal E_m(u)$, then
$\Delta(u)\ge d(u)^2/(8m)$.
\end{lemma}
\begin{proof}
The positive optimizers with unit $L^s$ norm are
$h_\eta=(1-|\eta|^2)^{m/2}|1-\eta\cdot\bar\xi|^{-m}$, $|\eta|<1$,
and satisfy $\mathcal E_m(h_\eta)=a$. By conformal covariance,
the transformations taking $1$ to $h_\eta$ preserve $\mathcal E_m$,
the $L^s$ norm and $\mathcal M_m$ \cite{JL,FL}.

We may assume $u\ne0$. Minimizing first over scalar multiples of $h_\eta$,
we reduce the problem of finding a nearest optimizer to maximizing
$\langle u,h_\eta\rangle_{\mathcal E_m}
=a\int u h_\eta^{s-1}\dd\sigma_m>0$, where the equality follows from
the Euler--Lagrange equation for $h_\eta$. This integral is continuous
for $|\eta|<1$ and tends to zero as $|\eta|\to1$.
Indeed, as $\eta$ approaches a point of the unit sphere, $h_\eta$ tends
uniformly to zero outside any neighborhood of that point. Inside the
neighborhood, H\"older's inequality bounds the integral by the local
$L^s$ norm of $u$ since $\norm{h_\eta}_s=1$. Thus a nearest optimizer exists.
By conformal invariance and rescaling we may assume it is $1$.

Put $r=u-1$ and integrate with respect to $\sigma_m$ unless otherwise stated.
Varying the scalar factor and $\eta$ at the minimum gives
$\int r=0$ and $\int r\,\xi_i=0$ for every real coordinate function.
Indeed, the constants and real linear functions span the tangent space
at $1$ and are eigenfunctions of the spherical operator.
Thus $d(u)^2=\mathcal E_m(r)$ and $\mathcal E_m(u)=a+\mathcal E_m(r)$.
The hypothesis gives $\mathcal E_m(r)\le a\tau_0$, so the sharp
Sobolev inequality yields $\norm r_s^2\le\tau_0$.

Write $\theta=s-2$, $c=1/64$ and $C=L_0/16$. Split the perturbation as
\[
 r_1=\min(r,c),\qquad r_2=\min((r-c)_+,\,2-c),\qquad r_3=(r-2)_+ .
\]
Following Dolbeault, Esteban, Figalli, Frank and Loss
\cite[Corollary~2.12]{DEFFL}, we estimate the three terms separately.
With the above choice of $C$, we claim that for $r\ge-1$ and $2<s\le3$,
\[
 \begin{aligned}
 (1+r)^s-1-sr
 &\le \bigl[\tfrac12s(s-1)+\theta/16\bigr]r_1^2
       +\bigl[\tfrac12s(s-1)+C\theta\bigr]r_2^2\\
 &\quad+2r_1r_2+2(r_1+r_2)r_3+(1+\theta/8)r_3^s .
 \end{aligned}
\]
To prove the claim, set $D_s(r)=(1+r)^s-1-sr$.
For $-1\le r\le0$ we have $D_s''\le s(s-1)$.
For $0\le r\le c$ the cubic Taylor remainder is at most $\theta r^3$,
since $D_s'''\le6\theta$. For $c\le r\le2$, write $r=c+x$.
Differentiating with respect to $s$ and using $\log(1+c)\le c$ and
$15+18\log 3<40$, we obtain $D_s'(c)\le2c+6\theta c$ and
$D_s''(t)\le2+40\theta$ for $0\le t\le2$. Taylor's formula at $c$ and
$6cx\le3c^3+3x^2/c$ bound the coefficients of the additional terms
$\theta c^2$ and $\theta x^2$ by $4c=1/16$ and $20+3/c<C$, respectively.
For $r=2+x$, $x\ge0$, it suffices to show that
$D_s(2+x)-4-4x-x^s\le\theta(C+x^s/8)$. The left-hand side vanishes
at $s=2$. Its derivative with respect to the exponent at $v\in[2,s]$ is
$(x+3)^v\log(x+3)-x^v\log x-(x+2)$.
For $x\le2400^2$ this is at most $2^{92}+1<C$. For $x\ge2400^2$ the
mean value theorem, $\log(x+3)\le2\sqrt x$ and $(x+3)^{v-1}\le4x^{v-1}$
bound it by $84x^{v-1/2}\le x^s/8$. Integration in $v$ proves the estimate.

We next estimate the projections onto spherical harmonics of low degree.
On harmonics of bidegree $(j,k)$, the eigenvalue of $A_S$ is
$jk+\frac m2(j+k)$. Indeed, $4A_S=-\Delta_S+T^2$, where $T$ is the unit
Hopf derivative, and the two terms have eigenvalues $(j+k)(j+k+2m)$ and
$-(j-k)^2$. Let $P_{<L_0}$ be the orthogonal projection onto harmonics
of total degree $j+k<L_0$. Each real function $Y$ in its range is the
restriction of a polynomial of degree at most $L_0-1$ on $\R^{2m+2}$.
Applying Montanaro's inequality \cite[Corollary~8]{Montanaro} with
exponent $4$ and normalized surface measure gives
\[
 \norm Y_4^2\le 3^{L_0-1}\norm Y_2^2\le B\norm Y_2^2.
\]
For the projection $P_{\le1}$ onto constants and first harmonics, the
same inequality in degree one gives $\norm Y_4\le\sqrt3\,\norm Y_2$
for $Y$ in its range.

Write $A_i=\norm{r_i}_2^2$, $A_{23}=A_2+A_3$ and
$S=\sum_{i<j}\int r_ir_j\ge0$. By the Sobolev chain rule, at almost
every point at most one of the three horizontal gradients is nonzero.
Indeed, we may approximate the positive part by smooth Lipschitz
functions and use the closedness of the horizontal gradient together
with the fact that $\nabla_b r=0$ almost everywhere on each level set of $r$.
Consequently $E_m(r)=\sum_i E_m(r_i)$ and
$\mathcal E_m(r)=\sum_i\mathcal E_m(r_i)+2aS$.
We integrate the truncation estimate and apply $(1+x)^{2/s}\le1+2x/s$
with $x=\norm{1+r}_s^s-1$. In $\Delta(1+r)-(\theta/16)\mathcal E_m(r)$,
the mixed terms contribute $2a\theta(1/s-1/16)S\ge0$.
The remaining terms are bounded below by $I_1+I_2+I_3$, where
\[
 \begin{aligned}
 I_1&=(1-\theta/16)E_m(r_1)-\tfrac98a\theta A_1+a\theta A_{23}/16,\\
 I_2&=(1-\theta/16)E_m(r_2)-(C+\tfrac98)a\theta A_2,\\
 I_3&=(1-\theta/16)\mathcal E_m(r_3)
       -(2/s)a(1+\theta/8)\norm{r_3}_s^s-a\theta A_3/16 .
 \end{aligned}
\]
Here $a\theta A_{23}/16$ has been transferred from the estimates for
$r_2$ and $r_3$ to compensate for the loss of orthogonality of $r_1$.

To estimate $I_1$, set $Y=P_{\le1}r_1=-P_{\le1}(r_2+r_3)$.
Since the eigenvalues above degree one are at least $m$ and $a\theta=m/2$,
we have $2I_1/m\ge 3A_1/4+A_{23}/16-2\norm Y_2^2$.
On $E_c=\{r>c\}$ we have $r_1=c$, so $\sigma_m(E_c)\le A_1/c^2$.
As $r_2+r_3$ vanishes outside $E_c$, H\"older's inequality gives
\[
 \norm Y_2^2=-\int_{E_c}Y(r_2+r_3)
 \le \sigma_m(E_c)^{1/4}\norm Y_4\sqrt{2A_{23}} .
\]
Using $\norm Y_4\le2\norm Y_2$, we obtain
$\norm Y_2^2\le8c^{-1}\sqrt{A_1}\,A_{23}$.
Since $A_{23}\le\norm r_2^2\le\tau_0$ and $16\sqrt{\tau_0}/c\le1/4$,
the arithmetic--geometric mean inequality gives $I_1\ge0$.

For $r_2$, we use $\sigma_m(E_c)\le(\norm r_s/c)^s$ and the $L^4$ bound
on the range of $P_{<L_0}$. As above,
\[
 \norm{P_{<L_0}r_2}_2^2\le B\,\sigma_m(E_c)^{1/2}A_2
 \le B(\sqrt{\tau_0}/c)^{s/2}A_2\le A_2/64.
\]
On the complementary subspace the eigenvalues are at least $mL_0/2$.
Hence $E_m(r_2)\ge mL_0 A_2/4$ and $2I_2/m\ge(15L_0/32-C-9/8)A_2\ge0$.
Finally, since $\norm{r_3}_s\le\sqrt{\tau_0}\le1$, the sharp Sobolev
inequality gives $a\norm{r_3}_s^s\le a\norm{r_3}_s^2\le\mathcal E_m(r_3)$.
It follows that $I_3\ge\theta(3/(4s)-1/8)\mathcal E_m(r_3)\ge0$.
Thus $\Delta(1+r)\ge(\theta/16)\mathcal E_m(r)=d(1+r)^2/(8m)$.
The result follows by homogeneity and conformal invariance.
\end{proof}

To estimate $\norm{g_\eta-1}_2$ in Theorem~\ref{sp:full-profile},
we relate the first two moments of $g_\eta^2\dd\sigma_m$ to $|\eta|$.

\begin{lemma}\label{r3:optimizer-moments}
Let $m\ge8$, $r=|\eta|<1$, and let $g_\eta$ be the positive multiple of
$|1-\eta\cdot\bar\xi|^{-m}$ with unit $L^2(\sigma_m)$ norm.
Let $\ell_\eta$ denote the real coordinate along $\eta/r$ if $r>0$
and along any unit vector if $r=0$. Then
\begin{equation}\label{r3:optimizer-three}
 \int\ell_\eta g_\eta^2\dd\sigma_m\ge r/2,\qquad
 \int\ell_\eta^2g_\eta^2\dd\sigma_m\le2r^2+32/m,\qquad
 \norm{g_\eta-1}_2^2\le\frac{mr^2}{1-r^2}.
\end{equation}
\end{lemma}
\begin{proof}
After a unitary rotation we may take $\eta=re_1$. Set
\[
 \xi_1=(r+v_1)/(1+rv_1),\qquad
 \xi_\perp=\sqrt{1-r^2}\,v_\perp/(1+rv_1).
\]
The surface Jacobian is $(1-r^2)^{m+1}|1+rv_1|^{-2m-2}$, so in these
coordinates $g_\eta^2\dd\sigma_m=P_r^{-1}|1+rv_1|^{-2}\dd\sigma_m(v)$.
For $u=|v_1|^2$, write $I(a)=\int a(u)\dd\sigma_m=m\int_0^1a(u)(1-u)^{m-1}\dd u$.
Expanding in geometric series and integrating in the angular variable gives
$P_r=I((1-r^2u)^{-1})\in[1,m/(m-1)]$ and
\[
 \int \xi_1g_\eta^2\dd\sigma_m
 =r-\frac{r(1-r^2)}{P_r}I\Bigl(\frac{u}{(1-r^2u)^2}\Bigr),\qquad
 \int |\xi_1-r|^2g_\eta^2\dd\sigma_m
 =\frac{(1-r^2)^2}{P_r}I\Bigl(\frac{u(1+r^2u)}{(1-r^2u)^3}\Bigr).
\]
Replacing $r$ by $1$ in the two integrals involving $I$ bounds them
by $m/[(m-1)(m-2)]\le4/m$ and $m(m+1)/[(m-1)(m-2)(m-3)]\le16/m$,
respectively. Taking real parts gives the first inequality in
\eqref{r3:optimizer-three}. The second follows from $|\xi_1|^2\le2r^2+2|\xi_1-r|^2$.
For the optimizer $h_\eta$ of unit $L^s$ norm, we have
$\mathcal E_m(h_\eta)=m^2/4$ and $\norm{h_\eta}_2^2=(1-r^2)P_r$ by
the same change of variables. Thus $E_m(g_\eta)\le m^2 r^2/[4(1-r^2)]$.
Since $0\le\bar g_\eta=\int g_\eta\dd\sigma_m\le1$ and the first positive
eigenvalue of $A_S$ is $m/2$, we obtain
$\norm{g_\eta-1}_2^2=2(1-\bar g_\eta)\le2\norm{g_\eta-\bar g_\eta}_2^2\le4E_m(g_\eta)/m$.
\end{proof}

We next prove the stability estimate for the Gaussian logarithmic
Sobolev inequality used in Proposition~\ref{sp:gaussian}.

\begin{lemma}\label{r3:gaussian-transfer}
Let $\mathrm d\Gamma=\pi^{-1}e^{-|Y|^2}\dd Y$ on $\R^2$.
Suppose $H\in H^1(\Gamma)$ is nonnegative, $\int H^2\dd\Gamma=1$
and $|Y|^2H^2,H^2|\log H^2|\in L^1(\Gamma)$. Write
$\mu=\int YH^2\dd\Gamma$ and $K=\max(1,\int |Y|^2H^2\dd\Gamma)$. Then
\[
 \mathscr D:=\int|\nabla H|^2\dd\Gamma-\Ent_\Gamma(H^2)\ge0,\qquad
 \norm{H-1}_{L^2(\Gamma)}^2\le |\mu|^2+32K\mathscr D/\beta .
\]
\end{lemma}
\begin{proof}
For $a\in\R^2$, set $e_a(Y)=e^{a\cdot Y-|a|^2/2}$.
The stability estimate in \cite[Proposition~4.3]{DEFFL} is stated for
the measure $e^{-\pi|x|^2}\dd x$. Applying it to $H(\sqrt\pi\,x)$
and dividing by $\pi$, we obtain
\[
 \mathscr D\ge\frac{\beta_*}{2}\inf_{a\in\R^2,\,c\in\R}\norm{H-ce_a}_{L^2(\Gamma)}^2,
\]
where $\beta_*=\liminf_{d\to\infty}d C_d^+$ as in \cite[(48)--(49)]{DEFFL}.
For nonnegative functions on $\R^d$, $C_d^+$ is the largest constant
for which the Sobolev deficit is bounded below by $C_d^+$ times the
squared $\dot H^1$ distance to the optimizers.

We verify that $\beta_*/2\ge\beta$ for the choice of $\beta$ in
Appendix~\ref{sp:threshold-appendix}. Following \cite[Section~3.3]{DEFFL},
we work on the round sphere $S^d$, $d\ge6$, with normalized surface measure
and energy $\mathcal E(u)=\norm{\nabla_Su}_2^2+a_d\norm u_2^2$,
where $a_d=d(d-2)/4$. Let $u\ge0$ be nonzero and suppose a nearest optimizer
$v$ satisfies $\mathcal E(u-v)\le\tau\mathcal E(u)$ with
$\tau=16\beta/(1+16\beta)$. By conformal invariance and rescaling we
may assume $v=1$. As in Lemma~\ref{r3:critical-local}, $r=u-1$ is
orthogonal to constants and first harmonics, with
$\norm r_s^2\le\mathcal E(r)/a_d\le16\beta$ for $s=2d/(d-2)$.
The truncation argument applies with $\theta=s-2$ since $a_d\theta=d$,
the eigenvalue in degree $k$ satisfies $k(k+d-1)\ge k a_d\theta$,
and both $L^4$ estimates hold on the round sphere. Thus
\[
 \mathcal E(u)-a_d\norm u_s^2\ge\frac{\theta}{16}\mathcal E(r)
 =\frac{\mathcal E(r)}{4(d-2)} .
\]
Stereographic projection preserves the ratio of the deficit to the
squared energy distance. For $\mathcal E(u-v)\ge\tau\mathcal E(u)$,
\cite[Theorem~3.1]{DEFFL} gives a lower bound for this ratio of
$\tau$ times its infimum over $0<\mathcal E(u-v)\le\tau\mathcal E(u)$,
since $0<\tau<1/2$.
Hence $C_d^+\ge\tau/[4(d-2)]$ and $\beta_*/2\ge\tau/8\ge\beta$.

It remains to bound the distance from $H$ to $1$. For fixed $a$, the
orthogonal projection of $H$ onto the span of $e_a$ in $L^2(\Gamma)$ is
$te_a$, where $t=\int He_a\dd\Gamma\in[0,1]$.
Thus $d_a^2:=\norm{H-te_a}_2^2=1-t^2$ and $\norm{H-e_a}_2^2=2(1-t)\le2d_a^2$.
Since $e_a^2\dd\Gamma$ has barycenter $a$ and
$\int|Y-a|^2e_a^2\dd\Gamma=1$, Cauchy--Schwarz gives
\[
 |\mu-ta|=\Bigl|\int \bigl[YH+(Y-a)e_a\bigr](H-e_a)\dd\Gamma\Bigr|
 \le(\sqrt K+1)\sqrt2\,d_a .
\]
Since $1-t\le d_a$ and $\norm{e_a-1}_2^2=2(1-e^{-|a|^2/4})\le|a|^2/2$,
the triangle inequality gives
\[
 \norm{H-1}_2\le d_a+t\norm{e_a-1}_2+1-t
 \le |\mu|/\sqrt2+4\sqrt K\,d_a .
\]
Squaring and using $\inf_a d_a^2\le\mathscr D/\beta$, we obtain
$\norm{H-1}_2^2\le|\mu|^2+32K\mathscr D/\beta$, which proves the claim.
\end{proof}

\medskip\noindent\textit{The quotient and its error terms.}\par\nopagebreak[4]
We estimate the moments of $F$ and $V$ needed in Lemma~\ref{app:expansion}.
Unless otherwise stated, $n\ge2^{24}$ and $0<\kappa\le3/4$.
For $\Phi$ equal to $F$ or $V$, write $P=P(\Phi)$, $N_q=N_q(\Phi)$,
$D=D(\Phi)$, $\ell=\log\Phi$, $\phi=\log w_{\mathcal C}$ and
\[
 \dd\rho=\Phi^2\dd\sigma_n,\qquad \dd\nu_2=w_{\mathcal C}\dd\rho/P,\qquad
 \dd\nu_q=w_{\mathcal C}^{\gamma}\Phi^\alpha\dd\rho/N_q.
\]
All measures here are on $S^{2n+1}$. We write $\av{\mu}{h}=\int h\dd\mu$
and, for $\dd\eta=u\dd\sigma_n$, $\dd\tau=v\dd\sigma_n$,
$H(\eta,\tau)=\norm{\sqrt u-\sqrt v}_{L^2(\sigma_n)}$.
Set $x=\operatorname{Re}\zeta$, $r=|\zeta|^2$, $A=1-r$ and $\Gamma_S(u)=|\nabla_bu|^2/4$.

We first justify the use of singular test functions in the equation for
$F$ and in \eqref{r3:index-test}. By Lemma~\ref{r1:weighted}, $Q$ decays
faster than any inverse power of the Korányi norm. A fixed translation
and dilation preserve this decay. The formula for the Cayley transform
then gives $F=O(|1+\zeta|^k)$ near the pole for every $k>0$. In particular,
$F$ is bounded on the sphere. The constants here may depend on $Q$.

We use bounded truncations and, for test functions involving $\phi$,
introduce a cutoff that vanishes on $|1+\zeta|<\varepsilon$. Where the cutoff
varies, its derivatives and those of the weights through order two are
bounded by a fixed power of $\varepsilon^{-1}$. Testing the equation with
$Fg$, where $g\ge0$ includes the cutoff, and integrating by parts, we obtain
$\int g\Gamma_S(F)+\tfrac12\int F^2 A_S g$ for the gradient term.
The first integral is nonnegative. In the second, the decay of $F^2$
at the pole implies that the terms involving derivatives of the cutoff
tend to zero. The same argument applies to \eqref{r3:index-test}.

For $\Phi=F$, put $C_*=\int F^{2d_H/(d_H-2)}\dd\sigma_n$.
With $a_F$ and $b_\lambda$ as in Proposition~\ref{sp:balance},
set
\[
 r_n=\frac{(1+D/n)(1+\kappa/n)}{1+1/n},\qquad \beta_0=\frac{\gamma}{1+\kappa/n}.
\]
Using $D\le\gamma/(1+\kappa/n)$ from Proposition~\ref{sp:balance},
\eqref{r3:index-size} and the mass ratio in Proposition~\ref{sp:physical-moments}, we obtain
\begin{equation}\label{r3:q-normal}
 \begin{gathered}
 0\le D\le1,\qquad a_F N_q=\frac{n^2}{4\kappa}r_n,
 \qquad b_\lambda P=\beta_0\frac{n^2}{4\kappa}r_n,\\
 \frac n{n+1}\le r_n\le1,\qquad \beta_0\ge\frac18,
 \qquad \alpha a_F N_q\ge\frac n4,
 \qquad b_\lambda P\ge\frac{n^2}{64\kappa}.
 \end{gathered}
\end{equation}
To estimate the weight near the boundary of the disk, we use the following
Hardy inequality on the sphere. For $n>2$ and any unit vector $e\in\CC^{n+1}$,
let $A_e=1-|\langle\xi,e\rangle|^2$. Then
\begin{equation}\label{r3:spherical-hardy}
 (n-2)\int\frac{1-A_e}{A_e}|u|^2\dd\sigma_n
 \le \frac4n E_n(u)+2\norm u_2^2 \qquad(u\in\mathcal F_n).
\end{equation}
By unitary invariance we may take $\langle\xi,e\rangle=\zeta$, so $A_e=A$.
For functions of $\zeta$, $4A_S=-A\Delta_\zeta+2n\zeta\cdot\nabla_\zeta$.
Hence $w=A^{-n/2}$ satisfies $(A_S+n^2/4)w=n(n-2)w/(4A)$.
For smooth $u$ supported away from $A=0$, testing this equation with
$u^2/w$ gives \eqref{r3:spherical-hardy} with the nonnegative remainder
$(4/n)\int w^2\Gamma_S(u/w)\dd\sigma_n$ on the left.
For general $u$, truncate at $\pm M$ and cut off on $\sqrt A<s$.
Since $\sqrt A$ is $1$-Lipschitz and $\sigma_n(\{A\le4s^2\})=(4s^2)^n$,
the cutoff contributes $O(M^2s^{2n-2})$ to the squared gradient norm.
After smooth approximation away from $A=0$, let $s\to0$ and then $M\to\infty$.
Convergence in the form norm and Fatou's lemma give the desired inequality.

\begin{lemma}\label{app:moments}
Take $\Phi=F$, where $F$ is balanced as in Proposition~\ref{sp:balance}.
If $n\ge2^{13}$ and $0<\kappa<1$, then
\[
 \av{\rho}{r}\le4/n,\quad |\av{\rho}{\zeta}|\le64/n,\quad
 \av{\rho}{r/A}\le3/(n-2),\quad |P-1|\le512/n.
\]
Moreover,
\begin{equation}\label{r3:q-PN}
 P,N_q\in[1/2,2],\qquad
 |P-1|,|N_q-1|\le2^{11}/n,
 \qquad |\log P|,|\log N_q|\le2^{12}/n.
\end{equation}
\end{lemma}
\begin{proof}
We do not use the lower bounds on $\beta_0$ and $b_\lambda P$ in \eqref{r3:q-normal}.
Applying \eqref{r3:spherical-hardy} to $F$ gives
$(n-2)\av{\rho}{r/A}\le D+2\le3$, so $\av{\rho}{r}\le4/n$.
For $h=\operatorname{Re}\zeta$ or $\operatorname{Im}\zeta$, balance gives
$\av{\nu_q}{h}=0$. Since $\alpha a_F N_q=nr_n/2$ by \eqref{r3:index-size},
\eqref{r3:index-test} yields $(nr_n/2)\av{\nu_q}{h^2}\le\av{\rho}{\Gamma_S(h)}$.
Adding the two inequalities and using
$\Gamma_S(\operatorname{Re}\zeta)+\Gamma_S(\operatorname{Im}\zeta)=A/2$,
we obtain $nr_n\av{\nu_q}{r}\le\av{\rho}{A}\le1$, hence $\av{\nu_q}{r}\le2/n$.

To compare the weights, write $\dd\mu=f_c\dd\sigma_n$ with
$f_c=F^{2d_H/(d_H-2)}/C_*$ and $\dd\nu_2=f_2\dd\sigma_n$.
We have $\dd\nu_q=f_2^\gamma f_c^\kappa\dd\sigma_n/\mathcal Z$,
where $\mathcal Z=\int f_2^\gamma f_c^\kappa\dd\sigma_n$.
Since $f_2^\gamma f_c^\kappa\le(\gamma\sqrt{f_2}+\kappa\sqrt{f_c})^2$,
the sharp Sobolev inequality on the sphere and Proposition~\ref{sp:balance} give
\[
 \gamma\kappa H(\nu_2,\mu)^2\le1-\mathcal Z\le-\log \mathcal Z
 =\log G-\kappa\log\frac{(1+D/n)^{d_H/(d_H-2)}}{C_*}
 \le64\gamma\kappa/n.
\]
Thus $H(\nu_2,\mu)\le8/\sqrt n$. The function $f_2^{\gamma/2}f_c^{\kappa/2}$
lies between $\sqrt{f_2}$ and $\sqrt{f_c}$, and normalizing it changes it
by $1-\sqrt{\mathcal Z}\le16/n$ in $L^2$. Hence $H(\nu_q,\nu_2),H(\nu_q,\mu)\le9/\sqrt n$.
Also $1\le C_*\le(1+1/n)^{d_H/(d_H-2)}\le1+1.1/n$ and
$(u-u^{d_H/(d_H-2)})_+\le1/(en)$ for $u\ge0$. Applying this with $u=F^2$
gives $H(\mu,\rho)^2\le\int|f_c-F^2|\dd\sigma_n\le2(C_*-1)+2/(en)\le3/n$.

By the triangle inequality,
$\sqrt{\av{\nu_2}{r}}\le\sqrt{\av{\nu_q}{r}}+H(\nu_q,\nu_2)\le(9+\sqrt2)/\sqrt n$.
Since $\av{\nu_q}{\zeta}=0$, Cauchy--Schwarz gives, for $\eta=\rho$ or $\eta=\nu_2$,
\[
 |\av{\eta}{\zeta}|\le H(\eta,\nu_q)\big(\sqrt{\av{\eta}{r}}+\sqrt{\av{\nu_q}{r}}\big)
 \le\begin{cases} 64/n,&\eta=\rho,\\ 107/n,&\eta=\nu_2.\end{cases}
\]
Thus $|P^{-1}-1|=|\av{\nu_2}{2x+r}|\le323/n$, so
$|P-1|\le512/n$ and $|\log P|\le400/n$.
Since $\log N_q=\gamma\log P+\tfrac{\kappa d_H}{d_H-2}\log(1+D/n)-\log G$,
we get $|\log N_q|\le418/n$, which gives \eqref{r3:q-PN}.
\end{proof}

We now return to $0<\kappa\le3/4$ and $n\ge2^{24}$.
The lower bound for $b_\lambda P$ in \eqref{r3:q-normal} allows us to sharpen the
estimate of $\av{\nu_2}{r}$. Testing the equation for $F$ with $Fr$,
using $A_Sr=(n+1)r-1$ and discarding nonnegative terms, we obtain
\[
 b_\lambda P\av{\nu_2}{r}\le\frac1{2\alpha}+\frac12\le\frac n{2\kappa}.
\]
Since $b_\lambda P\ge n^2/(64\kappa)$, we conclude that
\begin{equation}\label{r3:q-r2}
 \av{\rho}{r}\le6/n,\qquad \av{\nu_q}{r}\le2/n,
 \qquad\av{\nu_2}{r}\le32/n.
\end{equation}

Since $1\le4r$ on $E_{\mathrm{out}}=\{|\zeta|>1/2\}$, we have
$\rho(E_{\mathrm{out}})\le24/n$ and $\nu_q(E_{\mathrm{out}})\le8/n$.
On $|\zeta|\le1/2$, Taylor's formula gives, for every $0\le t\le1$,
\begin{equation}\label{r3:q-weight}
 \begin{gathered}
 |w_{\mathcal C}^t-1|\le16|\zeta|,\qquad
 |w_{\mathcal C}^t-1+2tx|\le80r,\\
 |\phi|\le4|\zeta|,\qquad |\phi+2x|\le4r.
 \end{gathered}
\end{equation}
Indeed, for $w_{\mathcal C}^t$ and $\phi$ the gradients are bounded by
$16$ and $4$, respectively, and the Hessians by $160$ and $8$.

For the fourth moments of $|\zeta|$, take $h=r$ in \eqref{r3:index-test}.
Since $\Gamma_S(r)=Ar$, Lemma~\ref{app:moments} gives
$\av{\rho}{\Gamma_S(r)}\le4/n$. Using $\alpha a_F N_q\ge n/4$, we get
$\int(r-\av{\nu_q}{r})^2\dd\nu_q\le16/n^2$.
Together with $\av{\nu_q}{r}\le2/n$, this gives $\av{\nu_q}{r^2}\le20/n^2$.
Testing with $Fr^2$ and using $A_S(r^2)=2(n+2)r^2-4r$ gives
\[
 \av{\nu_2}{r^2}\le224/n^2+768/n^3\le512/n^2.
\]
Since $w_{\mathcal C}\ge1/4$ and $P\le2$, we have $\rho\le8\nu_2$. Thus
\begin{equation}\label{r3:q-r4}
 \av{\nu_q}{|\zeta|^4}\le20/n^2,\qquad
 \av{\mu}{|\zeta|^4}\le2^{12}/n^2\quad(\mu\in\{\rho,\nu_2,\nu_q\}).
\end{equation}
We next estimate $\phi=\log w_{\mathcal C}$. Setting $s_1=A w_{\mathcal C}$
and applying the product rule, we obtain
\[
 \Gamma_S(\phi)=s_1\le w_{\mathcal C},\qquad
 A_S(\phi^2)=n(s_1-1)\phi-2s_1,
\]
\[
 A_S(\phi^4)=2n(s_1-1)\phi^3-12s_1\phi^2.
\]
Put $m=\av{\nu_q}{\phi}$. Taking $h=\phi$ in \eqref{r3:index-test} and
using $P\le2$, we obtain $\int(\phi-m)^2\dd\nu_q\le8/n$.
On $|\zeta|\le1/2$ the $\nu_q$ mass is at least $1/2$ and
$\phi^2\le16r$ by \eqref{r3:q-weight}. Integrating
$m^2\le2(\phi-m)^2+2\phi^2$ over this disk gives $m^2\le160/n$ since
$16\av{\nu_q}{r}\le32/n$. Thus
$\av{\nu_q}{\phi^2}\le256/n$.

On the whole disk, $|1+\zeta|\ge A/2$ implies $\phi^2\le16/A$. Moreover,
\[
 \int_{E_{\mathrm{out}}}A^{-1}\dd\rho
 \le\rho(E_{\mathrm{out}})+\av{\rho}{A^{-1}-1}\le30/n.
\]
Using $\phi^2\le16r$ on $|\zeta|\le1/2$, we deduce that $\av{\rho}{\phi^2}\le1024/n$.

Testing the equation with $F\phi^2$ and using $(s_1-1)\phi\ge-\phi_+$, we obtain
\[
 b_\lambda P\av{\nu_2}{\phi^2}
 \le a_F N_q\av{\nu_q}{\phi^2}+(n/2)\av{\rho}{\phi_+}+P.
\]
After division by $b_\lambda P$, the three terms on the right are at most
$2048/n$, $1024/n^{3/2}$ and $128/n^2$, respectively.
Thus $\av{\nu_2}{\phi^2}\le4096/n$. Taking $h=\phi^2$ in
\eqref{r3:index-test} and using $\Gamma_S(\phi^2)=4\phi^2s_1$, we obtain
\[
 \int(\phi^2-\av{\nu_q}{\phi^2})^2\dd\nu_q\le2^{17}/n^2,
 \qquad\av{\nu_q}{\phi^4}\le2^{18}/n^2.
\]
Let $M_4=\av{\nu_2}{\phi^4}$. Testing the equation with $F\phi^4$ and
using $(s_1-1)\phi^3\ge-\phi_+^3$ and $\rho\le8\nu_2$, we find
\[
 M_4\le\frac{2^{22}}{n^2}+\frac{512}{n}M_4^{3/4}.
\]
If $M\le a+bM^{3/4}$ and $M>2a$, then $M/2\le bM^{3/4}$.
Thus $M\le\max\{2a,(2b)^4\}$, which here gives $M_4\le2^{23}/n^2$.
Combining these estimates, we obtain
\begin{equation}\label{r3:q-phimom}
 \av{\mu}{\phi^2}\le2^{12}/n,
 \qquad\av{\mu}{\phi^4}\le2^{26}/n^2,
 \qquad\mu\in\{\rho,\nu_2,\nu_q\}.
\end{equation}

Balance gives $\av{\nu_q}{x}=0$, so $\av{\nu_q}{\phi}=\av{\nu_q}{\phi+2x}$.
By \eqref{r3:q-weight}, the integral of $|\phi+2x|$ over $|\zeta|\le1/2$
is at most $8/n$. On $E_{\mathrm{out}}$, Cauchy--Schwarz bounds the integral
of $|\phi|$ by $64/n$, and that of $2|x|$ is at most $16/n$.
Thus $|\av{\nu_q}{\phi}|\le128/n$. For $\rho$ the same argument requires
the additional term $2|\av{\rho}{x}|\le524/n$. We conclude that
\begin{equation}\label{r3:q-means}
 |\av{\rho}{\zeta}|\le262/n,\qquad |\av{\nu_q}{\phi}|\le128/n,\qquad
 |\av{\rho}{\phi}|\le1024/n.
\end{equation}
We next estimate $\ell=\log F$. Since
$\av{\nu_q}{e^{2\gamma\ell/n-\gamma\phi}}=C_*/N_q$ and
$\ell_+\le n(e^{2\gamma\ell/n-\gamma\phi}+\gamma|\phi|)/(2\gamma)$,
we have $\ell_+\in L^1(\nu_q)$. The critical Sobolev exponent is greater
than two, so $\ell_+\in L^1(\rho)$ as well. On $F<1$, both $F^q|\log F|$
and $F^2|\log F|$ are bounded. Since $w_{\mathcal C}^\gamma$ is integrable,
$\ell$ is integrable with respect to both measures.
Integrating $u\log u\ge u-1$ for $u=F^2$ and $u=w_{\mathcal C}^\gamma F^q/N_q$
and applying Jensen's inequality to the exponentials gives
\begin{gather*}
 0\le\av{\rho}{\ell}\le\frac n2\log\av{\rho}{e^{2\ell/n}}
 =\frac n2\log C_*\le1,\qquad
 q\av{\nu_q}{\ell}+\gamma\av{\nu_q}{\phi}-\log N_q\ge0,\\
 \log(C_*/N_q)
 =\log\av{\nu_q}{e^{2\gamma\ell/n-\gamma\phi}}
 \ge\frac{2\gamma}n\av{\nu_q}{\ell}-\gamma\av{\nu_q}{\phi}.
\end{gather*}
Since $\gamma\ge1/4$ in this range, $-2^{12}/n\le\av{\nu_q}{\ell}\le2^{14}$.
Taking $h=\ell$ in \eqref{r3:index-test} and using $F^2\Gamma_S(\ell)=\Gamma_S(F)$ yields
\[
 \int(\ell-\av{\nu_q}{\ell})^2\dd\nu_q\le\frac{E_n(F)}{\alpha a_F N_q}
 =\frac D{2r_n}\le1,
 \qquad\av{\nu_q}{\ell^2}\le2^{29}.
\]
Testing the equation with $F\ell^2$, we bound the gradient term from below
by $-E_n(F)$ since $\ell^2+2\ell\ge-1$. Dropping the nonnegative term
$(n^2/4)\int F^2\ell^2\dd\sigma_n$, we obtain
\[
 b_\lambda P\av{\nu_2}{\ell^2}\le a_F N_q\av{\nu_q}{\ell^2}+E_n(F).
\]
Since $a_F N_q/(b_\lambda P)=1/\beta_0\le8$, we obtain $\av{\nu_2}{\ell^2}\le2^{33}$.
On $F\ge1$, $w_{\mathcal C}^\gamma F^\alpha\ge1/4$ implies $\rho\le8\nu_q$.
On $F<1$ we use $F^2(\log F)^2\le1$.

To justify these tests, truncate $\ell$ at $\pm R$ in \eqref{r3:index-test}.
The averages converge since $\ell\in L^1(\nu_q)$, and
$F^2\Gamma_S(\ell)=\Gamma_S(F)$ controls the gradient term.
In the weak equation, replace $\ell^2$ by $\min(\ell^2,R^2)$.
The sum of this truncation and its derivative with respect to $\ell$
is still bounded below by $-1$ almost everywhere.
Letting $R\to\infty$ and using monotone convergence, we conclude that
\begin{equation}\label{r3:q-log}
 \av{\mu}{(\log F)^2}\le2^{33}\qquad(\mu=\rho,\nu_2,\nu_q).
\end{equation}

For the trial function $V$, which depends only on $\zeta=x+iy$,
integration in $\omega$ reduces $\dd\sigma_n$ to
$\dd m_n=(n/\pi)A^{n-1}\dd x\dd y$ on the unit disk.
Equivalently, $\dd m_n=\varrho_n\dd X$ for $X=\sqrt n\,(x,y)$. Put $a=b-1$.
Radial integration against $n(1-r)^{n-1}\dd r$ gives
\begin{equation}\label{r3:q-disk-moments}
 \av{m_n}{|\zeta|^{2j}A^{-h}}=\frac{n\,j!}{(n-h)(n-h+1)\cdots(n-h+j)}\qquad(0\le h<n).
\end{equation}
We retain the notation $\rho_V$, $\nu_2$ and $\nu_q$ for the measures
on the disk obtained by replacing $\dd\sigma_n$ with $\dd m_n$.
Since $|1+\zeta|\ge1-|\zeta|\ge A/2$, we have $w_{\mathcal C}\le4A^{-2}$
and $-\log4\le\phi\le2\log(2/A)\le 2/A$.
For $|\zeta|\le1/2$ we use \eqref{r3:q-weight}.
On $E_{\mathrm{out}}$, $4|\zeta|^2\ge1$, and maximizing $(\log s)^{2j}/s$
over $s\ge1$ gives $\phi^2\le5A^{-1}$ and $\phi^4\le2^8A^{-1}$.

Since $e^{-aX_1^2}\le1$ and Jensen's inequality gives
$K^{-2}\ge e^{-a\av{m_n}{X_1^2}}=e^{-an/(2n+2)}$, we have $1\le K^2\le e^{1/2}$.
Thus $\dd\rho_V=V^2\dd m_n\le2\dd m_n$. In particular,
$D(V)=a^2\av{\rho_V}{AX_1^2}\le1$ and
$\av{\rho_V}{|\zeta|^4}\le2\av{m_n}{|\zeta|^4}\le2^{12}/n^2$.

By symmetry in $X_1$, $\av{\rho_V}{x}=0$.
For $0\le t\le1$, \eqref{r3:q-weight} gives $|w_{\mathcal C}^t-1+2tx|\le80r$
on $|\zeta|\le1/2$. On $E_{\mathrm{out}}$ we have
$|w_{\mathcal C}^t-1+2tx|\le8A^{-2}\le32|\zeta|^2A^{-2}$.
Hence \eqref{r3:q-disk-moments} yields
\[
 |\av{\rho_V}{w_{\mathcal C}^t}-1|
 =|\av{\rho_V}{w_{\mathcal C}^t-1+2tx}|
 \le160\av{m_n}{r}+64\av{m_n}{rA^{-2}}\le\frac{2^8}n.
\]
Taking $t=1$ gives $|P-1|\le2^8/n$. To estimate $N_q$, we use
$|V^\alpha-1|\le\alpha(1+n|\zeta|^2/2)$.
Indeed, $V^\alpha-1\le2^{\alpha/2}-1\le\alpha$ for $V\ge1$, whereas
$1-V^\alpha\le\alpha\log(1/V)\le\alpha X_1^2/2$ for $V<1$.
Since $w_{\mathcal C}^\gamma\le1+w_{\mathcal C}$,
\[
 |N_q-\av{\rho_V}{w_{\mathcal C}^\gamma}|\le2\alpha\av{m_n}{(1+w_{\mathcal C})(1+nr)}\le\frac{32}n,
\]
so $|N_q-1|\le2^9/n$. Thus $P,N_q\in[1/2,2]$ and
$|\log P|,|\log N_q|\le2^{10}/n$. By symmetry and \eqref{r3:q-weight},
\[
 |\av{\rho_V}{\phi}|=|\av{\rho_V}{\phi+2x}|\le8\av{m_n}{r}
 +8\int_{E_{\mathrm{out}}}(2A^{-1}+2)r\dd m_n\le\frac{2^6}n.
\]

For $\mu=\rho_V,\nu_2,\nu_q$ we have $\dd\mu\le8(1+w_{\mathcal C})\dd m_n$
since $V^2\le2$, $w_{\mathcal C}^\gamma\le1+w_{\mathcal C}$,
$V^\alpha\le2$ and $P,N_q\ge1/2$. On $|\zeta|\le1/2$,
$(1+w_{\mathcal C})\phi^4\le5\cdot4^4|\zeta|^4$, while on $E_{\mathrm{out}}$,
$(1+w_{\mathcal C})\phi^4\le5A^{-2}\cdot2^8A^{-1}\cdot16|\zeta|^4$.
Using the analogous bounds for $\phi^2$ and \eqref{r3:q-disk-moments}, we obtain
\begin{gather*}
 \av{m_n}{(1+w_{\mathcal C})\phi^4}\le1280\av{m_n}{r^2}+2^{15}\av{m_n}{r^2A^{-3}}\le\frac{2^{17}}{n^2},\\
 \av{m_n}{(1+w_{\mathcal C})\phi^2}\le80\av{m_n}{r}+100\av{m_n}{rA^{-3}}\le\frac{2^8}n.
\end{gather*}
Multiplying by $8$ gives \eqref{r3:q-phimom} for $V$.

Here $\ell=\log K-aX_1^2/2$, so $\ell^2\le1+n^2|\zeta|^4/2$.
Since $(1+w_{\mathcal C})|\zeta|^4\le|\zeta|^4+4|\zeta|^4A^{-2}$,
\[
 \av{\mu}{\ell^2}\le1+4n^2\av{m_n}{r^2+4r^2A^{-2}}\le2^7
 \qquad(\mu\in\{\rho_V,\nu_2,\nu_q\}),
\]
which proves \eqref{r3:q-log} with $F$ replaced by $V$.

To compare $V$ with $G_b$, put $w_\infty=\pi^{-1}e^{-|X|^2}$
and extend $\varrho_n$ by zero outside $\mathbb D_n$. For $s=|X|^2\le n/2$,
expanding $\log(1-s/n)$ gives $-s^2/n\le\log(\varrho_n/w_\infty)\le s/n\le1/2$.
By radial integration, the integral of $(\sqrt{\varrho_n}-\sqrt{w_\infty})^2$
over this disk is at most $e^{1/2}\int_0^\infty(s^2+s^4)e^{-s}\dd s/(2n^2)\le22/n^2$.
The integral of $\varrho_n+w_\infty$ over $s>n/2$ is $2^{-n}+e^{-n/2}\le n^{-2}$.
Since $e^{-aX_1^2}\le1$, Cauchy--Schwarz gives
$|K^{-2}-b^{-1/2}|\le\|\varrho_n-w_\infty\|_1\le2\sqrt{23}/n$.
Both $K^{-2}$ and $b^{-1/2}$ lie in $[1/2,1]$, so $|K-b^{1/4}|\le15/n$.
Multiplying by $e^{-aX_1^2/2}$ and using the triangle inequality, we obtain
$\|\sqrt{\varrho_n}V-G_b\|_2\le(K\sqrt{23}+15)/n$.

By \eqref{r3:q-disk-moments} and $V^2\le2$, $\av{\rho_V}{|X|^4}\le4$.
Direct integration gives $\int X_1^2G_b^2\dd X=1/(2b)$ and
$\int X_1^4G_b^2\dd X=3/(4b^2)$. By Cauchy--Schwarz,
$|\av{\rho_V}{X_1^2}-1/(2b)|\le(2+1)\|\sqrt{\varrho_n}V-G_b\|_2\le66/n$.
Substituting $V$ into the definition of $J$, we find
\[
 J(V)=2ab\av{\rho_V}{X_1^2}-\log K^2
       -\frac{a^2}{n}\av{\rho_V}{X_1^2|X|^2}.
\]
Since $1\le K,b^{1/4}$ and $0<a<1$, it follows that
$|J(V)-j|\le(4\cdot66+30+4)/n$ for $j=a-\tfrac12\log b$.
In particular,
\begin{equation}\label{r3:q-trial}
 |K-b^{1/4}|\le15/n,\qquad
 \|\sqrt{\varrho_n}V-G_b\|_{L^2(\dd X)}\le22/n,\qquad
 |J(V)-j|\le2^{15}/n.
\end{equation}

The preceding estimates for $F$ and $V$ give, in both cases,
\[
 |\log P|,\,|\log N_q|\le 2^{12}/n,\quad
 \av{\rho}{\phi}\ge-2^{10}/n,\quad \av{\rho}{r^2}\le 2^{12}/n^2 ,
\]
\[
 \av{\mu}{\phi^2}\le2^{12}/n,\qquad \av{\mu}{\phi^4}\le2^{26}/n^2,\qquad
 \av{\mu}{\ell^2}\le2^{33}\qquad(\mu=\rho,\nu_2,\nu_q).
\]
For $\vartheta=2\ell/n-\phi$ and $0\le t\le\kappa$, set
$K_\Phi(t)=\log\int e^{t\vartheta}\dd\nu_2$ and $\dd\mu_t=e^{t\vartheta-K_\Phi(t)}\dd\nu_2$.
Write $h_\mu^\circ=h-\av{\mu}{h}$.

\begin{lemma}\label{app:expansion}
Under the assumptions of Proposition~\ref{sp:quotient}, both $F$ and $V$ satisfy
\begin{equation}\label{r3:q-path}
 H(\mu_t,\rho)\le2^9 n^{-1/2},\qquad
 \bigl|K_\Phi(\kappa)-\kappa K_\Phi'(0)-\tfrac12\kappa^2\av{\rho}{(\phi_\rho^\circ)^2}\bigr|\le 2^{27}\kappa^2 n^{-3/2},
\end{equation}
and
\begin{equation}\label{r3:q-pure}
 \begin{gathered}
  \bigl|\av{\nu_2}{\phi}-\log P-\tfrac12\av{\rho}{(\phi_\rho^\circ)^2}\bigr|\le2^{25}n^{-3/2},
  \qquad |\av{\nu_2}{\ell}-\av{\rho}{\ell}|\le2^{27}n^{-1/2},\\
  |\av{\rho}{(\phi_\rho^\circ)^2}-4\av{\rho}{(x_\rho^\circ)^2}|\le2^{17}n^{-3/2}.
 \end{gathered}
\end{equation}
\end{lemma}
\begin{proof}
We have $\mu_0=\nu_2$ and $\mu_\kappa=\nu_q$. Differentiating $K_\Phi$ gives
\[
 K_\Phi'(t)=\av{\mu_t}{\vartheta},\qquad K_\Phi''(t)=\av{\mu_t}{\vartheta^2}-\av{\mu_t}{\vartheta}^2
 =\av{\mu_t}{(\vartheta_{\mu_t}^\circ)^2}.
\]
The bound $\vartheta^2e^{t\vartheta}\le \vartheta^2(1+e^{\kappa \vartheta})$ justifies differentiation,
with one-sided derivatives at the endpoints.
Let $M(t)=P e^{K_\Phi(t)}=\av{\rho}{e^{(1-t)\phi+2t\ell/n}}$. Then
$M(t)\ge e^{-1024/n}$ by Jensen's inequality and $M(t)\le P^{1-t/\kappa}N_q^{t/\kappa}$ by H\"older's inequality.
Applying the same inequality to the integrals with factors $\phi^4$ and $\ell^2$, we obtain
\[
 \frac12\le M(t)\le2,\quad |\log M(t)|\le2^{12}/n,
 \quad\av{\mu_t}{\phi^4}\le2^{28}/n^2,
 \quad\av{\mu_t}{\ell^2}\le2^{35}.
\]
Put $L_t=\log(\dd\mu_t/\dd\rho)=(1-t)\phi+(2t/n)\ell-\log M(t)$.
Using $(u+v+w)^2\le3(u^2+v^2+w^2)$, we find
\[
 \av{\rho}{L_t^2}+\av{\mu_t}{L_t^2}
 \le2^{17}/n+2^{40}/n^2\le2^{18}/n.
\]
Since $(e^{s/2}-1)^2\le(1+e^s)s^2/4$, it follows that
$H(\mu_t,\rho)=\norm{e^{L_t/2}-1}_{L^2(\rho)}\le2^9/\sqrt n$.
By Cauchy--Schwarz,
\[
 |\av{\mu_t}{v}-\av{\rho}{v}|
 \le H(\mu_t,\rho)
       \{2(\av{\mu_t}{v^2}+\av{\rho}{v^2})\}^{1/2}.
\]
Taking $v=\phi^2$ and $v=\phi$ and comparing the squares of the means, we obtain
\[
 |\av{\mu_t}{\phi^2}-\av{\rho}{\phi^2}|\le2^{24}/n^{3/2},
 \qquad |\av{\mu_t}{\phi}-\av{\rho}{\phi}|\le2^{17}/n,
\]
\[
 |\av{\mu_t}{(\phi_{\mu_t}^\circ)^2}-\av{\rho}{(\phi_\rho^\circ)^2}|\le2^{26}/n^{3/2}.
\]
The cross term satisfies
$|\av{\mu_t}{\ell_{\mu_t}^\circ\phi_{\mu_t}^\circ}|\le2^{25}/\sqrt n$
by Cauchy--Schwarz. Expanding the square in $K_\Phi''(t)$ and using $\sqrt n\ge2^{12}$ gives
\[
 |K_\Phi''(t)-\av{\rho}{(\phi_\rho^\circ)^2}|
 \le\frac{2^{26}}{n^{3/2}}+\frac{2^{27}}{n^{3/2}}+\frac{2^{37}}{n^2}
 \le\frac{2^{28}}{n^{3/2}}.
\]
Integrating twice gives the second estimate in \eqref{r3:q-path}.
Next put $\Psi(t)=\log\int e^{t\phi}\dd\rho$ for $0\le t\le1$.
Since $e^{t\phi}\le1+e^\phi$, the endpoint bounds give
$\int\phi^4 e^{t\phi-\Psi(t)}\dd\rho\le2^{29}/n^2$.
Differentiating as above gives
$|\Psi'''(t)|=|\int(\phi-\Psi'(t))^3 e^{t\phi-\Psi(t)}\dd\rho|\le2^{25}/n^{3/2}$
by H\"older's inequality. In the identity
$\av{\nu_2}{\phi}-\log P=\Psi'(1)-\Psi(1)=\int_0^1 t\Psi''(t)\dd t$,
replacing $\Psi''(t)$ by $\Psi''(0)=\av{\rho}{(\phi_\rho^\circ)^2}$ gives
the first bound in \eqref{r3:q-pure}. For the second, take $t=0$ and
$v=\ell$ in the comparison of $\mu_t$ and $\rho$.
To prove the third, put $R_\phi=\phi+2x$. On $|\zeta|\le1/2$,
$|R_\phi|\le4r$ by \eqref{r3:q-weight}. On the complement, we use
\eqref{r3:q-phimom} and $\rho(E_{\mathrm{out}})\le16\av{\rho}{r^2}\le2^{16}/n^2$
by \eqref{r3:q-r4}. Thus $\av{\rho}{R_\phi^2}\le2^{23}/n^2$.
Expanding the square of $\phi_\rho^\circ=-2x_\rho^\circ+R_\phi-\av{\rho}{R_\phi}$
and applying Cauchy--Schwarz to the cross term gives the last bound.
\end{proof}

\medskip\noindent\textit{Localization and approximation by a product.}\par\nopagebreak[4]
We estimate the disk term $J_X(f)$ in $J(F)$ and then approximate
$U_{R_n}$ by a product $G_bh_0$. As in Appendix~\ref{sp:threshold-appendix},
assume $0<\kappa\le3/4$ and $n\ge n_1$. We use the notation of
Theorem~\ref{sp:full-profile} and its proof, with measures $\dd X$ on
the plane and $\dd X\,\dd\sigma_{n-1}$ on the product space.
Proposition~\ref{sp:margins} gives
$2^{120}n^{-1/3}\le h_*=2^{120}\beta^{-1}n^{-1/3}\le2^{-2880}$.

For $R_n=n^{1/6}$ let
$\theta=(\pi/2)\min(1,\max(0,|X|/R_n-1))$,
$\chi=\cos\theta$ and $\widehat\chi=\sin\theta$. We first prove the lower bound
\begin{equation}\label{r3:base-localization}
 J_X(f)\ge j+mD_b(\widetilde\varphi_{R_n})-2^{26}n^{-1/3}.
\end{equation}
Differentiating $\chi^2+\widehat\chi^2=1$ gives the localization formula
$D_X(f)=D_X(\chi f)+D_X(\widehat\chi f)-\int A|\nabla\theta|^2\varphi^2\dd X$.
Since $\nabla\theta$ vanishes for $|X|<R_n$ and $|\nabla\theta|\le\pi/(2R_n)$,
the fourth moment bound \eqref{r3:q-r4} gives an error of at most $2^{14}R_n^{-6}$.
Write $v=\chi\varphi$ and $k=(n-1)/n$. Differentiation of $\varrho_n$
and integration by parts in $\R^2$ give
\[
 D_X(\chi f)=\int\bigl[A|\nabla v|^2+(k^2|X|^2/A-2k)v^2\bigr]\dd X.
\]
On $|X|\le2R_n$, $A\ge1-4R_n^2/n\ge1/2$. Since $D_X(f)\le D(F)\le1$,
the localization formula gives $D_X(\chi f)\le2$, whence $\int|\nabla v|^2\le8$.
Replacing $A|\nabla v|^2$ by $|\nabla v|^2$ thus introduces an error of at most $32R_n^2/n$.
For $u=|X|^2/n\le1/2$,
\[
 k^2|X|^2/A+(n-1)\log A
 =(n-1)\bigl[u/(1-u)+\log(1-u)\bigr]-ku/(1-u)\ge-2|X|^2/n .
\]
For the entropy estimate we need the bound
$\int f^2(\log f)^2\varrho_n\dd X\le2^{34}$.
The function $s\mapsto s(\max(0,\log s))^2$ is convex.
Applying Jensen's inequality on each fiber, we bound the contribution
of $\log_+f$ by $\int F^2(\log_+F)^2\dd\sigma_n$.
The negative part contributes at most $e^{-2}$, so the bound follows
from \eqref{r3:q-log}.
Subtracting $\int v^2\log v^2-\int v^2\log\varrho_n$ from
$\Ent_{\varrho_n\dd X}(f^2)$ gives
\[
 -\int\chi^2\log\chi^2\,\varphi^2\dd X+
 \int\widehat\chi^2\varphi^2\log f^2\dd X.
\]
By $-s\log s\le1-s$ and \eqref{r3:q-r4}, the first term is at most
$1-m\le2^{12}R_n^{-4}$. Cauchy--Schwarz bounds the second by $2^{24}R_n^{-2}$.
Since $\varphi^2\ge m\varphi_{R_n}^2$, we also have
$\min_{c\in\R}\int(X_1-c)^2\varphi^2\dd X\ge m\int(X_1-\mu_1)^2\varphi_{R_n}^2\dd X$.
Substitution of $v=\sqrt m\,\varphi_{R_n}$ and $\log\varrho_n=(n-1)\log A-\log\pi$
therefore yields
\[
 J_X(f)\ge mD_b(\widetilde\varphi_{R_n})+mj-m\log m
 -2^{14}R_n^{-6}-2^{12}R_n^{-4}-2^{24}R_n^{-2}-(32R_n^2+12)/n .
\]
Here $D_b(\widetilde\varphi_{R_n})=D_b(\varphi_{R_n})-2\gamma\mu_1^2$ by translation.
Since $0<j<1$, $mj\ge j-(1-m)$ and $-m\log m\ge0$.
The sum of the errors is at most $2^{26}n^{-1/3}$, proving
\eqref{r3:base-localization}.

We estimate the relative entropy in terms of the $L^1$ distance
between two densities. Let $r\ge0$ and $s>0$ satisfy $\int r=\int s=1$.
Put $T=\int|r-s|$ and assume $K_2=\int r\log^2(r/s)<\infty$,
with the logarithmic integrands taken to be zero where $r=0$. Then
\begin{equation}\label{r3:entropy-transfer}
 0\le\int r\log(r/s)\le T/2+\sqrt{2K_2T}.
\end{equation}
The lower bound follows from $r\log(r/s)\ge r-s$.
For $1<r/s\le e^a$, writing $r=(r-s)+s$ and using $\log x\le x-1$
gives $r\log(r/s)\le(1+a)(r-s)$. For $r/s>e^a$ we have
$r\log(r/s)\le r\log^2(r/s)/a$. Since $\int(r-s)_+=T/2$, taking the infimum of
$(1+a)T/2+K_2/a$ over $a>0$ yields the upper bound.

Using \eqref{app:balanced-small} to bound $D_b(\varphi_{R_n})$ and
\eqref{app:balanced-plane} to estimate $\|\varphi_{R_n}-G_b\|_2$, we prove
\begin{equation}\label{r3:fiber-separation}
 \|U_{R_n}-G_bh_0\|_2^2\le2^{26}h_*^{1/4},
 \qquad h_0=\frac{\int G_bU_{R_n}\,\mathrm dX}{\|\int G_bU_{R_n}\,\mathrm dX\|_{L^2(\sigma_{n-1})}} .
\end{equation}
Set $\mathsf A_b=\nabla_X+(bX_1,X_2)$. Since $\varphi_{R_n}$ has compact
support, integration by parts and the formula for $G_b$ give
\[
 \|\mathsf A_b\varphi_{R_n}\|_2^2
 =D_b(\varphi_{R_n})+\int\varphi_{R_n}^2\log(\varphi_{R_n}^2/G_b^2)\dd X.
\]
By \eqref{app:balanced-small} and $m\ge1/2$, we have $D_b(\varphi_{R_n})\le2^{28}n^{-1/3}$.
For $r=\varphi_{R_n}^2$ and $s=G_b^2$, \eqref{app:balanced-plane} gives
$T\le2\|\varphi_{R_n}-G_b\|_2\le2h_*^{1/2}$. Where $\varphi_{R_n}>0$, we have
\[
 \log(r/s)=\log f^2+\log\chi^2-\log m+(n-1)\log A+bX_1^2+X_2^2-\tfrac12\log b.
\]
Since $-2|X|^2\le(n-1)\log A\le0$, the last four terms together have
absolute value at most $2|X|^2+1/2$. The estimate for $\log f$ above gives
$\int\varphi_{R_n}^2(\log f^2)^2\le2^{37}$, and $x\log^2x\le4e^{-2}$ on
$[0,1]$ gives $\int\varphi_{R_n}^2(\log\chi^2)^2\le2$.
Using also $\int|X|^4\varphi_{R_n}^2\le2^{13}$, we obtain $K_2\le2^{40}$.
Since $D_b(\varphi_{R_n})\le h_*$, \eqref{r3:entropy-transfer} now yields
$\|\mathsf A_b\varphi_{R_n}\|_2^2\le2^{22}h_*^{1/4}$.

Define $\mathsf A_b^c=D_c+(bX_1,X_2)$. Since each $h(X,\cdot)$ has norm
one and $T_\omega$ is skew-symmetric on the fiber,
$\int hD_ch\,\mathrm d\sigma_{n-1}=0$. Hence
\[
 \|\mathsf A_b^c U_{R_n}\|_2^2
 =\|\mathsf A_b\varphi_{R_n}\|_2^2+\int\varphi_{R_n}^2\|D_ch\|_2^2\dd X
 \le2^{22}h_*^{1/4}+4\|\sqrt A\,fD_ch\|_2^2\le2^{23}h_*^{1/4}.
\]
Here we used $A\ge1/2$ on the support of the cutoff,
$\varphi_{R_n}^2\le2\varphi^2$ and \eqref{app:balanced-small}.
Let $L_n=\lceil R_n\rceil$ and let $P_{L_n}$ be the orthogonal projection in
$L^2(\sigma_{n-1})$ onto spherical harmonics of degree at most $L_n$.
It commutes with $T_\omega$, the derivatives in $X$ and multiplication by $X$.
Decomposing a harmonic polynomial of degree $k$ into complex bidegrees
shows that the eigenvalues of $T_\omega$ on this space have modulus at most $k$. Subtracting the squared norm of $T_\omega u$ from
the Dirichlet integral on the sphere and using the eigenvalue $k(k+2n-2)$,
we find $4E_{n-1}(u)\ge2(n-1)(L_n+1)\|(1-P_{L_n})u\|_2^2$.
Since $B_F\le1$, this gives $\|(1-P_{L_n})U_{R_n}\|_2^2\le2/(L_n+1)$.
On the other hand, $\|T_\omega P_{L_n}u\|_2\le L_n\|P_{L_n}u\|_2$. Thus
\[
 \|\mathsf A_b P_{L_n} U_{R_n}\|_2\le\|\mathsf A_b^c U_{R_n}\|_2+4R_n L_n/n .
\]
The change of variables $Y=(\sqrt b\,X_1,X_2)$ gives
$G_b^2\dd X=\pi^{-1}e^{-|Y|^2}\dd Y$ and $|\nabla_Y u|\le|\nabla_X u|$ since $b\ge1$.
Applying the Gaussian Poincar\'e inequality with constant $1/2$ to each
coefficient of $(P_{L_n}U_{R_n})/G_b$ and summing yields
\[
 \big\|P_{L_n}U_{R_n}-G_b\textstyle\int G_bP_{L_n}U_{R_n}\,\mathrm dX\big\|_2^2
 \le\tfrac12\|\mathsf A_bP_{L_n}U_{R_n}\|_2^2 .
\]
Set $k=\int G_bU_{R_n}\dd X$. The orthogonal projection of $U_{R_n}$ onto
the space of products of $G_b$ with functions of $\omega$ is $G_bk$. Adding the preceding
bound to the estimate for $\|(1-P_{L_n})U_{R_n}\|_2^2$, we obtain
$\|U_{R_n}-G_bk\|_2^2\le2^{23}h_*^{1/4}+64n^{-4/3}+2n^{-1/6}\le2^{24}h_*^{1/4}$.
Since $k\ge0$ and $|1-\|k\|_2|\le\|U_{R_n}-G_bk\|_2<1$, we may take
$h_0=k/\|k\|_2$. Then $\|U_{R_n}-G_bh_0\|_2\le2\|U_{R_n}-G_bk\|_2$,
which proves \eqref{r3:fiber-separation}.

To estimate $E_n(F-V)$, we use the bounds on $|J(F)-j|$ in
\eqref{app:balanced-small} and on $\|F-V\|_2$ in \eqref{app:balanced-l2}
to prove
\begin{equation}\label{r3:energy-upgrade}
 |D(F)-D(V)|\le2^{40}h_*^{1/16},\qquad \|A_SV/n\|_2\le2.
\end{equation}
Set $a=b-1$. Since $\log V^2=\log K^2-aX_1^2$,
$|\log V^2|\le1/2+X_1^2$. With $\dd\rho=F^2\dd\sigma_n$ and $\dd\rho_V=V^2\dd\sigma_n$,
we have $\int|X|^4\dd\rho_V\le2e^{1/2}$ by $V^2\le e^{1/2}$ and \eqref{r3:q-disk-moments}.
Applying \eqref{r3:entropy-transfer} with $r=F^2$ and $s=V^2$, we use
$K_2=\int F^2\log^2(F^2/V^2)\dd\sigma_n\le2^{37}$ from \eqref{r3:q-r4}
and \eqref{r3:q-log}, and $T\le2\|F-V\|_2\le2^{30}h_*^{1/8}$ from
\eqref{app:balanced-l2}. Thus $\int F^2\log(F^2/V^2)\dd\sigma_n\le2^{35}h_*^{1/16}$.
The difference $\Ent_{\sigma_n}(F^2)-\Ent_{\sigma_n}(V^2)$ equals this integral
plus $\int(F^2-V^2)\log V^2\dd\sigma_n$.
Cauchy--Schwarz bounds the latter integral in absolute value by
$94\|F-V\|_2$. The same argument gives
$|\av{\rho}{X_1^2}-\av{\rho_V}{X_1^2}|\le66\|F-V\|_2$.
By symmetry $\av{\rho_V}{X_1}=0$, and \eqref{r3:q-means} gives
$|\av{\rho}{X_1}|^2\le2^{18}/n$.
Let $\Phi$ be either $F$ or $V$. Then
$D(\Phi)=J(\Phi)+\Ent_{\sigma_n}(\Phi^2)-2\gamma(\av{\rho_\Phi}{X_1^2}-\av{\rho_\Phi}{X_1}^2)$.
Using $|J(F)-j|\le2^{27}n^{-1/3}$ from \eqref{app:balanced-small}
and $|J(V)-j|\le2^{15}/n$ from \eqref{r3:q-trial}, we obtain the first estimate
in \eqref{r3:energy-upgrade}. For the second, recall that on functions
depending only on $X$, the spherical energy formula gives
$4A_S/n=-\varrho_n^{-1}\operatorname{div}_X(A\varrho_n\nabla_X)
=-A\Delta_X+2X\cdot\nabla_X$. Thus $4|A_SV/n|\le(1+3X_1^2)V$.
The fourth moment bound for $\rho_V$ yields
$\|A_SV/n\|_2^2\le(2+36e^{1/2})/16\le4$.

\medskip\noindent\textit{The linearized equation in balanced coordinates.}\par\nopagebreak[4]
For the Jacobi field estimates in Proposition~\ref{sp:phase-normalization},
assume $0<\kappa\le3/4$ and $n\ge n_2$ as in Appendix~\ref{sp:threshold-appendix}.
In the coordinates of Proposition~\ref{sp:balance}, we integrate in $\omega$
with respect to $\sigma_{n-1}$ and on $S^{2n+1}$ with respect to $\sigma_n$.

To compare $\rho$ with $\nu=\nu_q$, write $\dd\rho=a\dd\nu$, where
$a=N_q(F)w_{\mathcal C}^{-\gamma}F^{-\alpha}$ away from the pole.
Since $\int a\dd\nu=1$,
\[
 \int(a-1)^2\dd\nu=N_q(F)\int w_{\mathcal C}^{-\gamma}F^{2-\alpha}\dd\sigma_n-1 .
\]
Concavity gives $w_{\mathcal C}^{-\gamma}=|1+\zeta|^{2\gamma}
\le1+\gamma(2\operatorname{Re}\zeta+|\zeta|^2)$, and $w_{\mathcal C}^{-\gamma}\le4$.
On $F\ge1$ we have $F^{2-\alpha}\le F^2$. On $F<1$, setting $t=-\log F$
gives $F^{2-\alpha}-F^2\le\alpha t e^{-(2-\alpha)t}\le\alpha/e$.
Since $\av{\rho}{r}\le6/n$ by \eqref{r3:q-r2} and $|\av{\rho}{\zeta}|\le262/n$
by \eqref{r3:q-means}, the integral on the right is at most
$1+2(262/n)+6/n+4\alpha/e\le1+534/n$. Combining this with
$N_q(F)\le1+2^{11}/n$ from \eqref{r3:q-PN}, we obtain $\int(a-1)^2\dd\nu\le2^{12}/n$.
Cauchy--Schwarz now gives, for every $g\in L^2(\nu)$,
\begin{equation}\label{r4:phase-transfer}
 \biggl|\int g\dd\rho-\int g\dd\nu\biggr|\le 2^6 n^{-1/2}\|g\|_{L^2(\nu)}.
\end{equation}

To estimate the energy of $v=\psi/F$, we transform the Jacobi equation
using the same multiplier as for the ground state. With the coefficients
of Proposition~\ref{sp:balance}, this gives
\begin{equation}\label{r4:phase-linear}
 (A_S+n^2/4)\psi+b_\lambda w_{\mathcal C}\psi
    =pa_F w_{\mathcal C}^{\gamma}F^{p-1}\psi .
\end{equation}
This identity holds weakly for all test functions in the form domain
with finite weighted mass. The quotient $v$ is smooth away from the pole
and bounded by Proposition~\ref{sp:fourth}.
To test the equation for $F$ with $Fv^2$, write $v=cv_0$ as in the
proof of Proposition~\ref{sp:phase-normalization}. In group coordinates,
$f=v\circ\mathcal C=c\varphi_*/Q_*$ is bounded. Thus $Q_*f^2\in L^2$ and
$\nabla_H(Q_*f^2)=2cf\nabla_H\varphi_*-f^2\nabla_H Q_*\in L^2$.
It follows that $Fv^2$ belongs to the spherical form domain and has finite weighted mass.
Testing \eqref{r4:phase-linear} with $\psi$ and subtracting the equation
for $F$ tested with $Fv^2$, we use
$|\nabla_b\psi|^2-\nabla_bF\cdot\nabla_b(Fv^2)=F^2|\nabla_bv|^2$
away from the pole. Since $\int v^2\dd\nu=1$, this gives
\begin{equation}\label{r4:phase-form}
 \tfrac14\int F^2|\nabla_bv|^2\dd\sigma_n=\alpha a_F N_q(F)=nr_n/2\le n/2 .
\end{equation}
By the chain rule for Lipschitz functions, the truncation
$Fv_T=\max(-TF,\min(\psi,TF))$ also belongs to the form domain.
Since $\nabla_bv_T=\mathbf1_{\{|v|<T\}}\nabla_bv$ almost everywhere,
the product rule in Proposition~\ref{sp:phase-normalization} applies.

To estimate the higher spherical harmonics, consider a harmonic of
bidegree $(j,k)$ and degree $m=j+k$ on $S^{2n-1}$.
The eigenvalues of the nonnegative Laplacian and $T_\omega$ are
$m(m+2n-2)$ and $i(j-k)$, respectively, since the Hopf flow is
$\omega\mapsto e^{it}\omega$. Subtracting the squared norm of the Hopf
derivative from the Dirichlet integral gives the eigenvalue
$jk+(n-1)m/2\ge(n-1)m/2$ for the form $E_{n-1}$.
Since $A^{-1}\ge1$, the decomposition in Proposition~\ref{sp:conditional}
gives $E_n(G)\ge\int E_{n-1}(G(X,\cdot))\varrho_n\dd X$.
Summing over $m>L$, we obtain
\begin{equation}\label{r4:phase-tail}
 \|(1-P_L)G\|_{L^2(\sigma_n)}^2\le\frac{2E_n(G)}{(n-1)(L+1)} .
\end{equation}
Approximation in the form norm and the $L^2$ continuity of $P_L$
extend this estimate from smooth functions to the whole form domain.

\medskip\noindent\textit{Testing the linearized equation.}\par\nopagebreak[4]
To construct the test function in Proposition~\ref{sp:two-projections},
we first estimate the inverse of the model operator $H$ on the
orthogonal complement of its kernel $Z$ in Proposition~\ref{sp:full-model}.
For $z\in Z^\perp$ and $\Phi=H^{-1}_{Z^\perp}z$ we claim that
\begin{equation}\label{r4:phase-inverse}
 \|\nabla_X\Phi\|_2\le14\|z\|_2,\qquad \|\Delta_X\Phi\|_2^2\le1260\|z\|_2^2 .
\end{equation}
Put $\mathcal K=-\Delta_X+V_b$ with $V_b=b^2X_1^2+X_2^2$.
Set $t=bk+l$. In the Hermite basis, the eigenvalues of
$\mathcal K H^{-1}_{Z^\perp}$ have modulus $2(2t+b+1)/|t+m-1|$.
For $t+m\ge2$ this is at most $4+2(b+3)/(t+m-1)\le14$.
If $t+m<2$, the only possible values of $t+m$ outside the kernel are
$0$ and $b$, giving bounds of $6$ and $2(3b+1)/(b-1)\le30$, respectively.
Thus $\|\mathcal K\Phi\|_2\le30\|z\|_2$ and
$\|\nabla_X\Phi\|_2^2\le\langle\mathcal K\Phi,\Phi\rangle\le180\|z\|_2^2$.
For finite Hermite sums, integration by parts in the cross term gives
$\|\Delta_X\Phi\|_2^2\le\|\mathcal K\Phi\|_2^2+(2b^2+2)\|\Phi\|_2^2$,
since $V_b\ge0$ and $\Delta_X V_b=2b^2+2$. As $b\le2$ and
$\|\Phi\|_2\le6\|z\|_2$, the constant is at most $30^2+10\cdot6^2=1260$.
Approximation by finite Hermite sums proves \eqref{r4:phase-inverse}
and shows that each coefficient of $\Phi$ belongs to $H^2(\R^2)$.

We choose the parameters and the radial cutoff so that
\begin{equation}\label{r4:proj-cutoff}
 R_0=2^{40},\qquad T=2^{20},\qquad L=2^{100},\qquad
 |\nabla_X\chi_{R_0}|\le2/R_0,\qquad |\Delta_X\chi_{R_0}|\le6/R_0^2 .
\end{equation}
Specifically, let $\chi_{R_0}=\chi_0(|X|/R_0)$, where $\chi_0(r)$ equals $1$
on $[0,1]$, $1-2(r-1)^2$ on $[1,3/2]$, $2(2-r)^2$ on $[3/2,2]$
and zero on $[2,\infty)$. Since $\chi_0'$ is continuous at the endpoints,
$\chi_{R_0}\in W^{2,\infty}$. The derivative bounds follow from the formula
for the radial Laplacian.

Write $\mathcal P_L=\bigoplus_{m=0}^L\mathcal Y_m$ and take inner products in
$L^2(\dd X\,\dd\sigma_{n-1})$ unless otherwise indicated.
Let $A_\omega$ be the operator associated with $E_{n-1}$ on the fiber
and put $k=(n-1)/n$. On the open disk set
\[
 \begin{aligned}
 \mathcal D\Psi&=-\operatorname{div}_X(A\nabla_X\Psi)
       +\frac2n X^\perp\cdot\nabla_X T_\omega\Psi
       -\frac{|X|^2}{n^2A}T_\omega^2\Psi,\\
 \mathcal A_n\Psi&=\tfrac14\bigl[\mathcal D\Psi+
           (k^2|X|^2/A-2k)\Psi\bigr]+\frac1{nA}A_\omega\Psi .
 \end{aligned}
\]
Let $\Psi$ be a finite sum of spherical harmonics in $\mathcal P_L$
with coefficients in $H^2(\mathbb R^2)$ supported in $|X|\le2R_0$.
The weak form of the Jacobi equation is then
\begin{equation}\label{r4:proj-weak}
 \langle U_\psi,(\mathcal A_n+W_F)\Psi\rangle=0,\qquad
 W_F=\frac n4+\frac{b_\lambda w_{\mathcal C}-pa_F w_{\mathcal C}^\gamma F^{p-1}}n .
\end{equation}
Since $A\ge1/2$ on the support of $\Psi$, the function
$\Psi/\sqrt{\varrho_n}$ belongs to $\mathcal F_n$ and has finite weighted
mass. We may therefore use it to test \eqref{r4:phase-linear}.
Polarizing the energy identity in the proof of Proposition~\ref{sp:conditional}
separates the derivatives in $X$ and $\omega$.
Conjugating the disk operator by $\sqrt{\varrho_n}$ adds the potential
$k^2|X|^2/A-2k$ since $\nabla_X\log\varrho_n^{-1/2}=kX/A$,
$X\cdot X^\perp=0$ and $\operatorname{div}_X X=2$.
Integration by parts in $A D_cU_\psi\cdot D_c\Psi$ gives $\mathcal D$
since $T_\omega$ is skew-adjoint and $\operatorname{div}_X X^\perp=0$.
The fiber term is $A_\omega/(nA)$. Smooth approximation on compact subsets
gives \eqref{r4:proj-weak} for the stated $H^2$ test functions.

On spherical harmonics of degree $m$ in $\omega$, let
$\mathcal A_\infty=(-\Delta_X+|X|^2-2)/4+m/2$.
Then $H=\mathcal A_\infty+W_\infty$ with $W_\infty=((b^2-1)X_1^2-b-1)/4$.
For $z\in(L^2(\mathbb R^2)\otimes\mathcal P_L)\ominus Z$, put
$\Phi=H^{-1}_{Z^\perp}z$ and $\Psi=\chi_{R_0}\Phi$.
We estimate the error in replacing $\mathcal A_n$ by $\mathcal A_\infty$
and the $L^4$ norm of $\Psi$. More precisely,
\begin{equation}\label{r4:proj-test}
 \|(\mathcal A_n-\mathcal A_\infty)\Psi\|_2\le\beta^{-1}n^{-1}\|z\|_2,
 \qquad \|\Psi\|_4\le\beta^{-1/4}\|z\|_2 .
\end{equation}
By the product rule and \eqref{r4:phase-inverse}--\eqref{r4:proj-cutoff},
$\|\Psi\|_2\le6\|z\|_2$, $\|\nabla_X\Psi\|_2\le(14+12/R_0)\|z\|_2\le15\|z\|_2$
and $\|\Delta_X\Psi\|_2\le(\sqrt{1260}+56/R_0+36/R_0^2)\|z\|_2\le36\|z\|_2$.
On harmonics of bidegree $(i,j)$ with $m=i+j\le L$,
$A_\omega=ij+(n-1)m/2$ and $|T_\omega|\le L$ as in the proof of
\eqref{r4:phase-tail}. On this subspace we have
\[
 \begin{aligned}
 4n(\mathcal A_n-\mathcal A_\infty)\Psi
 &=|X|^2\Delta_X\Psi+2X\cdot\nabla_X\Psi+2X^\perp\cdot\nabla_XT_\omega\Psi
   -\frac{|X|^2}{nA}T_\omega^2\Psi\\
 &\quad+\biggl[2+
 \frac{|X|^2(|X|^2-2+1/n)+4ij+2m(|X|^2-1)}{A}\biggr]\Psi .
 \end{aligned}
\]
On the support of $\Psi$, $|X|^2\le4R_0^2\le4L$, $A\ge1/2$ and $4ij\le L^2$,
so the coefficient of $\Psi$ is bounded by $72L^2$.
Since $T_\omega$ commutes with $\nabla_X$, the sum of the four derivative
terms is bounded in $L^2$ by $[144R_0^2+60R_0(1+L)+48R_0^2L^2/n]\|z\|_2$.
For our choice of $R_0,L$ and $12R_0^2\le n$, this is at most $6L^2\|z\|_2$.
Summing over the orthogonal components, we obtain
$n\|(\mathcal A_n-\mathcal A_\infty)\Psi\|_2\le(6+72\cdot6)L^2\|z\|_2/4
\le2^7 L^2\|z\|_2$, with $2^7L^2\le\beta^{-1}$ by Appendix~\ref{sp:threshold-appendix}.

Since $L<L_0$, the bound $\|Y\|_4\le\sqrt B\,\|Y\|_2$
in the proof of Lemma~\ref{r3:critical-local} applies to $Y=\Phi(X,\cdot)$.
Writing $a(X)=\|\Phi(X,\cdot)\|_{L^2(\sigma_{n-1})}$ and using $|\chi_{R_0}|\le1$,
we obtain $\|\Psi\|_4\le\sqrt B\,\|a\|_4=2^{-7}\beta^{-1/4}\|a\|_4$
by the choice of $\beta$ in Appendix~\ref{sp:threshold-appendix}.
By the chain rule, $|\nabla a|\le\|\nabla_X\Phi(X,\cdot)\|_2$ almost everywhere.
On $\R^2$, integrating $\partial_i(f^2)$ from both ends of each coordinate
line and applying Fubini's theorem and a density argument, we obtain
$\|f\|_4^4\le\|f\partial_1f\|_1\|f\partial_2f\|_1\le\|f\|_2^2\|\nabla f\|_2^2/2$.
Thus $\|a\|_4\le(6^2\,14^2/2)^{1/4}\|z\|_2\le8\|z\|_2$, proving \eqref{r4:proj-test}.

In Proposition~\ref{sp:two-projections}, H\"older's inequality pairs
the $L^4$ bound for $\Psi$ in \eqref{r4:proj-test} with the following estimate.
Let $\psi=Fv$ be normalized as in \eqref{sp:nonzero-mass}.
For $R_0=2^{40}$, $\mathcal B_{R_0}=\{|X|\le2R_0\}\times S^{2n-1}$ and
$\dd\mathsf m=\dd X\,\dd\sigma_{n-1}$, we have
\begin{equation}\label{r4:potential}
 \|(W_F-W_\infty)U_\psi\mathbf1_{\mathcal B_{R_0}}\|_{L^{4/3}(\mathsf m)}
 \le e^{3R_0^2}(\epsilon_n^{3/16}+n^{-1/2})
 \le\beta^{-1}(\epsilon_n^{1/8}+n^{-1/2}).
\end{equation}

To separate the dependence of $W_F$ on $F$ from its spatial weight, set
$a_0=n^2/(4\kappa)$, $d=\gamma a_0/b_\lambda$, $c=[(a_F/a_0)d^\gamma]^{1/\alpha}$,
$s=w_{\mathcal C}/d$, $\widehat F=cF$ and
$F_\infty=e^{(b-1)(1-X_1^2)/2}$. From \eqref{r3:q-normal} and the
definition of $G$ we obtain
\[
 d=\frac{(1+1/n)P}{1+D/n},\qquad
 \log c=\frac{n}{2\kappa}\log G-\frac12\log(1+D/n)
       +\frac{n}{2\kappa}\big[\log(1+\kappa/n)-\kappa\log(1+1/n)\big].
\]
By concavity of the logarithm and $x-x^2/2\le\log(1+x)\le x$ for $x\ge0$,
the term in brackets lies in $[0,\kappa/(2n^2)]$.
Since $G\ge1$ and $0\le D\le1$, we have $c\ge e^{-1/(2n)}$.
The bound $|\log P|\le2^{12}/n$ in \eqref{r3:q-PN} gives $|\log d|\le2^{13}/n$.
By the estimate for \eqref{sp:J-upper} in Appendix~\ref{sp:threshold-appendix} and \eqref{app:balanced-small},
$|\tfrac n\kappa\log G-J(F)|\le2^{40}n^{-1/2}$ and
$|J(F)-j|\le2^{27}n^{-1/3}$. Thus
$|\log c-j/2|\le2^{40}n^{-1/2}+2^{27}n^{-1/3}+1/n$.
Using $j/2+\tfrac14\log b=(b-1)/2$ and $|K-b^{1/4}|\le15/n$
from \eqref{r3:q-trial}, we obtain
$|c-e^{(b-1)/2}/K|\le2^{44}n^{-1/3}\le\epsilon_n$ for $n\ge n_2$.
Since $c<3$ and $F_\infty=e^{(b-1)/2}V/K$, \eqref{sp:epsilon} gives
$\|\widehat F-F_\infty\|_{L^2(\sigma_n)}
\le c\|F-V\|_{L^2(\sigma_n)}+\epsilon_n\le4\epsilon_n$.

Put $t=\log s$ and $g(x)=(x^\alpha-1)/\alpha+x^\alpha$.
Substituting $b_\lambda=\gamma a_0/d$ and $a_F=a_0c^\alpha d^{-\gamma}$ into $W_F$
and using $\alpha=2\kappa/n$ and $b(b-1)=2\gamma$, we obtain
$W_F-W_\infty=E_1+E_2$, where
\[
 E_1=\frac{n}{4\kappa}(\kappa+\gamma e^t-e^{\gamma t})-\frac{\gamma X_1^2}2,\qquad
 E_2=\frac12\bigl(1+\log F_\infty-e^{\gamma t}g(\widehat F)\bigr).
\]
We estimate $E_1$ by Taylor's formula. For $j\ge3$ the coefficient of $t^j$ in
$\kappa+\gamma e^t-e^{\gamma t}$ is $\gamma(1-\gamma^{j-1})/j!\le\gamma\kappa/[3(j-3)!]$.
The Taylor remainder after $\gamma\kappa t^2/2$ is therefore at most
$\gamma\kappa |t|^3e^{|t|}/3$ in absolute value. On $\mathcal B_{R_0}$, expanding
$t=-\log(1+2X_1/\sqrt n+|X|^2/n)-\log d$ gives
$|\sqrt n\,t+2X_1|\le30R_0^2/\sqrt n$ and $|t|\le5R_0/\sqrt n$.
Estimating $nt^2-4X_1^2$ by these bounds yields $|E_1|\le50R_0^3/\sqrt n$ on $\mathcal B_{R_0}$.

For $E_2$ we compare logarithms outside a set of small measure.
Put $w_-=\pi^{-1}e^{-4R_0^2-1}$. By Appendix~\ref{sp:threshold-appendix},
\eqref{r3:q-PN} and $\log(1-x)\ge-x-x^2$ for $0\le x\le1/2$,
we have $w_-\le\varrho_n\le1$ and $e^{\gamma t},w_{\mathcal C}^{-1},N_q\le1.01$
on $\mathcal B_{R_0}$. Set $E=\mathcal B_{R_0}\cap\{|\widehat F-F_\infty|>\epsilon_n^{1/4}\}$.
On $\mathcal B_{R_0}\setminus E$, $F_\infty\ge e^{-2R_0^2}\ge2\epsilon_n^{1/4}$,
so $|\log\widehat F-\log F_\infty|\le2e^{2R_0^2}\epsilon_n^{1/4}$.
For $|\log x|\le\Lambda=2R_0^2+1$, Taylor's formula and $\alpha\Lambda\le1/2$
give $|g(x)-1-\log x|\le2\alpha(1+\Lambda)^2$. Applying this at $\widehat F$
and using $|e^{\gamma t}-1|\le2|t|$ yields
$|E_2|\le2e^{2R_0^2}\epsilon_n^{1/4}+50R_0^3/\sqrt n$.

On $E$, we use $\dd\sigma_n=\varrho_n\dd\mathsf m$ to obtain
$\epsilon_n^{1/2}w_-\mathsf m(E)\le\|\widehat F-F_\infty\|_{L^2(\sigma_n)}^2
\le16\epsilon_n^2$. Hence $M=\mathsf m(E)\le16\epsilon_n^{3/2}/w_-\le1$.
Integrating $e^{\alpha y}$ from $0$ to $\log x$ and using
$0<\alpha\le1/4$, we find that $|g(x)|\le5\max(x^{1/4},x^{-1/4})$.
Since $U_\psi=\sqrt{\varrho_n}Fv$, the bounds on $c$ and $|\log F_\infty|$ give
$|E_2 U_\psi|\le(R_0^2+8)\sqrt{\varrho_n}|v|(F^{3/4}+F^{5/4})$.
For $\tau=3/4$ or $5/4$, we estimate $\sqrt{\varrho_n}|v|F^\tau$
by H\"older's inequality. The factor $|v|(w_{\mathcal C}^\gamma F^q\varrho_n)^{1/4}$
has $L^4$ norm at most $(3N_q)^{1/4}$ since $\int v^4\dd\nu\le3$ by
\eqref{sp:nonzero-mass}. With $u=2\tau-q/2\in(0,3/2]$, the square of
the $L^2(E)$ norm of the remaining factor satisfies
\[
 \int_E w_{\mathcal C}^{-\gamma/2}\varrho_n^{(1-u)/2}(F^2\varrho_n)^{u/2}\dd\mathsf m
 \le 1.01^{\gamma/2}w_-^{-1/4}M^{1-u/2},
\]
by H\"older's inequality and $\int F^2\varrho_n\dd\mathsf m=1$.
Since $1/2-u/4\ge1/8$ and $M\le1$, a second application of H\"older's
inequality gives $\|\sqrt{\varrho_n}|v|F^\tau\|_{L^{4/3}(E)}
\le2w_-^{-1/8}M^{1/8}\le3w_-^{-1/4}\epsilon_n^{3/16}$.
Finally $\|U_\psi\|_{L^{4/3}(\mathcal B_{R_0})}\le
\mathsf m(\mathcal B_{R_0})^{1/4}\|U_\psi\|_2\le3\sqrt{R_0}$.
Combining the estimate for $E_1$ with the bounds for $E_2$ on $E$ and its complement gives
\eqref{r4:potential}, since $6\sqrt{R_0}\,e^{2R_0^2}+6(R_0^2+8)w_-^{-1/4}\le e^{3R_0^2}$,
$300R_0^{7/2}\le e^{3R_0^2}\le\beta^{-1}$ and $\epsilon_n<1$.

\section{Estimates for uniqueness and nondegeneracy}\label{r5:technical}

We first justify the change of variables in Proposition~\ref{sp:common-equation}
for functions in the energy space. Let $n\ge3$. For a cylindrical
function $v(z,t)=V(s,t)$ with $s=|z|^2$, set $W(s,t)=c_0^{-1}s^{n/2}V(s,t)$.
In \eqref{sp:lift} this substitution follows the dilation.
With $K_n=|S^{2n-1}|/2$ as in Proposition~\ref{sp:common-equation}, we have
\begin{equation}\label{r5:form-domain}
 \begin{aligned}
 \int_{\HH^n}v^2\dd g&=\frac{K_nc_0^2}{n}\int_{\mathbb D_n}sW^2\dd\operatorname{vol},\\
 \int_{\HH^n}|\nabla_Hv|^2\dd g
 &=4K_nc_0^2\biggl[\int_{\mathbb D_n}|\nabla_XW|^2\dd X+
                 \frac{n-2}{4}\int_{\mathbb D_n}W^2\dd\operatorname{vol}\biggr].
 \end{aligned}
\end{equation}
The first identity follows by polar integration in $z$. For smooth,
compactly supported cylindrical $v$ we have
$|\nabla_Hv|^2=4s(|V_s|^2+|V_t|^2)$.
After substituting $V=c_0s^{-n/2}W$, we integrate the mixed term
$-nWW_s/s$ by parts using $\int WW_s/s=\frac12\int W^2/s^2$,
with respect to $\dd s\,\dd t$. The boundary term vanishes since
$W^2/s=O(s^{n-1})$ at the axis. Thus the coefficient of $W^2/s^2$ is
$n^2/4-n/2=n(n-2)/4$. The second identity now follows from the
conformal invariance of the Dirichlet integral in two dimensions.

For a general cylindrical $v\in\cH$, we average the smooth, compactly
supported approximations of Lemma~\ref{r1:energy-tools} over $U(n)$.
Since rotations act isometrically on $\cH$, the averages converge to $v$
in $\cH$. Their radial derivatives in $z$ vanish at the axis, and their
second derivatives are bounded. Thus for each average the $s$-derivative
remains bounded near $s=0$, which justifies the integration by parts above.
Since $n>2$, the right-hand sides of \eqref{r5:form-domain} control
the squared norm
\[
 \int_{\mathbb D_n}|\nabla_XW|^2\dd X+
 \int_{\mathbb D_n}(1+s)W^2\dd\operatorname{vol}.
\]
The space of functions in $H^1_{\rm loc}(\mathbb D_n)$ with finite norm
is complete, as is seen by passing to the limit in the weak derivatives
on compact subsets. The mass identity in \eqref{r5:form-domain}
identifies the limit with $W$.

Conversely, if $W$ has finite norm, then $\chi(r/k)W$ converges to $W$
in this norm for any smooth $\chi$ equal to one on $[0,1]$ and zero
on $[2,\infty)$. Indeed, $|\nabla_{h_n}\chi(r/k)|\le\|\chi'\|_\infty/k$.
Mollification then gives approximations in $C_c^\infty(\mathbb D_n)$.
Their inverse images vanish near the axis and form a Cauchy sequence
in $\cH$ by \eqref{r5:form-domain}. This identifies the two energy spaces.
Polarization gives the corresponding bilinear identities.
Since $\dd\operatorname{vol}\ge4\dd X$, the same approximation shows
that the extension of $W$ by zero belongs to $H^1(\R^2)$.

If $Q$ is cylindrical and even in $t$, a dilation alone suffices to
impose the balance condition of Proposition~\ref{sp:balance}.
Indeed, a change of variables reduces \eqref{sp:balance-eq} to
$\int_{\HH^n}\mathcal C(\delta_{1/\lambda}(g))Q(g)^q\dd g/P_Q=0$.
The first $n$ complex components vanish by unitary invariance, and the
imaginary part of the last component vanishes by evenness in $t$.
By the formula for $\mathcal C$ and dominated convergence, the remaining
real component is continuous in $\lambda>0$ and tends to $-1$ and $1$
as $\lambda$ tends to zero and infinity, respectively. We choose
$\lambda$ so that this component vanishes. The resulting function $F$
depends only on $X$ and is even in $X_2$.

Let $c,d,\widetilde U$ be as in the proof of Proposition~\ref{sp:common-profile}.
Since $Aw_{\mathcal C}=s$, Proposition~\ref{sp:balance} gives
$\widetilde U(s,t)=2^nc_v\,s^{n/2}\lambda^{2/\alpha}Q(\lambda z,\lambda^2t)$
for $|z|^2=s$. Using $\lambda^2d=\lambda_0^2=4b_0$ and $\gamma+n\alpha/2=1$
in \eqref{sp:lift}, we obtain $U(s,t)=c\widetilde U(ds,dt)$.

For $n\ge2^{13}$ and $0<\kappa<1$, the moments of $\dd\rho=F^2\dd\sigma_n$
and the parameters $c,d$ satisfy
\begin{equation}\label{r5:env-frame}
 \begin{gathered}
 \int|\zeta|^2\dd\rho\le4/n,\qquad \Bigl|\int\zeta\dd\rho\Bigr|\le64/n,\qquad
 \int\frac{|\zeta|^2}{A}\dd\rho\le3/(n-2),\\
 |d-1|\le2^{10}/n,\qquad |\log d|\le2^{11}/n,\qquad
 -1/(2n)\le\log c\le32\gamma+\gamma/(4n).
 \end{gathered}
\end{equation}
Lemma~\ref{app:moments} gives the first three bounds and $|P-1|\le512/n$.
By \eqref{r3:index-size} and the mass ratio in Proposition~\ref{sp:physical-moments},
$\lambda^2P/4=b_0(1+D/n)/(1+1/n)$. Using this identity and the definition of $G$, we obtain
\[
 d=\frac{(1+1/n)P}{1+D/n},\qquad
 \log c=\frac{n}{2\kappa}\log G-\frac12\log(1+D/n)
   +\frac n{2\kappa}\big[\log(1+\kappa/n)-\kappa\log(1+1/n)\big].
\]
The error formula for linear interpolation of $x\mapsto\log(1+x/n)$
on $[0,1]$ bounds the expression in brackets between $0$ and
$\kappa\gamma/(2n^2)$. Since $0\le\log G\le64\gamma\kappa/n$
by Proposition~\ref{sp:balance}, both terms with a factor $1/\kappa$
remain bounded as $\kappa$ tends to zero. Using $0\le D\le1$ gives
the remaining bounds in \eqref{r5:env-frame}.

For the rest of the proof of Proposition~\ref{sp:common-profile}, assume
$n\ge2^{1000000}$, so $h=n^{-1/2}\le2^{-500000}$.
Set $w=A^{-n/2}$, so that $F/w=\widetilde U$ and $w^2A\varrho_n=1/\pi$.
For $v$ depending only
on $X$, Proposition~\ref{sp:conditional} gives
$(4/n)\Gamma_S(v)=A|\nabla_Xv|^2$. Retaining the remainder in the proof
of \eqref{r3:spherical-hardy} and using lower semicontinuity, we obtain
\[
 \frac1\pi\int|\nabla_X\widetilde U|^2\dd X
 =\frac4n\int w^2\Gamma_S(F/w)\dd\sigma_n
 \le D+2-(n-2)\int\frac{|\zeta|^2}{A}\dd\rho\le3.
\]
Since $\dd\operatorname{vol}=4A^{-2}\dd X$ and $\dd\rho=F^2\varrho_n\dd X$,
we also have $\int\widetilde U^2\dd\operatorname{vol}=4\pi\int A^{-1}\dd\rho$.

In the balanced coordinates let $\widetilde r=2\sqrt n\operatorname{artanh}|\zeta|$.
On $|\zeta|^2\le1/2$ we have $\widetilde r\le(5/2)\sqrt n|\zeta|$ and
$A^{-1}\le2$, while on the complement $A^{-1}\le2|\zeta|^2/A$.
Using $1\le\widetilde r^2/R^2$ where $\widetilde r>R$ in the first region,
we deduce from \eqref{r5:env-frame} that
\[
 \int_{\{\widetilde r>R\}}\widetilde U^2\dd\operatorname{vol}
 \le4\pi\big(50/R^2+6/(n-2)\big).
\]
The dilation $(s,t)\mapsto(ds,dt)$ preserves $h_n$ and moves $(1,0)$
by a distance $\sqrt n|\log d|\le1$. Thus for $R\ge2$, the triangle
inequality gives $\widetilde r>R/2$ at the image of every point with $r>R$.
Since $e^{-1/n}\le c^2\le e^{65}<2^{94}$, we obtain
\begin{equation}\label{r5:env-energy}
 \begin{gathered}
 1\le\int U^2\dd\operatorname{vol}\le2^{98},\qquad
 \int|\nabla_{h_n}U|^2\dd\operatorname{vol}\le2^{98},\\
 \int_{\{r>R\}}U^2\dd\operatorname{vol}
 \le 2^{199}/R^2+2^{194}/n\qquad(R\ge2).
 \end{gathered}
\end{equation}
Since $2^{98},2^{194},2^{199}\le C_1$, these bounds imply the mass estimates
used in Proposition~\ref{sp:common-profile}.

\begin{lemma}\label{app:decay}
Let $n\ge2^{1000000}$, $0<\kappa<1$ and let $Q\in H_e$ be a full-space
ground state. With $R_*=2^{401}$, the lift $U=\Lambda Q$ satisfies
\begin{equation}\label{r5:envelope}
 U\le2^{80},\qquad
 U\le\min\{2^{-231},\,2^{300}e^{-(r-R_*)}\}\quad(r\ge R_*).
\end{equation}
\end{lemma}
\begin{proof}
For $u>0$ the function $s\mapsto a_0s^\gamma u^\alpha-b_0s$ attains
its maximum $n^2u^{2/n}/4$ at $s=u^{2/n}$. Hence
\[
 -\Delta_{h_n}U\le U\,[\tfrac12+\tfrac n4(U^{2/n}-1)]
              \le(\tfrac12+U^{1/2})U .
\]
For $U\le1$ we have $U^{2/n}-1\le0$. For $U>1$ we use
$e^x-1\le xe^x$ with $x=(2/n)\log U$, together with
$U^{2/n}\le U^{1/4}$ and $\log U\le2U^{1/4}$.

By an isometry of $h_n$ we may move any given point to the origin.
Write $w$ for $U$ in these coordinates. On $|X|<1/2$ we have
$4\le4/A^2\le4.6$, so $-\Delta_X w\le f=2.3w+4.6w^{3/2}$.
By \eqref{r5:env-energy}, the Euclidean $L^2$ norms of $w$ and
$\nabla w$ on this disk are at most $2^{48}$ and $2^{49}$, respectively.
Let $f_0$ be the product of $w$ with a cutoff equal to one on
$|X|\le1/4$, supported in $|X|\le1/2$ and with gradient bounded by $5$.
Then $\|f_0\|_2\le2^{48}$ and $\|\nabla f_0\|_2\le2^{51}$.
The inequality $\|f_0\|_4^4\le\|f_0\|_2^2\|\nabla f_0\|_2^2/2$
from the proof of \eqref{r4:proj-test} yields $\|w\|_{L^4(D_{1/4})}\le2^{50}$.
Interpolation gives $\|w\|_{L^3(D_{1/4})}\le2^{50}$ and hence
$\|f\|_{L^2(D_{1/4})}\le2^{78}$.

Let $m(r)$ be the average of $w$ over the Euclidean circle $\partial D_r$.
By the divergence theorem, $m'(r)\ge-(2\pi r)^{-1}\int_{D_r} f$.
Integrating in $r$, averaging over $D_a$ and using
$\int_{D_a}\log^2(a/|X|)\dd X=\pi a^2/2$, we obtain
\[
 w(0)\le(\pi a^2)^{-1/2}\|w\|_{L^2(D_a)}
          +\frac{a}{2\sqrt{2\pi}}\|f\|_{L^2(D_a)} .
\]
Taking $a=1/4$ gives $U\le2^{80}$ throughout the disk.
Consequently $f\le2^{43}w$. Applying the same estimate again yields
$U(x)\le2^{69}\|U\|_{L^2(B_{h_n}(x,1),\mathrm d\operatorname{vol})}$,
since $D_{1/4}$ lies in the hyperbolic ball of radius one. If
$r(x)\ge R_*=2^{401}$, \eqref{r5:env-energy} bounds the squared norm by
$2^{199}/(R_*-1)^2+2^{194}/n\le2^{-600}$. Thus $U(x)\le2^{-231}$.

We now write \eqref{sp:common-pde} as $-\Delta_{h_n}U+V_U U=0$, where
$V_U=(n-2)/4+(b_0s-a_0s^\gamma U^\alpha)/n$.
Maximizing in $s$ as above gives $V_U\ge(n-2)/4-nU^{2/n}/4$.
On $r\ge R_*$ we therefore have $V_U\ge4$, since $U\le2^{-231}$ and
$1-e^{-x}\ge x/2$ for $x=(462\log2)/n\le1$.

On $r>R_*$ set $B=2^{300}e^{-(r-R_*)}$. Since $\Delta_{h_n}r=n^{-1/2}\coth(r/\sqrt n)>0$,
\[
 (-\Delta_{h_n}+4)U\le0\le(3+\Delta_{h_n}r)B=(-\Delta_{h_n}+4)B.
\]
By \eqref{r5:env-energy}, $U$ has finite energy, as does $B$ since the
radial volume density is $\sqrt n\sinh(r/\sqrt n)$. Thus $(U-B)_+$
belongs to $H^1$ and vanishes near $r=R_*$. Using it as a test function
by density gives $\int_{r>R_*}(|\nabla_{h_n}(U-B)_+|^2+4(U-B)_+^2)
\dd\operatorname{vol}\le0$, proving \eqref{r5:envelope}.
\end{proof}

\medskip\noindent\textit{Comparison with the Gaussian in $L^2(\dd X)$.}\par\nopagebreak[4]
We use the minimizing property of $Q$ to compare the masses of $U$ and
$U_G$ with respect to $\dd X$. Set $m_*=\int_{\R^2}U_G^2\dd X=\pi e^{b-1}/\sqrt b$.
The estimates below are uniform for $0<\kappa<1$.
For a nonnegative $W$ in the form domain on the disk, set
\[
 \mathcal A(W)=\int|\nabla W|^2\dd X+
 \int\Bigl(\frac{n-2}{4}+\frac{b_0}{n}s\Bigr)W^2\dd\operatorname{vol},
 \qquad \mathcal B(W)=\frac{a_0}{n} I_W .
\]
Set $\mathcal J(W)=\mathcal A(W)-\mathcal B(W)$. For a cylindrical
function $u$ let $v=\lambda_0^{2/\alpha}u\circ\delta_{\lambda_0}$ and
$W=\Lambda u$. Both $\|\nabla_H v\|_2^2+\lambda_0^2\|v\|_2^2$ and
$\int|v|^q\dd g$ are $\lambda_0^{4/\alpha-2n}$ times the corresponding
quantities $\|u\|_{\cH}^2$ and $\int|u|^q\dd g$. By \eqref{r5:form-domain}
and the change of variables in Proposition~\ref{sp:common-equation},
the two integrals for $v$ equal $4K_nc_0^2\mathcal A(W)$ and
$4K_nc_0^2\mathcal B(W)$, respectively, since $\lambda_0^2=4b_0$
and $c_0^\alpha=4a_0$.
Thus $\mathcal J(U)=0$. The rescaled ground state minimizes the energy
on the Nehari manifold at frequency $\lambda_0^2$, where the energy is
a fixed positive multiple of the integral of the $q$th power.
For any nonzero $W$ as above we choose $t_W>0$ so that
$\mathcal J(t_W W)=0$. The inverse lift gives an admissible competitor,
and hence
\begin{equation}\label{r5:profile-comparison}
 t_W^\alpha=\mathcal A(W)/\mathcal B(W),\qquad
 I_U\le t_W^q I_W,\qquad \alpha\mathcal B(W)=I_W/2 .
\end{equation}

\begin{lemma}\label{app:disk}
Let $\zeta=h(X_1+iX_2)$, $\sigma=-\log s$ and $f(x)=\kappa+\gamma e^{-x}-e^{-\gamma x}$.
Then $2|X|\le r$, $|\sigma|\le hr$ and $A^{-1}\le e^{hr}$.
The radial area element is bounded by $re^{hr}\dd r\dd\theta$, and
$0\le f(x)\le\gamma\kappa x^2 e^{2|x|}$ for $x\in\R$.
For $|\zeta|\le1/2$,
\[
 |\sigma|\le\min(\log3,8|\zeta|/3),\qquad
 |\sigma-2hX_1|\le3|\zeta|^2,\qquad
 \biggl|\frac{nf(\sigma)}{4\kappa}-\frac{\gamma X_1^2}{2}\biggr|\le7h|X|^3 .
\]
\end{lemma}
\begin{proof}
Since $hr=2\operatorname{artanh}|\zeta|$ and
$\sigma=2\log|1+\zeta|-\log A$, we have $2|X|\le r$,
$|\sigma|\le\log[(1+|\zeta|)/(1-|\zeta|)]=hr$ and
$A^{-1}=\cosh^2(hr/2)\le e^{hr}$. The radial area element is
$h^{-1}\sinh(hr)\dd r\dd\theta\le re^{hr}\dd r\dd\theta$.
A ball of radius $a$ with $ha\le1$ thus has area
$2\pi h^{-2}(\cosh(ha)-1)\le5a^2$.
On $|\zeta|\le1/2$, $hr\le\min(\log3,8|\zeta|/3)$.
Expanding $\log(1+\zeta)$ gives
$2|\log(1+\zeta)-\zeta|\le5|\zeta|^2/3$, and $-\log A\le4|\zeta|^2/3$.

By convexity, $f\ge0$. Its quadratic term at zero is $\gamma\kappa x^2/2$,
and for $j\ge3$ the coefficient of $x^j$ has absolute value
$\gamma(1-\gamma^{j-1})/j!\le\gamma\kappa/[3(j-3)!]$. Hence
\[
 |f(x)-\gamma\kappa x^2/2|\le\gamma\kappa |x|^3e^{|x|}/3,\qquad
 f(x)\le\gamma\kappa x^2e^{2|x|}.
\]
In particular $f(x)\le\gamma\kappa x^2$ for $|x|\le1/2$.
On $|\zeta|\le1/2$, the cubic remainder in $nf(\sigma)/(4\kappa)$
is at most $5h|X|^3$. Replacing $\sigma^2$ in the quadratic term by
$(2hX_1)^2$ introduces an error of at most
$n|\sigma-2hX_1|(|\sigma|+2h|X|)/8\le2h|X|^3$.
\end{proof}

For a nonnegative function $W$ we define the weighted moment
\[
 M(W)=\int_{\mathbb D_n}(1+r)^3e^{2hr}(1+|\log W|)^2W^2\dd\operatorname{vol},
\]
where the integrand is set equal to zero at $W=0$.
The decay estimate \eqref{r5:envelope} implies
\begin{equation}\label{r5:profile-moments}
 M(U)\le2^{6000}.
\end{equation}
Indeed, $\sup_{0<x\le1}x(1+|\log x|)^2=4/e$, and
$x(1+\log x)^2\le2^{92}$ for $1\le x\le2^{80}$. By
\eqref{r5:envelope}, $(1+|\log U|)^2U^2\le2^{92}U$.
Since $hR_*\le1$, the contribution of $r\le R_*$ is at most
$5e^2 R_*^2(1+R_*)^3 2^{172}<2^{2200}$. For $r>R_*$ we set $y=r-R_*$
and use $U\le2^{300}e^{-y}$. By the bound on the radial area element
and $3h\le1/2$, the integral over this region is at most
\[
 2^{392}\,2\pi e^3(1+R_*)^4\int_0^\infty(1+y)^4e^{-y/2}\dd y
 <2^{2020},
\]
where $1+R_*\le2^{402}$ and the last integral equals $1266$.

We now compare the integrals on the disk with their limits on $\R^2$.
Let $W$ be nonnegative and in the form domain, with $W^\alpha\le2$
and $M(W)<\infty$. Defining all integrands containing $\log W$ to be
zero at $W=0$, we obtain
\begin{equation}\label{r5:profile-residual}
 |\mathcal J(W)-\mathcal D_*(W)|\le8hM(W),\qquad
 \Bigl|I_W-4\int W^2\dd X\Bigr|\le8hM(W).
\end{equation}
The Dirichlet terms in $\mathcal J(W)$ and $\mathcal D_*(W)$ agree.
Thus $\mathcal J(W)-\mathcal D_*(W)$ is the integral with respect to
$W^2\dd\operatorname{vol}$ of
\[
 \frac{nf(\sigma)}{4\kappa}-\frac{\gamma A^2X_1^2}{2}
 -\frac{1-A^2}{2}
 -\frac{s^\gamma}{2}\Bigl(\frac{W^\alpha-1}{\alpha}-\log W\Bigr)
 -\frac{s^\gamma-A^2}{2}\log W .
\]
On $|\zeta|\le1/2$, Lemma~\ref{app:disk}
and $1-A^2\le2|\zeta|^2$ bound the sum of the first two terms in
absolute value by $7h|X|^3+(1-A^2)X_1^2/2\le hr^3$.
On $|\zeta|>1/2$ we have $hr>1$, so the bound
$f(\sigma)\le\gamma\kappa\sigma^2e^{2|\sigma|}$ gives
$(r^2/4)e^{2hr}+r^2/8\le hr^3e^{2hr}$ as an upper bound.
Throughout the disk, $1-A^2\le hr$ and $|s^\gamma-A^2|\le hr(e^{hr}+1)$.
For $y>0$ with $y^\alpha\le2$, Taylor's formula for the exponential gives
\[
 |(y^\alpha-1)/\alpha-\log y|\le\alpha\log^2y,\qquad
 |y^\alpha-1|\le2\alpha|\log y|.
\]
Combining these estimates with $\alpha<2h^2$ proves the first inequality
in \eqref{r5:profile-residual}. For the second, the difference of the
integrands with respect to $\dd\operatorname{vol}$ is
$(s^\gamma W^\alpha-A^2)W^2$, where
$|s^\gamma W^\alpha-A^2|\le4h^2 e^{hr}|\log W|+hr(e^{hr}+1)$.
These bounds also give absolute convergence.
By \eqref{r5:envelope}, $U^\alpha\le2$, and \eqref{r5:profile-moments}
gives $h\int rU^2\dd\operatorname{vol}\le hM(U)\le2^{6000}h$.
Since $\mathcal J(U)=0$, \eqref{r5:profile-residual} yields
$|\mathcal D_*(U)|+|I_U-4m|\le16hM(U)\le2^{6004}h$.

For the upper bound on the mass, we use the trial function
$W=\chi U_G$, where $\chi=\min(1,(2-|X|/n^{1/64})_+)$.
Since $2n^{1/64}\le\sqrt n/2$, the support of $W$ lies in $|\zeta|\le1/2$. We claim that
\begin{equation}\label{r5:profile-trial}
 12\le I_W\le26,\qquad |\log t_W|\le2^{25}h,\qquad
 t_W^q I_W\le4m_*+2^{33}h .
\end{equation}
Indeed, $U_G^2\le e\,e^{-|X|^2}$ and $|\log U_G|\le1/2+|X|^2$.
Since $-\chi\log\chi\le1/e$, we have
$W(1+|\log W|)\le2(1+|X|^2)U_G$ and $W^\alpha\le2$.
On the support of $W$ we have $r\le8|X|/3$, $e^{2hr}\le9$ and
$4A^{-2}\le64/9$. Hence
\[
 M(W)\le64\cdot16(8/3)^3e
 \int_{\R^2}(1+|X|^3)(1+|X|^2)^2e^{-|X|^2}\dd X<2^{22}.
\]
The last integral equals
$\pi[5+\Gamma(5/2)+2\Gamma(7/2)+\Gamma(9/2)]<78$.
Since $b(b-1)=2\gamma$, direct differentiation gives
$-\Delta U_G+2\gamma X_1^2U_G-U_G\log U_G^2-2U_G=0$.
Testing this equation with $\chi^2U_G$ and using the Gaussian decay, we obtain
\[
 \mathcal D_*(W)=\int(|\nabla\chi|^2-\chi^2\log\chi^2)U_G^2\dd X
 \in[0,12e^{-n^{1/32}}],\qquad 0\le m_*-\int W^2\dd X\le e\pi e^{-n^{1/32}}.
\]
Both errors are at most $h$ since $n^{1/32}\ge\log(12\sqrt n)$.
By \eqref{r5:profile-residual},
$|\mathcal J(W)|,\ |I_W-4\int W^2\dd X|\le2^{26}h$.
As $\pi\le m_*\le2\pi$, this gives $12\le I_W\le26$.
Since $t_W^\alpha=1+\mathcal J(W)/\mathcal B(W)$ by
\eqref{r5:profile-comparison} and $|\mathcal J(W)|/\mathcal B(W)\le1/2$,
we have $|\log t_W|\le4|\mathcal J(W)|/I_W\le2^{25}h$.
Thus $t_W^q I_W\le I_W+2^{28}hI_W\le4m_*+2^{26}h+26\cdot2^{28}h$,
which proves \eqref{r5:profile-trial}.

To estimate the shift in the barycenter under dilation, let $\mu$
and $\widetilde\mu$ be the barycenters of $U^2\dd X$ and $\widetilde U^2\dd X$.
Since $F$ depends only on $X$, integration in $\omega$ gives
$\dd\rho=F^2\varrho_n\dd X$ on the disk and $\widetilde U^2\dd X=\pi A\dd\rho$.
By \eqref{r5:env-frame}, $\bigl|\int\zeta\dd\rho\bigr|\le64/n$
and $\int|\zeta|^2\dd\rho\le4/n$. Since $|\zeta|\le1$,
$|\widetilde\mu|=\sqrt n\,\bigl|\int A\zeta\dd\rho\bigr|/\int A\dd\rho\le69h$.
Put $\eta=(d-1)/(d+1)$, so $|\eta|\le2^{10}/n$.
The half-plane dilation $(s,t)\mapsto(ds,dt)$ acts on the unit disk by
$\Theta(\zeta)=(\zeta-\eta)/(1-\eta\zeta)$. In scaled coordinates set
$T(Y)=\sqrt n\,\Theta^{-1}(Y/\sqrt n)$ and
$J(Y)=|(\Theta^{-1})'(Y/\sqrt n)|^2$. The formula for the inverse map gives
$|T-Y|\le3\sqrt n|\eta|$ and $|J-1|\le8|\eta|$ since
$J=(1-\eta^2)^2/|1+\eta Y/\sqrt n|^4$.
Changing variables by $X=T(Y)$ and using $U(T(Y))=c\widetilde U(Y)$,
we obtain $\mu=\int TJ\widetilde U^2\dd Y/\int J\widetilde U^2\dd Y$.
Hence
\begin{equation}\label{r5:profile-center}
 |\mu-\widetilde\mu|\le3\sqrt n|\eta|
       +\frac{16\sqrt n|\eta|}{1-8|\eta|}\le20\sqrt n|\eta|,
 \qquad |\mu|\le 2^{15}n^{-1/2}.
\end{equation}

We now verify the constant in \eqref{sp:common-close}.
By \eqref{r5:profile-comparison} and \eqref{r5:profile-trial},
$4(m-m_*)\le |I_U-4m|+2^{33}h\le2\cdot2^{6004}h$.
In the other direction, $m_*-m\le8m_*|\mathcal D_*(U)|\le51\cdot2^{6004}h$.
Thus $m\le7$ and $|m-m_*|\le51\cdot2^{6004}h$. Moreover,
\[
 D_b(\varphi_c)\le8|\mathcal D_*(U)|+(m-m_*)/m_*
 \le9\cdot2^{6004}h.
\]
By \eqref{r5:profile-moments} and $m\ge1/8$, $K_b(\varphi_c)\le2^{6000}$.
Thus \eqref{sp:gaussian-est} gives
$\beta\|\varphi_c-G_b\|_2^2\le9\cdot2^{18+6000+6004}h\le2^{12026}h$.
Substituting this bound, \eqref{r5:profile-center} and the bound on
$|m-m_*|$ into the last estimate in the proof of Proposition~\ref{sp:common-profile}, we obtain
\[
 \beta\|U-U_G\|_2^2\le28\cdot2^{12026}h
 +\bigl(28\cdot2^{30}+(2\cdot51^2/\pi)\,2^{12008}\bigr)h^2
 \le2^{12031}h.
\]
Since $h\le2^{-500000}$, each term of order $h^2$ is at most $h$.
This proves \eqref{sp:common-close} with $2^{12031}$ in place of the larger
constant $2^{60000}$ chosen in Appendix~\ref{sp:threshold-appendix}.

\medskip\noindent\textit{Localization for the linear equation on the disk.}\par\nopagebreak[4]
Let $n\ge n_0$ and suppose that $U_1,U_2$ and $\Psi\ne0$ satisfy
(F1)--(F3) and (H1)--(H3) of Proposition~\ref{sp:exclusion}, respectively.
We first bound $\int_{D_R}\Psi^2\dd X$ from below after normalizing
$\Psi$ in $L^2(\dd\operatorname{vol})$.
With $h=n^{-1/2}$ and $R,\varepsilon_*,C_R$ as in Proposition~\ref{sp:margins},
set $R_1=R_*+2^9$ and $M=\max(U_1,U_2)$.
By Appendix~\ref{sp:threshold-appendix}, $R_1\le R/256$,
$(R+3)^4h\le2^{-2^{4094}}$ and $\varepsilon_*\le e^{-8R^2}/2$.
By Lemma~\ref{app:disk}, $A=1-h^2|X|^2\ge1-r^2/(4n)$.
On $D_{2R+3}$ we have $|\zeta|<1/4$, $|\sigma|<1/2$ and
$0\le A^{-2}-1\le3h^2|X|^2$.

As in the proof of Lemma~\ref{app:decay}, for $y>0$ we have
$\max_{s>0}(a_0s^\gamma y^\alpha-b_0s)=(n^2/4)y^{2/n}$ at $s=y^{2/n}$.
Since $q_n\le(1+\alpha)M^\alpha\le(eM)^\alpha$, we obtain
$V_n\ge-1/2-(n/4)((eM)^{2/n}-1)$. By (F2), $M\le2^{300}$.
Using $e^x-1\le2x$ for $0\le x\le1$ gives $V_n\ge-2^{10}$.
For $r\ge R_1$ we have $\log(eM)\le1+300\log2-512<-300$ and
$e^{-600/n}\le1-300/n$, so $V_n\ge4$.

Normalize $\Psi$ by $\int\Psi^2\dd\operatorname{vol}=1$ and set
$\chi_k=\chi_0(r/k)$ with $\chi_0$ as in \eqref{r4:proj-cutoff}.
Since $V_n$ is locally bounded, we may test (H2) with $\chi_k^2\Psi$
by density. Expanding $|\nabla_{h_n}(\chi_k\Psi)|^2$ and using
$V_n\ge4-1028\mathbf1_{\{r<R_1\}}$, we obtain
\[
 4\int(\chi_k\Psi)^2\dd\operatorname{vol}
 \le1028\int_{r<R_1}\Psi^2\dd\operatorname{vol}
    +\int\Psi^2|\nabla_{h_n}\chi_k|^2\dd\operatorname{vol}.
\]
Since $|\nabla_{h_n}\chi_k|\le2/k$, the last term is at most $4/k^2$.
Letting $k\to\infty$ gives
$\int_{r<R_1}\Psi^2\dd\operatorname{vol}\ge1/257$.
There $|X|\le r/2<R$ and $A\ge1-R_1^2/(4n)\ge1-2^{-1000}$.
Since $\dd X=A^2\dd\operatorname{vol}/4$, it follows that
\begin{equation}\label{r5:exc-mass}
 \int_{D_R}\Psi^2\dd X\ge(1-2^{-999})/1028>2^{-11}.
\end{equation}

We next compare $4A^{-2}V_n$ with the oscillator potential $W_0$ on
$D_{2R}$. For $y>0$ put $I(y)=\int_0^1 y^{a\alpha}\dd a$.
Since $y^\alpha-1=\alpha(\log y)I(y)$ and $n\alpha/(4\kappa)=1/2$,
we can write (F1) as $\Delta U_i=4A^{-2}V_{U_i}U_i$, where
\[
 V_y=-\tfrac12+\tfrac n{4\kappa}f(\sigma)-\tfrac12s^\gamma(\log y)I(y).
\]
Set $L_\theta=\log U_\theta$ and $I_\theta=I(U_\theta)$.
The same identity applied to $q_n$ gives
\[
 V_n=-\tfrac12+\tfrac n{4\kappa}f(\sigma)
      -\tfrac12 s^\gamma\int_0^1
                     (L_\theta I_\theta+U_\theta^\alpha)\dd\theta .
\]
To estimate $\log U_\theta$ on $D_{2R}$, we first derive a uniform
bound for $U_i-U_G$ from the $L^2$ estimate in (F3).
On $D_{2R+3}$ we have $A^{-2},s^\gamma\le1.01$ and
$nf(\sigma)/(4\kappa)\le n\sigma^2/4\le9|X|^2/4$. Since $U_i\le2^{300}$,
$I(U_i)\le2$ and $|U_i\log U_i|\le2^{308}$. The equation for $U_i$
therefore yields $|\Delta U_i|\le2^{312}(1+|X|^2)\le2^{316}(R+1)^2$.
Since $\Delta U_G=(b^2X_1^2+X_2^2-b-1)U_G$,
we have $|\Delta(U_i-U_G)|\le L_R:=2^{317}(R+1)^2$ on $D_{2R+2}$.
Set $\delta=\max_i\|U_i-U_G\|_{L^2(\dd X)}$. By (F3) and
Appendix~\ref{sp:threshold-appendix},
$\delta\le2^{30000}\beta^{-1/2}n^{-1/4}\le1$.
For $x\in D_{2R+1}$ and $0<a\le1$, we apply the mean value estimate
in the proof of Lemma~\ref{app:decay} to $U_i-U_G$ and $U_G-U_i$ on
$D_a(x)$. This yields $|(U_i-U_G)(x)|\le\delta/(\sqrt\pi a)+L_Ra^2/(2\sqrt2)$.
If $\delta=0$, the claim follows immediately. Otherwise we choose
$a=(\delta/L_R)^{1/3}$. Since $\delta\le1$, we have
$\delta^{2/3}\le\delta^{1/2}\le2^{15000}\beta^{-1/4}n^{-1/8}$, whence
\[
 \varepsilon_\infty:=\max_i\|U_i-U_G\|_{L^\infty(D_{2R+1})}
 \le2L_R^{1/3}\delta^{2/3}
 \le 2^{16000}(R+1)\beta^{-1/4}n^{-1/8}\le\varepsilon_* .
\]
On $D_{2R}$ we have $e^{-4R^2}\le U_G\le2$ and
$|U_\theta-U_G|\le\varepsilon_\infty\le e^{-8R^2}/2$. Hence
$|L_\theta-\log U_G|\le2e^{4R^2}\varepsilon_\infty$,
$|L_\theta|\le5R^2$ and $U_\theta\le3$.

We now compare $V_n$ with $W_0/4=-1+\gamma X_1^2/2-(\log U_G)/2$,
where we used $b^2=b+2\gamma$. On $D_{2R}$ we have
$|s^\gamma-1|,|s-1|\le12Rh$ and $|A^{-2}-1|\le12R^2h^2$.
Since $|\alpha L_\theta|\le10R^2h^2$, we also have
$|I_\theta-1|,|U_\theta^\alpha-1|\le11R^2h^2$.
Lemma~\ref{app:disk} bounds
$|nf(\sigma)/(4\kappa)-\gamma X_1^2/2|$ by $7h|X|^3\le56R^3h$.
Replacing $s^\gamma$, $I_\theta$ and $L_\theta$ successively by $1$, $1$
and $\log U_G$ in the logarithmic term gives an error of at most
$61R^3h+e^{4R^2}\varepsilon_\infty$, including the factor $1/2$.
The term involving $U_\theta^\alpha$ contributes at most
$\frac12(2|s^\gamma-1|+11R^2h^2)\le13R^3h$.
Thus $|V_n-W_0/4|\le146R^3h+e^{4R^2}\varepsilon_\infty$.
Since $|W_0|\le16R^2+5$, we have $|V_n|\le7R^2$.
Using $|A^{-2}-1|\le12R^2h^2$, we obtain
\begin{equation}\label{r5:exc-flat}
 \|4A^{-2}V_n-W_0\|_{L^\infty(D_{2R})}
 \le2^{10}R^3h+4e^{4R^2}\varepsilon_\infty
 \le C_R(h+\varepsilon_*)\le2^{-2000}.
\end{equation}

For the projection onto $X_1U_G$, we compare $8\chi X_1U_G$ with
the weight $\phi_n$ obtained from (H3) in Proposition~\ref{sp:exclusion}.
By (F2), $\bar V\le M$, $\bar W\le2M$ and $M\le2^{300}\min(1,e^{R_*-r})$.
Since $s,s^\gamma\le e^{hr}$, the area bound in Lemma~\ref{app:disk}
shows that both weights in (H3) belong to $L^2(\dd\operatorname{vol})$.
With $h_\theta=\sigma+(2/n)\log U_\theta$ and $J_\theta=\int_0^1e^{a\kappa h_\theta}\dd a$,
the identity $e^{\kappa h_\theta}-1=\kappa h_\theta J_\theta$ gives
$\phi_n=4A^{-2}\int_0^1sJ_\theta U_\theta\sqrt n\,h_\theta\dd\theta$.
The estimates used in the proof of \eqref{r5:exc-flat} yield on $D_{2R}$
\[
 |\sqrt n\,h_\theta-2X_1|\le22R^2h,\quad
 |\sqrt n\,h_\theta|\le5R,\quad |J_\theta-1|\le6Rh,\quad
 |A^{-2}sJ_\theta-1|\le19Rh .
\]
Using $U_\theta\le3$, $U_G\le2$ and
$|U_\theta-U_G|\le\varepsilon_\infty$ in the integral, we obtain
$|\phi_n-8X_1U_G|\le20R\varepsilon_\infty+2^{11}R^2h$.

For $r\ge2R$, the decay in (F2) gives $M\le e^{-r/4}\le e^{-1}$.
Here $J_\theta\le\max(1,s^{-\kappa}U_\theta^\alpha)\le e^{hr}$.
Since $x|\log x|$ is increasing on $(0,e^{-1}]$,
$U_\theta|\log U_\theta|\le(r/4)e^{-r/4}$. Using also
$A^{-2}\le e^{2hr}$ and $\sqrt n |\sigma|\le r$, we obtain
$|\phi_n|\le8r e^{-r/4+4hr}\le8r e^{-r/5}$ there.
On $\mathbb D_n\setminus D_R$ we have $r\ge2R$ and
$\dd X\le\dd\operatorname{vol}/4$. Therefore
\[
 \int_{\mathbb D_n\setminus D_R}|\phi_n|^2\dd X
 \le32\pi\int_{2R}^{\infty}r^3e^{(-2/5+h)r}\dd r
 \le128\pi e^{-R/2}\le2^9e^{-R/2},
\]
where $r^3\le e^{r/12}$ for $r\ge2R$.
Let $\chi(X)=\chi_0(|X|/R)$ be the cutoff in the proof of
Proposition~\ref{sp:exclusion}. On $D_R$, where $\chi=1$, we multiply
the pointwise bound by $\sqrt\pi R$ to estimate the $L^2$ norm.
On the complement we use the preceding integral estimate and
$U_G^2\le e\,e^{-|X|^2}$. Extending $\phi_n$ by zero, we obtain
\begin{equation}\label{r5:exc-moment}
 \|8\chi X_1U_G-\phi_n\|_2
 \le 2^6R^2\varepsilon_*+2^{12}R^3h
      +2^6Re^{-R^2/2}+2^5e^{-R/4}<2^{-2000}.
\end{equation}
The first two terms together are at most $2^{-2002}$ by the bounds on
$\varepsilon_*$ and $(R+3)^4h$ above. Each of the last two terms is
at most $2^{-2002}$ for $R=2^{410}$.
Thus \eqref{r5:exc-mass} gives $\int_{D_R}\Psi^2\dd X>2^{-11}>16/R^2$,
while the errors in \eqref{r5:exc-flat} and \eqref{r5:exc-moment} are
at most $2^{-2000}<R^{-2}$, as used in Proposition~\ref{sp:exclusion}.

\begin{proof}[Proof of Proposition~\ref{sp:sectors}]
Fix $n\ge2$, $1<p<(d_H+2)/(d_H-2)$ and a centered ground state $Q\in H_e$.
Throughout this proof $C$ may depend on $n,p$ and $Q$.
On $\mathcal O$ write $\nabla=(\partial_s,\partial_t)$ and
$\Delta=\partial_s^2+\partial_t^2$. We first prove that
\begin{equation}\label{r6:fixed-profile}
 v\in C^2(\overline{\mathcal O}),\qquad
 |\partial_s^i\partial_t^j v(s,t)|\le C v(s,t)
 \quad (i+j\le2).
\end{equation}
At $s=0$ the derivatives in $s$ are taken from the right.
To apply Lemma~\ref{r1:weighted}, set $G(x,t)=Q(xe_1,t)$ for $x\in\R$,
where $e_1$ is the first horizontal coordinate vector.
Along this line $X_1^i=\partial_{x_1}^i$, since $y_1=0$ and $X_1y_1=0$.
The derivative estimates in the lemma and its proof therefore give
$|\partial_x^i\partial_t^jG|\le CG$ for $i+j\le4$.
For $x=\sqrt s\ge1$ the formulas
$v_s=G_x/(2x)$, $v_{st}=G_{xt}/(2x)$ and
$v_{ss}=(xG_{xx}-G_x)/(4x^3)$ prove \eqref{r6:fixed-profile}.
For $0<x\le1$ we use the evenness of $G$ in $x$ to write
\[
 v_s=\tfrac12\int_0^1G_{xx}(\theta x,t)\dd\theta,\qquad
 v_{ss}=\tfrac14\int_0^1\!\int_0^1
              \theta^2G_{xxxx}(\tau\theta x,t)\dd\tau\dd\theta .
\]
The second formula follows by integrating
$(xG_{xx}-G_x)'=xG_{xxx}$ and using $G_{xxx}(0,t)=0$.
Differentiating the first formula in $t$ gives the corresponding formula
for $v_{st}$. All three expressions extend continuously to $s=0$.
Since $(\theta xe_1,t)\in B((0,t),2)$ for $0\le\theta\le1$,
the Harnack inequality used in the proof of Lemma~\ref{r1:weighted}
gives $G(\theta x,t)\le Cv(s,t)$. This proves \eqref{r6:fixed-profile}.

To prove $\Delta v>0$, we exploit the minimizing property of $Q$.
Set $V=1-pv^{p-1}$ and $L_m=-4(s\Delta+n\partial_s)+c_m/s+V$.
The associated quadratic form on real functions is
\[
 q_m(\varphi)=\int_{\mathcal O}\bigl(4s|\nabla \varphi|^2+(c_m/s+V)\varphi^2\bigr)\dd\varpi .
\]
Let $\varphi$ be a compactly supported Lipschitz function on $\overline{\mathcal O}$
such that $|\varphi(s,t)|\le C_{\varphi}s$. Set $w=\varphi(|z|^2,t)Y(z/|z|)$ for $z\ne0$,
where $Y(\omega)=\operatorname{Re}\omega_1$, and set $w(0,t)=0$.
Then $w$ is continuous, and the estimate
$|\nabla_zw|\le C(|z|\,|\varphi_s|+|\varphi|/|z|)$ bounds its derivatives up to the
axis. The boundary term in integration by parts on $|z|>\varepsilon$
tends to zero, so $w$ has bounded weak derivatives across the axis.
In particular, $w\in\cH$ by compactness of its support.

Since $Y$ has mean zero, testing the equation for $Q$ with $w$ gives
$\langle Q,w\rangle_{\cH}=\int Q^pw\,\dd g=0$.
By dominated convergence, the second derivative of
$\int|Q+\varepsilon w|^q\dd g$ at zero is $qp\int Q^{p-1}w^2\,\dd g$.
Expanding \eqref{sp:minimum} to second order therefore yields
$\int(|\nabla_Hw|^2+(1-pQ^{p-1})w^2)\dd g\ge0$.
The mixed term $4(T_J w)w_t$ in Proposition~\ref{sp:phase} integrates
to zero, since invariance under scalar rotations gives
$\int_{S^{2n-1}}(T_JY)Y=0$. Polar integration and
$-\Delta_{S^{2n-1}}Y=c_1Y$ now give $q_1(\varphi)\ge0$.
As $c_2-c_1=2n+1$, we conclude that
\begin{equation}\label{r6:sign-form}
 q_2(\varphi)\ge(2n+1)\int_{\mathcal O}\varphi^2s^{-1}\dd\varpi .
\end{equation}

Applying $\Delta$ to $4(s\Delta v+nv_s)=v-v^p$ gives
$4(s\Delta^2v+(n+2)\partial_s\Delta v)=V\Delta v-p(p-1)v^{p-2}|\nabla v|^2$.
Using $\Delta(s\Delta v)=s\Delta^2v+2\partial_s\Delta v$ and $c_2=4n$, we obtain
\begin{equation}\label{r6:degree-two}
 f=s\Delta v,\qquad L_2 f=s\,p(p-1)v^{p-2}|\nabla v|^2\ge0.
\end{equation}
The formula $f=(v-v^p)/4-nv_s$ and \eqref{r6:fixed-profile}
give $|f|\le Cv$ and $f\in C^1(\overline{\mathcal O})$.
In particular $f\in L^2(\dd\varpi)$ by polar integration, and
$f=O(s)$ on compact sets by continuity of $\Delta v$ at the axis.
For a Lipschitz function $w$ with compact support in $\overline{\mathcal O}$,
let $q_2(f,w)$ denote the associated bilinear form.
Using $s^{n-1}(s\Delta+n\partial_s)f=\operatorname{div}(s^n\nabla f)$,
we integrate by parts over $s>\varepsilon$. The boundary term is bounded by
$4\varepsilon^n\int|f_s(\varepsilon,t)w(\varepsilon,t)|\dd t\to0$.
Since $f/s$ is locally bounded up to the axis, we obtain
$q_2(f,w)=\int(L_2f)w\,\dd\varpi$.

Choose $\chi_k=\chi(s/k)\chi(t/k)$, where $\chi$ is smooth, even,
equals one on $[-1,1]$, vanishes outside $[-2,2]$ and satisfies
$0\le\chi\le1$, $|\chi'|\le2$. Then $4s|\nabla\chi_k|^2\le64/k$.
Set $f_-=\max(-f,0)$. Applying \eqref{r6:sign-form} to $\chi_k f_-$
and testing \eqref{r6:degree-two} with $\chi_k^2f_-$, we find
\[
 (2n+1)\int \chi_k^2f_-^2s^{-1}\dd\varpi
 \le q_2(\chi_kf_-)
 =-\int(L_2f)\chi_k^2 f_-\dd\varpi
      +4\int s|\nabla\chi_k|^2f_-^2\dd\varpi
 \le \tfrac{64}{k}\int f^2\dd\varpi .
\]
Letting $k\to\infty$ and using Fatou's lemma gives $f\ge0$.
The operator $-4(s\Delta+n\partial_s)$ is uniformly elliptic on each
ball compactly contained in $\mathcal O$. Since $f\ge0$, it remains a
supersolution if we replace $c_2/s+V$ by its positive part.
By the strong minimum principle, either $f>0$ in $\mathcal O$ or
$f\equiv0$. The latter would imply $\nabla v=0$ by \eqref{r6:degree-two},
which is impossible for a positive $Q\in L^2(\HH^n)$. Thus $\Delta v>0$.
Proposition~\ref{sp:phase} gives $t v_t<0$ for $t\ne0$ and $v_{tt}(s,0)\le0$.
Hence $v_{ss}(s,0)>0$. Since $v(s,0)>0$ tends to zero at infinity,
$v_s(s,0)<0$. Thus $v_s+iv_t$ never vanishes, proving \ref{sp:seed}.

To identify the translation modes, set $\mathcal V=v_s+iv_t$.
Differentiating $4(s\Delta v+nv_s)=v-v^p$ in $s$ and $t$ and using
$\Delta v=\mathcal V_s-i\mathcal V_t$, we obtain
\[
 4\bigl(s\Delta \mathcal V+(n+1)\mathcal V_s-i\mathcal V_t\bigr)=V\mathcal V,\qquad
 4(s\Delta v_t+n v_{st})=Vv_t .
\]
Since $c_1=2n-1$, the first equation gives
$\mathcal L_{1,0}\psi_0=0$ for $\psi_0=\sqrt s \mathcal V$.
The second gives $\mathcal L_{0,0}v_t=0$.

Set $\mu=s^n|\mathcal V|^2$. To control the mixed terms in the quadratic form,
we construct a real function $S$ satisfying
\begin{equation}\label{r6:stream-bound}
 0<S<2s\mu,\qquad
 S_s=2\mu-4s^{n+1}\operatorname{Im}(\overline{\mathcal V} \mathcal V_t),\qquad
 S_t=4s^{n+1}\operatorname{Im}(\overline{\mathcal V} \mathcal V_s).
\end{equation}
In particular, $4s\mu-2S>0$ in \eqref{r6:angular-form}.
Multiplying the equation for $\mathcal V$ by $\overline{\mathcal V}$ and taking imaginary parts gives
\[
 \partial_s\bigl(s^{n+1}\operatorname{Im}(\overline{\mathcal V} \mathcal V_s)\bigr)
 +\partial_t\bigl(s^{n+1}\operatorname{Im}(\overline{\mathcal V} \mathcal V_t)\bigr)=\tfrac12\partial_t\mu .
\]
This is the compatibility condition for \eqref{r6:stream-bound}.
We define $S(s,t)$ by integrating the expression for $S_s$ from $0$ to
$s$ at fixed $t$. By \eqref{r6:fixed-profile}, both prescribed derivatives
tend to zero as $s\to0$, locally uniformly in $t$.
Integrating the compatibility condition from $\delta$ to $s$ and letting
$\delta\to0$ gives the formula for $S_t$. Thus $S$ is smooth in
$\mathcal O$, even in $t$ and zero on the axis. Dividing $S_s$ and $S_t$
by $4s\mu$ gives $1/(2s)-\operatorname{Im}(\mathcal V_t/\mathcal V)$ and
$\operatorname{Im}(\mathcal V_s/\mathcal V)$, respectively. Since
$\partial_s(\mathcal V_t/\mathcal V)=\partial_t(\mathcal V_s/\mathcal V)$, it follows that
$\operatorname{div}((4s\mu)^{-1}\nabla S)=-1/(2s^2)$.

Since $\rho_H^4=s^2+t^2$, Lemma~\ref{r1:weighted} gives
$v\le C_a(1+s^2+t^2)^{-a/2}$ for every $a>0$. By \eqref{r6:fixed-profile}
and the formulas for $S_s,S_t$, we have $|\nabla S|\le C(s^n+s^{n+1})v^2$.
Integrating along the semicircle $s^2+t^2=R^2$, $s\ge0$, from $(0,R)$,
where $S=0$, gives $|S|\le C_a R(R^n+R^{n+1})(1+R^2)^{-a}$.
Taking $2a>n+2$, we see that $S$ tends to zero uniformly at infinity.

Since $S$ vanishes on the axis and tends to zero at infinity,
any nonpositive value in $\mathcal O$ would imply an interior minimum.
There $\operatorname{div}((4s\mu)^{-1}\nabla S)=(4s\mu)^{-1}\Delta S\ge0$,
a contradiction. Thus $S>0$.
For the upper bound, we use $v_t<0$ for $t>0$ and $\Delta v>0$ to obtain
\[
 \partial_t(2s\mu-S)=4s^{n+1}v_t\Delta v<0\qquad(t>0).
\]
For fixed $s>0$, $2s\mu-S$ decreases strictly to zero as $t\to\infty$.
It is therefore positive for $t\ge0$ and, by evenness, for all $t$.

We now use \eqref{r6:stream-bound} to estimate the quadratic form of
$\mathcal L_{j,k}$ in each angular mode. For
$G\in C_c^\infty(\mathcal O;\mathbb C)$, this form is
\[
 q_{j,k}(G)=\int_{\mathcal O}
 \biggl[4s|\nabla G|^2+\Bigl(\frac{c_m}{s}+V\Bigr)|G|^2
             -4\ell\operatorname{Im}(G_t\overline G)\biggr]\dd\varpi .
\]
Here $m=j+k$, $\ell=j-k$ and $\dd\varpi=s^{n-1}\dd s\dd t$.
Since $s^{n-1}(sG_{ss}+nG_s)=(s^n G_s)_s$, integration by parts gives
$q_{j,k}(G)=\operatorname{Re}\int_{\mathcal O}\overline G\mathcal L_{j,k}G\dd\varpi$.
Complex conjugation interchanges $j$ and $k$ in both the equation
and the form.

For $\varphi\in C_c^\infty(\mathcal O;\mathbb C)$ set
$D_m\varphi=\varphi_t-i(m-1)\varphi/(2s)$. We claim that
\begin{equation}\label{r6:angular-form}
\begin{split}
 q_{m,0}(\psi_0\varphi)
 &\ge \int_{\mathcal O}(4s\mu-2S)
       (|\varphi_s|^2+|D_m\varphi|^2)\dd s\dd t\\
 &\quad+2(m-1)(n-1)\int_{\mathcal O}\frac{|\psi_0\varphi|^2}{s}\dd\varpi
 \qquad(m\ge1).
\end{split}
\end{equation}
Write $J_s=\operatorname{Im}(\overline\varphi\varphi_s)$ and
$J_t=\operatorname{Im}(\overline\varphi\varphi_t)$, where the subscripts
denote components. We expand $q_{1,0}(\psi_0\varphi)$ and subtract the
real part of the identity obtained by testing the equation for $\psi_0$
with $\overline{\psi_0}|\varphi|^2$. This leaves
\[
 \int_{\mathcal O}\bigl[4s|\psi_0|^2|\nabla\varphi|^2
 +8s\,\operatorname{Im}(\overline{\psi_0}\nabla\psi_0)\cdot(J_s,J_t)
 -4|\psi_0|^2 J_t\bigr]\dd\varpi .
\]
With respect to $\dd s\,\dd t$, the coefficients of $J_s$ and $J_t$
are $2S_t$ and $-2S_s$ by \eqref{r6:stream-bound}. Since
$\partial_tJ_s-\partial_sJ_t=2\operatorname{Im}(\overline{\varphi_t}\varphi_s)$,
integration by parts gives
\[
 q_{1,0}(\psi_0\varphi)=\int_{\mathcal O}
     \bigl[4s\mu|\nabla\varphi|^2-4S\operatorname{Im}(\overline{\varphi_t}\varphi_s)\bigr]\dd s\dd t .
\]
For $G=\psi_0\varphi$, the coefficients of $|G|^2/s$ and
$\operatorname{Im}(G_t\overline G)$ in $q_{m,0}(G)-q_{1,0}(G)$ are
$(m-1)(m+2n-1)$ and $-4(m-1)$, respectively. We use
\[
 s^{n-2}|G|^2=\frac{\mu}{s}|\varphi|^2,\qquad
 s^{n-1}\operatorname{Im}(G_t\overline G)=\frac{2\mu-S_s}{4s}|\varphi|^2+\mu J_t.
\]
Integrating $S_s|\varphi|^2/s$ by parts replaces it by
$S|\varphi|^2/s^2-(S/s)\partial_s|\varphi|^2$ in the integral.
Completing the square in $\varphi_t$, we obtain
\[
\begin{aligned}
 q_{m,0}(\psi_0\varphi)
 &=\int_{\mathcal O}\!
   \Bigl[4s\mu\bigl(|\varphi_s|^2+|D_m\varphi|^2\bigr)
        -4S\operatorname{Im}(\overline{D_m\varphi}\,\varphi_s)\Bigr]\dd s\dd t\\
 &\quad+(m-1)\int_{\mathcal O}
        \biggl(\frac{2(n-1)\mu}{s}+\frac S{s^2}\biggr)|\varphi|^2\dd s\dd t .
\end{aligned}
\]
Indeed, the coefficient of $\mu|\varphi|^2/s$ before completing the
square is $(m-1)(m+2n-3)=(m-1)^2+2(m-1)(n-1)$, and
$4\operatorname{Im}(\overline{D_m\varphi}\varphi_s)
=4\operatorname{Im}(\overline{\varphi_t}\varphi_s)+(m-1)\partial_s|\varphi|^2/s$.
The inequality $2|\operatorname{Im}(\overline{D_m\varphi}\varphi_s)|
\le|D_m\varphi|^2+|\varphi_s|^2$ and the bounds $0<S<2s\mu$
now give \eqref{r6:angular-form}.

Since $\psi_0$ does not vanish in $\mathcal O$, we may take
$\varphi=G/\psi_0$ for every $G\in C_c^\infty(\mathcal O;\mathbb C)$.
For $m\ge2$, \eqref{r6:angular-form} and complex conjugation give the
lower bound $2(m-1)(n-1)\int |G|^2s^{-1}\dd\varpi$ for both
$q_{m,0}(G)$ and $q_{0,m}(G)$. If $j,k\ge1$ and $\ell>0$, we subtract
the nonnegative form $q_{\ell,0}$ from $q_{j,k}$. Only the coefficient
of $|G|^2/s$ changes, by $c_m-c_\ell$. For $\ell<0$ we use $q_{0,|\ell|}$
instead. For $\ell=0$ we use $(q_{1,0}+q_{0,1})/2$, in which the
first-order terms sum to zero. In all three cases we obtain the lower
bound $(c_m-c_{\max(|\ell|,1)})\int |G|^2s^{-1}\dd\varpi$,
with positive coefficient since $m>\max(|\ell|,1)$ and $n\ge2$.

We apply these estimates to solutions by a cutoff argument.
If $\mathcal L_{j,k}G=0$ in an open subset of $\mathcal O$, we test
with $\eta^2\overline G$ for a real cutoff $\eta$ compactly supported
in that subset. Taking real parts yields
\begin{equation}\label{r6:angular-cutoff}
 q_{j,k}(\eta G)=\int_{\mathcal O}4s|\nabla\eta|^2|G|^2\dd\varpi .
\end{equation}
Indeed, since $\operatorname{Im}((\eta G)_t\overline{\eta G})
=\eta^2\operatorname{Im}(G_t\overline G)$, only the Dirichlet term
contributes to the error. Let $\chi$ be the even cutoff used above,
equal to one on $[-1,1]$ and supported in $[-2,2]$. For integers
$a\ge2$ set
\[
 \eta_a=(1-\chi(a^2s))\chi(s/a)\chi(t/a),\qquad
 E_a=\{a^{-2}<s<2a^{-2},\ |t|<2a\}.
\]
The derivatives of the two cutoffs in $s$ have disjoint supports.
We have $sa^4\le4/s$ on $E_a$ and $s\le2a$ on the support of $\eta_a$.
Thus $4s|\nabla\eta_a|^2\le64s^{-1}\mathbf1_{E_a}+64/a$.
For solutions satisfying $\int(1+s^{-1})|G|^2\dd\varpi<\infty$,
\eqref{r6:angular-cutoff} now gives $q_{j,k}(\eta_aG)\to0$.
If $m\ge2$, the preceding lower bounds and Fatou's lemma imply $G=0$.
If $(j,k)=(1,0)$, then for any compact $K\subset\mathcal O$ and all
sufficiently large $a$, \eqref{r6:angular-form} gives
\[
 \int_K (4s\mu-2S)|\nabla(G/\psi_0)|^2\dd s\dd t
 \le q_{1,0}(\eta_a G)\longrightarrow0 .
\]
Since $4s\mu-2S>0$ by \eqref{r6:stream-bound}, $G/\psi_0$ is constant
on $\mathcal O$. The case $(0,1)$ follows by complex conjugation.
This proves (ii).

For (iii), we consider the odd part of the constant angular mode on
$\mathcal O_+=\{s>0,t>0\}$. Since $P=-v_t>0$ solves $\mathcal L_{0,0}P=0$
there, we have the ground state representation
\begin{equation}\label{r6:odd-form}
 q_{0,0}(P\varphi)=\int_{\mathcal O_+}4sP^2|\nabla\varphi|^2\dd\varpi
 \qquad(\varphi\in C_c^\infty(\mathcal O_+;\mathbb C)).
\end{equation}
Indeed, we test the equation for $P$ with $P|\varphi|^2$ and expand
the square. Set $\rho_\varepsilon(t)=1-\chi(t/\varepsilon)$.
We apply \eqref{r6:angular-cutoff} with $\eta=\eta_a\rho_\varepsilon$
and \eqref{r6:odd-form} with $\varphi=\eta G/P$.
The contribution of $\nabla\eta_a$ is bounded by
\[
 C(n)\|G\|_\infty^2 a^{3-2n}+C a^{-1}\|G\|_{L^2(\dd\varpi)}^2 ,
\]
since $\int_{E_a}s^{n-2}\dd s\dd t\le C(n)a^{3-2n}$. For fixed $a$,
smoothness and oddness give $|G(s,t)|\le C_a t$ for
$a^{-2}\le s\le2a$, $0\le t\le2$. Since $\rho_\varepsilon'$ is supported
in $[\varepsilon,2\varepsilon]$ on the positive half-line and
$|\rho_\varepsilon'|\le2/\varepsilon$, its contribution is
$O_a(\varepsilon)$. Letting first $\varepsilon\to0$ with $a$ fixed
and then $a\to\infty$, we deduce from \eqref{r6:odd-form} that
$\nabla(G/P)=0$ on every compact subset of $\mathcal O_+$.
Thus $G$ is a constant multiple of $v_t$ on $\mathcal O_+$ and,
by odd reflection, on $\mathcal O$. This proves (iii).
\end{proof}

\medskip
\noindent\textbf{Conflict of interest.} The authors declare that they have no conflicts of interest.

\smallskip
\noindent\textbf{Use of generative AI.} In developing the results and proofs in
Section~\ref{sp:automatic-symmetry}, the authors drew on mathematical ideas and technical
calculations that emerged from repeated discussions with \mbox{ChatGPT} (OpenAI).
They also used \mbox{ChatGPT} to refine the proofs, check calculations, identify potential gaps
and improve the exposition. The authors independently checked and rewrote all mathematical
arguments in the manuscript and take full responsibility for its content and correctness.

	\bigskip
	
	\noindent Zongyan Lv
	
	\noindent School of Mathematics and Physics, University of Science and Technology  Beijing,  Beijing, 100083, P.R.China \\[1mm]
	Email: \textsf{zongyanlv0535@163.com}\\
	
	\noindent Zhongwei Tang
	
	\noindent School of Mathematical Sciences, Laboratory of Mathematics and Complex Systems, MOE, \\
	Beijing Normal University, Beijing, 100875,  P.R.China\\[1mm]
	Email: \textsf{tangzw@bnu.edu.cn}\\
	
	\noindent Bingwei Zhang
	
	\noindent School of Mathematical Sciences, Laboratory of Mathematics and Complex Systems, MOE,\\
	Beijing Normal University, Beijing 100875,  P.R.China\\ [1mm]
	Email: \textsf{bingweizhang@mail.bnu.edu.cn}\\
	
	\noindent  Yichen  Zhang
	
	\noindent School of Mathematical Sciences,
	Beihang University, Beijing 102206,  P.R.China\\[1mm]
	Email: \textsf{zyc24095@buaa.edu.cn}

\end{document}